\documentclass[11pt,a4paper]{article}

\usepackage[T1]{fontenc}
\usepackage[utf8]{inputenc}
\usepackage{amsmath,amssymb,amsthm,mathtools}
\usepackage{booktabs}
\usepackage{array}
\usepackage{enumitem}
\usepackage{tikz-cd}
\usepackage[a4paper,margin=2.6cm]{geometry}
\usepackage[colorlinks=true,linkcolor=blue!50!black,citecolor=blue!50!black,urlcolor=blue!50!black]{hyperref}

\newcommand{\cat}[1]{\mathsf{#1}}
\newcommand{\catU}{\cat{U}}
\newcommand{\catO}{\Omega}
\newcommand{\catV}{\cat{V}}
\newcommand{\catS}{\cat{S}}
\newcommand{\catD}{\cat{D}}

\newcommand{\catC}{\mathcal{C}}
\newcommand{\Meas}{\mathrm{Meas}}
\newcommand{\Set}{\mathrm{Set}}
\newcommand{\FinSet}{\mathrm{FinSet}}
\newcommand{\Stoch}{\mathrm{Stoch}}
\newcommand{\FinStoch}{\mathrm{FinStoch}}
\newcommand{\BorelStoch}{\mathrm{BorelStoch}}
\newcommand{\TropStoch}{\mathrm{TropStoch}}
\newcommand{\FinTropStoch}{\mathrm{FinTropStoch}}
\newcommand{\FinSetMulti}{\mathrm{FinSetMulti}}
\newcommand{\Trop}{\mathrm{Trop}}
\newcommand{\Kl}{\mathrm{Kl}}
\newcommand{\dsh}[2]{[#1,{#2}_{\mathrm{det}}]^{\sharp}}
\newcommand{\Arr}{\mathrm{Arr}}
\newcommand{\StatMod}{\mathrm{StatMod}}
\newcommand{\Prb}{\mathcal{P}}
\newcommand{\G}{\mathcal{G}}
\newcommand{\del}{\delta}
\newcommand{\ob}{\operatorname{ob}}
\newcommand{\op}{\mathrm{op}}
\newcommand{\pr}{\mathrm{pr}}
\newcommand{\id}{\mathrm{id}}
\newcommand{\res}{\mathrm{res}}
\newcommand{\R}{\mathbb{R}}
\newcommand{\N}{\mathbb{N}}
\newcommand{\T}{\mathbb{T}}
\newcommand{\B}{\mathbb{B}}
\newcommand{\im}{\operatorname{im}}
\newcommand{\Hom}{\operatorname{Hom}}

\newcommand{\Aut}{\operatorname{Aut}}
\newcommand{\copyy}{\mathrm{copy}}
\newcommand{\dell}{\mathrm{del}}
\newcommand{\samp}{\mathrm{samp}}
\newcommand{\rsq}{\rightsquigarrow}
\newcommand{\Zt}{Z^{\mathrm{trop}}}
\newcommand{\Zp}{Z^{\mathrm{prob}}}
\newcommand{\RSS}{\mathrm{RSS}}
\newcommand{\expit}{\operatorname{expit}}
\newcommand{\Norm}{\mathcal{N}}
\newcommand{\Bern}{\mathrm{Bern}}
\newcommand{\Dmon}{D}
\newcommand{\Dc}{\Dmon^{\mathrm{c}}}
\newcommand{\Dcp}{\Dmon^{\mathrm{c},+}}

\DeclareMathOperator{\lse}{lse}
\DeclareMathOperator{\supp}{supp}
\DeclareMathOperator{\fin}{fin}
\numberwithin{equation}{section}

\theoremstyle{plain}
\newtheorem{theorem}{Theorem}[section]
\newtheorem{proposition}[theorem]{Proposition}
\newtheorem{lemma}[theorem]{Lemma}
\newtheorem{corollary}[theorem]{Corollary}
\theoremstyle{definition}
\newtheorem{definition}[theorem]{Definition}
\newtheorem{example}[theorem]{Example}
\theoremstyle{remark}
\newtheorem{remark}[theorem]{Remark}

\title{Statistical models over monads and semirings}
\author{Francesco Vaccarino\footnote{francesco.vaccarino@polito.it; ORCID 0000-0002-0610-9168.}\\ \small Dipartimento di Scienze Matematiche ``G.\ L.\ Lagrange'', Politecnico di Torino}
\date{December 2026}

\begin{document}
\maketitle

\begin{abstract}
A statistical model in the sense of McCullagh and Br\o ns is a natural transformation between two
functors on the category of designs, equivalently a morphism of a Markov category
built from the Kleisli category of the Giry monad. This construction takes an
arbitrary monad $M$ as input, and each property of statistical models which the probabilistic
theory uses is a property of $M$: the bridge between the two forms of a model and Tjur's criterion
of meaningfulness hold for every
monad; marginalisation needs $M$ commutative, and independence of the units $M$ affine; the
identification of the deterministic morphisms with those of the base is the pullback
condition of Fritz, Gonda, Perrone and Rischel; the Bayesian part needs conditionals. The main examples are the monads $\Dmon_S$ of normalised distributions with values in a commutative semiring $S$, and their completions, where these
properties are algebraic conditions on $S$. For $S=\R_{\ge0}$ one recovers finitely supported statistical models; for
the tropical semiring $\T=([0,\infty],\min,+)$, supervised learning models with
empirical risk minimisation, whose regularisers are priors; for the Boolean semiring,
possibilistic models whose Bayesian inversion is the version space. A family of priors
is coherent exactly when its predictives and posteriors are natural, and for nonvanishing models
over a semiring with cancellation, the posteriors alone suffice. Models are functorial in $S$, and the Maslov dequantisation
$-\beta^{-1}\log$ is a lax morphism carrying statistical models to learning models up to an
explicit error. Tukey's biweight loss gives a learning model which is the dequantisation of no
statistical model.
\end{abstract}


\tableofcontents 

\section{Introduction}\label{sec:intro}

\subsection{The thesis}

Least squares for the linear model is maximum likelihood for its Gaussian form, and more than
the estimates agree. At every design the squared error is the negative log-density of the
response, up to a factor and a constant, and a ridge penalty is that of a Gaussian prior. With
Tukey's biweight loss the problem has the same form and no such reading, since no factor and
no reference measure make the biweight the negative log-density of a statistical model.

McCullagh proposed that a statistical model is not a single family of probability measures but a
coherent system of such families, one for each experimental design, and that the coherence
conditions are naturality conditions~\cite{mccullagh2002}. Br\o ns drew the resulting diagram as a
hexagon~\cite{brons2002}. The preprint~\cite{vaccarino2026} proved that the hexagon is equivalent to
a morphism of a Markov category built from $\Stoch$, the category of measurable spaces and Markov
kernels, i.e.\ the Kleisli category of the Giry monad, and used the resulting language to express
Tjur's criterion of meaningfulness~\cite{tjur2002}, the coherence of priors and ridge regression. If
$\Stoch$ is replaced by a category of \emph{cost kernels}, composed in the semiring
$([0,\infty],\min,+)$, the same hexagon describes supervised learning with empirical risk
minimisation, and the same theorems hold for the same reasons.

This article explains why. The thesis is that the hexagon of Br\o ns is a construction which takes a
monad $M$ on a category $\catC$ as input, that every statement of the probabilistic theory uses a
specific property of the Giry monad which can be isolated, and that the properties in question are
shared by a large class of monads, chief among them the monads $\Dmon_S$ of normalised distributions
with values in a commutative semiring $S$. A \emph{statistical model over $S$} is then a natural
transformation between two functors on the category of designs with values in the Kleisli category
of $\Dmon_S$; finitely supported probability is the case $S=\R_{\ge0}$, learning theory the case
$S=\T=([0,\infty],\min,+)$, and possibility theory the case $S=\B=\{0,1\}$, the last two with infinite supports allowed. The three theories share
the hexagon, the bridge, the notions of meaningfulness and coherence, and the Bayesian inversion;
they differ by the semiring, and the semiring is a parameter in which the whole theory is
functorial. Least squares is then the Maslov dequantisation $-\beta^{-1}\log$ of the Gaussian model,
up to a constant, and the biweight gives a model over $\T$ which is the dequantisation of no
statistical model.

\subsection{Overview}

Part~I develops the theory over a general monad, in the order in which the hexagon uses the
properties of the monad, and records after each general statement what it amounts to for the
monads $\Dmon_S$.

Section~\ref{sec:hexagon} defines $M$-models for an arbitrary monad on an arbitrary category and
proves the bridge theorem (Theorem~\ref{thm:bridge}), which uses no property of $M$.
Section~\ref{sec:semiring} introduces the monads $\Dmon^+_S$ and $\Dmon_S$, the three semirings
$\R_{\ge0}$, $\T$ and $\B$ which run through the article, and the completions $\Dc_S$, which
replace measure theory for $\T$ and $\B$. Section~\ref{sec:markov} assumes $M$ commutative;
when $M$ is also affine, a \emph{distribution monad} after Kock, $\Kl(M)$ is a Markov
category. The models built unit by unit from a deterministic predictor and a channel are natural in the design
when the channel is total (Proposition~\ref{prop:product}), which is the general form of the
distinction between proper and improper models; the examples are the Gaussian linear model
(Example~\ref{ex:linear}) and a binary response over the tropical semiring
(Example~\ref{ex:tropbinary}). Section~\ref{sec:det} treats the deterministic morphisms and
representability, with the conditions on $S$ for $\Dmon_S$
(Propositions~\ref{prop:entire} and~\ref{prop:ascompat}). Section~\ref{sec:tjur} proves Tjur's criterion over every monad,
with a monic unit where deterministic quantities are compared (Theorem~\ref{thm:tjur}). Section~\ref{sec:priors} treats priors as states: a
family of priors is coherent if and only if its predictives and its Bayesian inversions are natural
(Proposition~\ref{prop:postnat}); for nonvanishing models over a semiring with cancellation, the
inversions alone suffice (Proposition~\ref{prop:postconverse}); and $\Kl(\Dmon_S)$ has conditionals exactly when
$S$ is zero-sum-free and admits the division of its admissible families
(Proposition~\ref{prop:conditionals}). Section~\ref{sec:changing} changes the semiring: the results
extend to the completions (Proposition~\ref{prop:completeresults}), models are functorial in $S$
(Proposition~\ref{prop:functorial}), and the Maslov dequantisation is a lax morphism
(Section~\ref{sec:maslov}).

Part~II works out the three instances. $S=\R_{\ge0}$ gives the statistical models with finitely supported components, and the Giry monad the probabilistic theory. $S=\T$
gives learning models, with the criterion for a loss to define a model, the classification of the
usual losses, regularisers as priors, linear regression as the locus where the two hexagons
correspond exactly, and a rectified linear network with a bounded loss as a learning model which is the
dequantisation of no statistical model. $S=\B$ gives possibilistic models, whose inversion is the
version space. A final section compares the instances, with Table~\ref{tab:semirings}
and Table~\ref{tab:properties}, which summarise the semirings and the properties of their Kleisli
categories.

\subsection{What is new and what is borrowed}

The general theory of Part~I is, for the most part, an assembly of known results in a new setting. The
Markov structure of Kleisli categories of affine commutative monads is due to Fritz
\cite[\S3]{fritz2020}, after Golubtsov~\cite{golubtsov2002} and Cho and
Jacobs~\cite{cho2019}; the commutative and the affine monads are those of
Kock~\cite{kock1972}, \cite{kock1971}, who reads them as theories of
distributions~\cite{kock2012}; the pullback condition and the representability theorem are due to Fritz, Gonda,
Perrone and Rischel~\cite[\S3]{fritz2023}; the distribution monads $\Dmon_S$ are those of
Jacobs~\cite[Ex.~2(4)]{jacobs2009}, studied as a source of Markov categories
in~\cite[Ex.~3.3]{fritz2023}, and the multiset monads which contain them are
in~\cite[Ex.~2(3)]{jacobs2009} and in Coumans and Jacobs~\cite{coumans2013}; the Markov category of diagrams is
\cite[Prop.~7.1]{fritz2020}, and that the models of McCullagh should fit into it is suggested
in \cite[Def.~14.1, footnote~29]{fritz2020}; conditionals, almost sure equality and Bayesian inversion are those
of Cho and Jacobs~\cite{cho2019} and Fritz~\cite{fritz2020}. The framework of designs, quantities
and priors, and
the probabilistic instance of the bridge theorem, of the comparison with the category of
statistical models of Br\o ns, of Tjur's criterion and of the coherence of priors, are in the
preprint~\cite{vaccarino2026},
whose proofs the ones given here follow; the point of Part~I is that those proofs never use more
than the properties of the monad isolated in each section. What is new is the use of these results
to parametrise the hexagon: the bridge over an arbitrary monad as a lifted adjunction
(Theorem~\ref{thm:bridge}); the characterisation of the proper models among the product models by the
totality of the channel (Proposition~\ref{prop:product}), with the
generalised linear models as channel data (Remark~\ref{rem:glm}), the total morphisms being the
causal arrows of Cho and Jacobs~\cite[\S7]{cho2019}; Tjur's
criterion and coherence over an arbitrary monad (Sections~\ref{sec:tjur} and~\ref{sec:priors}); the
naturality of the posteriors (Propositions~\ref{prop:postnat} and~\ref{prop:postconverse}); the
conditions on $S$ for Dirac determinism, almost sure compatibility and conditionals (Propositions~\ref{prop:entire}, \ref{prop:ascompat}
and~\ref{prop:conditionals}); the Markov functors induced by the homomorphisms of semirings
(Section~\ref{sec:functorial}) and the lax reading of the dequantisation
(Section~\ref{sec:maslov}); and the whole of Part~II except
Section~\ref{sec:prob}, the cost measures and their conditioning being those of idempotent
analysis (Section~\ref{sec:tropstoch}).

\subsection{Conventions}\label{sec:conventions}

All categories are locally small. A \emph{commutative semiring} is a set with two commutative monoid
structures $(S,+,0)$ and $(S,\cdot,1)$ such that $\cdot$ distributes over $+$ and $0\cdot a=0$. It is
\emph{entire} if $1\ne0$ and it has no zero divisors; \emph{zero-sum-free} if $a+b=0$ implies
$a=b=0$; \emph{cancellative} if $ac=bc$ with $c\ne0$ implies $a=b$; \emph{idempotent} if $a+a=a$ for every
$a$; and a \emph{semifield} if every
nonzero element has a multiplicative inverse. For a monad $(M,\eta,\mu)$ on $\catC$ we write
$F_M\colon\catC\to\Kl(M)$ for the free functor, which is the identity on objects and sends
$f\colon X\to Y$ to $\eta_Y\circ f$, and $U_M\colon\Kl(M)\to\catC$ for its right adjoint, which
sends $X$ to $MX$ and a Kleisli morphism $k\colon X\to MY$ to $\mu_Y\circ Mk$; thus $U_MF_M=M$. A
Kleisli morphism from $X$ to $Y$ is written $k\colon X\rsq Y$. The composite of $k\colon X\rsq Y$
and $l\colon Y\rsq Z$ in $\Kl(M)$ is $l\circ k\coloneqq\mu_Z\circ Ml\circ k=U_M(l)\circ k$, the
extension of $l$ along $M$ following $k$ in $\catC$. We write $\circ$ for the compositions of both
$\catC$ and $\Kl(M)$; the arrows $\to$ and $\rsq$ of the arguments indicate which is meant, and a
Kleisli composite is unwound to a composite in $\catC$ through $U_M$. When $\catC$ has a terminal
object $1$, a \emph{state} on $X$ is a Kleisli morphism $1\rsq X$, that is an element of $MX$, and the
\emph{Dirac state} at an element $x\colon1\to X$ of $X$ is $\eta_X\circ x$, written $\del_x$. We
write $F_M$ when the functor itself is in question (its adjunction, its monoidal structure, its
faithfulness) and $\del f\coloneqq F_M(f)$ for its value on a morphism $f$, the \emph{Dirac kernel}
of $f$; the notation matches that of the Dirac states, since $\del f(x,\cdot)=\del_{f(x)}$ in the
Kleisli categories of Section~\ref{sec:semiring}. We write $\cat A(B,C)$ for the set of
morphisms from $B$ to $C$ in a category $\cat A$, and $[J,\cat A]$ for the category of functors
$J\to\cat A$ and natural transformations. $\FinSet_{\mathrm{inj}}$ is the category of finite sets and
injective maps.

$\Meas$ is the category of measurable spaces and measurable maps, with underlying-set functor
$U\colon\Meas\to\Set$, and $\G$ is the Giry monad on $\Meas$~\cite{giry1982}, after
Lawvere~\cite{lawvere1962}: $\G X$ is the set of probability measures on $X$, with the smallest
$\sigma$-algebra for which the evaluations $p\mapsto p(A)$ at the measurable sets $A\subseteq X$ are
measurable; $\G f=f_*$ is the pushforward of measures along a measurable map $f$; the unit sends a
point $x$ to the Dirac measure $\del_x$; and the multiplication sends a probability measure $\Phi$
on $\G X$ to the measure $A\mapsto\int_{\G X}p(A)\,\Phi(dp)$ on $X$. A Kleisli morphism of $\G$, a
measurable map $X\to\G Y$, is the same thing as a Markov kernel from $X$ to $Y$, and
$\Stoch\coloneqq\Kl(\G)$ is the category of measurable spaces and Markov kernels
\cite[\S I.4]{giry1982}, \cite[\S4]{fritz2020}. A measurable space is \emph{standard Borel} if its $\sigma$-algebra is the Borel $\sigma$-algebra of a Polish topology on
it~\cite[Def.~12.5]{kechris1995}, and $\BorelStoch$ is the full subcategory of $\Stoch$ on the standard
Borel spaces \cite[\S4]{fritz2020}, which is the Kleisli category of the Giry monad on the
standard Borel spaces \cite[Ex.~3.2]{fritz2023}. We follow Mac~Lane~\cite[\S\S II.6, VI.1 and VI.5]{maclane1998} for monads, Kleisli categories and comma categories.

\part{Models over a monad}

\section{The hexagon over a monad}\label{sec:hexagon}

\subsection{Design data}

We recall the framework of McCullagh~\cite[\S4]{mccullagh2002} in the form given by
Br\o ns~\cite[p.~1280]{brons2002}, as set out in~\cite[Def.~2.1]{vaccarino2026}, with the category $\Meas$
of sample spaces replaced by an arbitrary category $\catC$ and the parameter functor taken with
values in $\catC$.

\begin{definition}\label{def:designdata}
Let $\catC$ be a category. \emph{Design data over $\catC$} consist of
\begin{enumerate}[label=(\arabic*),leftmargin=2em]
\item a category $\catU$ of \emph{units} and a category $\catO$ of \emph{covariate spaces};
\item a category $\catV$ of \emph{response scales} and a functor $\Gamma\colon\catS\to\catC$ on
$\catS\coloneqq\catV\times\catU^{\op}$, the \emph{sample-space functor}; its value $\Gamma(v,u)$ is
called the \emph{sample space} at the scale $v$ and the units $u$;
\item two functors $J_\catU\colon\catU\to\cat E$ and $J_\catO\colon\catO\to\cat E$ into a category
$\cat E$, whose comma category $\catD\coloneqq(J_\catU\downarrow J_\catO)$ is the category of
\emph{designs}: an object is a triple $(u,\omega,x)$ with $x\colon J_\catU u\to J_\catO\omega$, the
\emph{design map}, and a morphism $(\varphi,\psi)\colon(u,\omega,x)\to(u',\omega',x')$ is a pair of
morphisms $\varphi\colon u\to u'$ of $\catU$ and $\psi\colon\omega\to\omega'$ of $\catO$ with
$x'\circ J_\catU\varphi=J_\catO\psi\circ x$;
\item a \emph{parameter functor} $\Theta\colon\catO^{\op}\to\catC$.
\end{enumerate}
We write $\pr_\catU\colon\catD\to\catU$ and $\pr_\catO\colon\catD\to\catO$ for the projections.
\end{definition}

In all the examples $\cat E=\Set$, $J_\catU$ and $J_\catO$ are underlying-set functors, so that a
design assigns a covariate value to each unit and the comma condition reads
\begin{equation}\label{eq:comma}
x'\circ\varphi=\psi\circ x ,
\end{equation}
in words: the covariate value of a unit of the smaller design is carried by $\psi$ to the covariate
value of the same unit in the larger design. The sample spaces of the examples are powers of an
object of single responses, which the following definition records; Definition~\ref{def:designdata}
leaves $\Gamma$ free because nothing in this section uses its form.

\begin{definition}\label{def:powerdata}
Design data over $\catC$ are \emph{of power type} if $\cat E=\Set$, $J_\catU$ and $J_\catO$ are
underlying-set functors, $\catU=\FinSet_{\mathrm{inj}}$, and the sample-space
functor is the power of a given functor $I\colon\catV\to\catC$, which sends a scale to the object
of $\catC$ where a single response on that scale takes its values, the powers $I(v)^u$ existing
in $\catC$. A morphism $\varphi\colon u\hookrightarrow u'$ of $\catU$, an arbitrary injective map,
is called the \emph{inclusion} of a subsample, a subsample up to a relabelling of its units. For a
morphism $\alpha\colon v\to v'$ of $\catV$ and an inclusion $\varphi\colon u\hookrightarrow u'$ of
$\catU$, which together form a morphism $(v,u')\to(v',u)$ of $\catS$,
\[
\Gamma(v,u)\;=\;I(v)^u\;=\;\prod_{i\in u}I(v),\qquad
\Gamma(\alpha,\varphi)\;=\;\bigl(I(\alpha)\circ\pr_{\varphi(i)}\bigr)_{i\in u}\;\colon\;I(v)^{u'}\longrightarrow I(v')^{u},
\]
where $\pr_j\colon I(v)^{u'}\to I(v)$ is the $j$-th projection; in $\Set$ and $\Meas$ this is
$y\mapsto I(\alpha)\circ y\circ\varphi$.
\end{definition}

The functor $I$ is not assumed injective on objects:
distinct scales of measurement of the same quantity are distinct objects of $\catV$ with the same
value of $I$, so that a conversion between them is a morphism of $\catV$ between different objects and not
an endomorphism \cite[p.~1233]{mccullagh2002}. Wherever a scale occurs as an object of $\catC$ we write $v$ for $I(v)$, hence $v^u$ for $I(v)^u$,
and $\alpha$ for $I(\alpha)$, as McCullagh does. With these conventions, the restriction
$\res_\varphi\coloneqq\Gamma(\id_v,\varphi)\colon v^{u'}\to v^u$ along an inclusion
$\varphi\colon u\hookrightarrow u'$ is a product projection, and
$\Gamma(\alpha,\varphi)=\alpha^u\circ\res_\varphi$.

\subsection{Models and the comma category of Br\o ns}

\begin{definition}\label{def:Mmodel}
Let $(M,\eta,\mu)$ be a monad on $\catC$ and let design data over $\catC$ be given. Consider the
functors $\catV\times\catD^{\op}\to\catC$
\[
L\;\coloneqq\;\Theta\circ\pr_\catO^{\op}\circ\pr_2,\qquad
R_M\;\coloneqq\;M\circ\Gamma\circ(\id_\catV\times\pr_\catU^{\op}),
\]
where $\pr_2\colon\catV\times\catD^{\op}\to\catD^{\op}$ is the projection. An \emph{$M$-model} is a
natural transformation $P\colon L\Rightarrow R_M$. Its components are morphisms
$P_{v,d}\colon\Theta(\omega)\to M\Gamma(v,u)$ of $\catC$, i.e.\ Kleisli morphisms
$\Theta(\omega)\rsq\Gamma(v,u)$, for $d=(u,\omega,x)$.
\end{definition}

For the Giry monad $\G$ on $\Meas$ an $M$-model is a McCullagh--Br\o ns model
\cite[Def.~2.2]{vaccarino2026} whose components are measurable in the parameter
(Remark~\ref{rem:bronsvertex} below). We make the naturality squares
explicit. A
morphism of $\catV\times\catD^{\op}$ from $(v,d)$ to $(v',d')$ is a pair
$m=(\alpha,(\varphi,\psi)^{\op})$ with $\alpha\colon v\to v'$ in $\catV$ and
$(\varphi,\psi)\colon d'\to d$ in $\catD$, so that $\varphi\colon u'\to u$ and
$\psi\colon\omega'\to\omega$, the primes being exchanged with respect to~\eqref{eq:comma}; then $L(m)=\Theta(\psi)\colon\Theta(\omega)\to\Theta(\omega')$ and
$R_M(m)=M\Gamma(\alpha,\varphi)$, and the naturality of $P$ at $m$ is the equality
\begin{equation}\label{eq:natsquare}
M\Gamma(\alpha,\varphi)\circ P_{v,d}\;=\;P_{v',d'}\circ\Theta(\psi)
\qquad\text{of morphisms }\Theta(\omega)\to M\Gamma(v',u') .
\end{equation}
Three special cases of~\eqref{eq:natsquare} are
named, those in which only $\varphi$, only $\psi$ and only $\alpha$ differ from an identity: with
$d=(u,\omega,x)$ and $d'=(u',\omega',x')$,
\begin{align}
M\Gamma(\id_v,\varphi)\circ P_{v,d}&=P_{v,d'} &&\text{for }(\varphi,\id_\omega)\colon d'\to d,\tag{N-$\catU$}\label{cond:NU}\\
P_{v,d}&=P_{v,d'}\circ\Theta(\psi) &&\text{for }(\id_u,\psi)\colon d'\to d,\tag{N-$\catO$}\label{cond:NO}\\
M\Gamma(\alpha,\id_u)\circ P_{v,d}&=P_{v',d} &&\text{for }\alpha\colon v\to v'.\tag{N-$\catV$}\label{cond:NV}
\end{align}
Here and below $J_\catU$ and $J_\catO$ are dropped from the notation, as in~\eqref{eq:comma}, also
when the design data are arbitrary. In \eqref{cond:NU} the two designs share the covariate space,
$\omega'=\omega$ and $x'=x\circ\varphi$:
$d'$ is a subsample of $d$ with its covariate values. In \eqref{cond:NO} they share the units,
$u'=u$ and $x=\psi\circ x'$: the same units with recoded covariates. The three conditions together
are equivalent to naturality. Indeed every morphism $(\varphi,\psi)\colon d'\to d$ of $\catD$
factors as $(\id_{u'},\psi)\colon d'\to(u',\omega,\psi\circ x')$ followed by
$(\varphi,\id_\omega)\colon(u',\omega,\psi\circ x')\to d$, the comma condition $x\circ\varphi=\psi\circ x'$
being exactly what makes the second a morphism, and a morphism $(\alpha,(\varphi,\psi)^{\op})$ of
$\catV\times\catD^{\op}$ factors further through $(\alpha,\id)$; since the squares~\eqref{eq:natsquare}
paste along composites, $P$ is natural if and only if it satisfies \eqref{cond:NU}, \eqref{cond:NO}
and \eqref{cond:NV}. In the examples with $\Gamma(v,u)=v^u$, \eqref{cond:NU} says that the
marginal of the model at a design on a subsample is the model at the subsample, at the same
parameter, and at the bijections that the model is equivariant under the relabellings of the units;
\eqref{cond:NO} says that the parameter is pulled back along the maps of covariate
spaces; \eqref{cond:NV} says that the model is carried to itself, at the same parameter, by the maps
of response scales.

The hexagon of Br\o ns~\cite[p.~1281]{brons2002}, with $\catC$ in place of his three categories
and the monad $M$ in place of his set-valued functor of
probability measures, is the diagram
\begin{equation}\label{eq:hexagon}
\begin{tikzcd}[column sep=1.6em, row sep=1.9em]
& \catV \times \catD^{\op}
\arrow[dl, "\pr_2"'] \arrow[dr, "\id_\catV \times \pr_\catU^{\op}"] & \\
\catD^{\op} \arrow[d, "\pr_\catO^{\op}"'] & & \catS \arrow[d, "\Gamma"] \\
\catO^{\op} \arrow[dr, "\Theta"'] \arrow[rr, phantom, "\overset{P}{\Longrightarrow}" description] & & \catC \arrow[dl, "M"] \\
& \catC
\end{tikzcd}
\end{equation}
The left-hand side, which carries the designs and the parameters, does not involve $M$ at all; the
monad enters only through the lower right-hand edge, which turns a sample space into the object of
states on it (Remark~\ref{rem:bronsvertex} below).

\begin{remark}\label{rem:bronsvertex}
In~\cite[p.~1281]{brons2002} the lower vertex of the hexagon is $\Set$: the parameter functor takes
values in a concrete category $\cat K$, the left-hand lower edge is its underlying-set functor
$U_{\cat K}\colon\cat K\to\Set$, the right-hand vertical arrow is a faithful functor from the sample
spaces to measurable spaces followed by the set-valued functor of probability measures
$\Prb=U\circ\G\colon\Meas\to\Set$, $U$ being the forgetful functor, and the components of a model
are maps of sets $U_{\cat K}\Theta(\omega)\to\Prb(\Gamma(v,u))$, with no measurability in the
parameter. In~\eqref{eq:hexagon} the parameter functor takes values in $\catC$ and $M$
is an endofunctor of $\catC$, so that $\cat K$, $\Meas$ and $\Set$ are all $\catC$, the lower edges
are $\Theta$ and $M$ themselves, and the components are Kleisli morphisms: this is
Definition~\ref{def:Mmodel}, and it is what the proof of Theorem~\ref{thm:bridge} below uses, since the
Kleisli adjunction compares functors with values in $\catC$ and not in $\Set$. For $\catC=\Set$
the diagram is that of Br\o ns with $\cat K=\Set$, the edge
$U_{\cat K}=\id$ contracted, and $M$ on $\Set$ in place of $\Prb$ on $\Meas$. For $\catC=\Meas$ and
$M=\G$, the two diagrams agree on the discrete parameter objects: the functor
$\mathrm{Disc}\colon\Set\to\Meas$ which equips a set with its discrete $\sigma$-algebra is left
adjoint to $U$, so that $\Set(X,\Prb Y)\cong\Meas(\mathrm{Disc}\,X,\G Y)$, and post-composition with
$\mathrm{Disc}\dashv U$ lifts to the functor categories exactly as in the proof of
Theorem~\ref{thm:bridge}; hence the models of Br\o ns with parameter functor
$\Theta_0\colon\catO^{\op}\to\Set$ are the $\G$-models with parameter functor
$\mathrm{Disc}\circ\Theta_0$. A non-discrete $\sigma$-algebra on the parameter sets, for which the
maps $\Theta(\psi)$ are measurable, asks the components of the model to be measurable in the
parameter: this is the measurability hypothesis of the bridge theorem
\cite[Def.~4.3 and Thm.~4.4]{vaccarino2026}, and
it is what is needed to integrate a model against a prior. Br\o ns himself remarks
\cite[p.~1282]{brons2002} that Markov kernels must be allowed in order to include all statistical
transformations; the Kleisli form of the hexagon allows them.
\end{remark}

Br\o ns observed~\cite[pp.~1280, 1282]{brons2002} that a model is the same thing as a functor into a
comma category, in his case the comma category $(\id_\Set\downarrow\Prb)$ over $\Set$
\cite[Def.~2.4 and Prop.~2.5]{vaccarino2026}. The observation is formal, and it transfers.

\begin{definition}\label{def:statmod}
The \emph{comma category of Br\o ns} for $M$ is $\StatMod_M\coloneqq(\id_\catC\downarrow M)$:
its objects are the triples $(X,Y,p)$ with $p\colon X\to MY$ a Kleisli morphism, and a morphism
$(X,Y,p)\to(X',Y',p')$ is a pair $(r,f)$ of morphisms of $\catC$ with $Mf\circ p=p'\circ r$.
\end{definition}

\begin{proposition}\label{prop:brons}
There is a bijection between the $M$-models $P\colon L\Rightarrow R_M$ and the
functors $\widehat P\colon\catV\times\catD^{\op}\to\StatMod_M$ whose composites with the two
projections of the comma category are $L$ and $\Gamma\circ(\id_\catV\times\pr_\catU^{\op})$.
\end{proposition}

\begin{proof}
The proof of~\cite[Prop.~2.5]{vaccarino2026} uses only the universal property of the comma category
$(\id\downarrow F)$ of a functor $F$, there the functor of probability measures
$\Prb\colon\Meas\to\Set$, and applies verbatim to $F=M\colon\catC\to\catC$.
\end{proof}

\subsection{The bridge}

The bridge theorem~\cite[Thm.~4.1 and~4.4]{vaccarino2026} identifies the measurable statistical models with natural
transformations between two functors with values in $\Stoch$. In the present setting, it is a
consequence of the Kleisli adjunction and nothing else.

\begin{lemma}\label{lem:dirac}
Let $k\colon X\rsq Y$ be a Kleisli morphism, i.e.\ a morphism $k\colon X\to MY$ of $\catC$, and let
$g\colon Y\to Y'$ and $h\colon X'\to X$ be morphisms of $\catC$. Then, as morphisms of $\catC$, the Kleisli composites
$\del g\circ k\colon X\rsq Y'$ and $k\circ\del h\colon X'\rsq Y$ are
\[
Mg\circ k\colon X\to MY' ,\qquad k\circ h\colon X'\to MY .
\]
\end{lemma}

\begin{proof}
Unwinding through $U_M$, $\del g\circ k=U_M(\del g)\circ k=U_MF_M(g)\circ k=Mg\circ k$ by
$U_MF_M=M$, which is the unit law $\mu_{Y'}\circ M\eta_{Y'}=\id$; and
$k\circ\del h=U_M(k)\circ\eta_X\circ h=\mu_Y\circ Mk\circ\eta_X\circ h=\mu_Y\circ\eta_{MY}\circ k\circ h=k\circ h$
by the naturality of $\eta$ and the other unit law $\mu_Y\circ\eta_{MY}=\id$.
\end{proof}

Composing with a Dirac kernel on the output side is applying $M$ to the map (the pushforward), and
composing with a Dirac kernel on the input side is precomposing with the map. In particular
$\del(g\circ h)=\del g\circ\del h$, which is the functoriality of $F_M$, and a diagram of Dirac
kernels commutes in $\Kl(M)$ as soon as the underlying diagram commutes in $\catC$; the converse
holds when $F_M$ is faithful, i.e.\ when $\eta$ is monic.

\begin{theorem}\label{thm:bridge}
Let $M$ be a monad on $\catC$ and let design data over $\catC$ be given. Put
\[
\mathbf L\coloneqq F_M\circ L=F_M\circ\Theta\circ\pr_\catO^{\op}\circ\pr_2,\qquad
\mathbf R\coloneqq F_M\circ\Gamma\circ(\id_\catV\times\pr_\catU^{\op}),
\]
two functors $\catV\times\catD^{\op}\to\Kl(M)$ whose values on morphisms are Dirac kernels. The
assignment which sends an $M$-model $P\colon L\Rightarrow R_M$ to the family of its components,
regarded as Kleisli morphisms $\mathbf P_{v,d}\colon\Theta(\omega)\rsq\Gamma(v,u)$, is a bijection
between the $M$-models and the natural transformations $\mathbf P\colon\mathbf L\Rightarrow\mathbf R$
of functors into $\Kl(M)$.
\end{theorem}

\begin{proof}
Post-composition with the adjunction $F_M\dashv U_M$ gives, for every category $J$, an adjunction
$(F_M)_*\dashv(U_M)_*$ between the functor categories $[J,\catC]$ and $[J,\Kl(M)]$, hence a
bijection
\[
[J,\Kl(M)]\bigl(F_M\circ G,\ K\bigr)\;\cong\;[J,\catC]\bigl(G,\ U_M\circ K\bigr),
\]
natural in $G\colon J\to\catC$ and $K\colon J\to\Kl(M)$. Take $J=\catV\times\catD^{\op}$, $G=L$ and
$K=\mathbf R=F_M\circ\Gamma\circ(\id\times\pr_\catU^{\op})$; then $U_M\circ K=R_M$ because
$U_MF_M=M$, and the bijection is the statement. Explicitly, the bijection is the identity on
components, and the naturality square~\eqref{eq:natsquare} of $P$ at
a morphism $m$ is by Lemma~\ref{lem:dirac} the same equation as
$\mathbf R(m)\circ\mathbf P_{v,d}=\mathbf P_{v',d'}\circ\mathbf L(m)$ in $\Kl(M)$.
\end{proof}

\begin{remark}\label{rem:bridgegiry}
For the Giry monad on $\Meas$, the theorem is the bridge theorem~\cite[Thm.~4.4]{vaccarino2026}, whose
proof is the one above written out for $\G$. The Markov-categorical reading of
the right-hand side of the hexagon is a separate matter, which needs a structure on $M$. We call
$\mathbf P$ the \emph{bridged model} of $P$, and from now on we identify the two.
\end{remark}

\begin{remark}\label{rem:detdiagrams}
The functors $\mathbf L$ and $\mathbf R$ take values in the image of $F_M$, so that a model is a
morphism between two \emph{deterministic diagrams} in $\Kl(M)$. Everything that distinguishes the
model from the diagrams it connects is in the components: the diagrams carry the designs, the model
carries the randomness, or the cost, or whatever the monad encodes.
\end{remark}

The bridge is compatible with a change of the covariate scheme, the pair $(\catO,J_\catO)$.

\begin{lemma}\label{lem:restriction}
Let design data over $\catC$ be given, let $J_{\catO'}\colon\catO'\to\cat E$ be a functor from a
category $\catO'$, with comma category $\catD'\coloneqq(J_\catU\downarrow J_{\catO'})$, and let $F\colon\catO'\to\catO$ be a functor with a natural transformation
$j\colon J_{\catO'}\Rightarrow J_\catO\circ F$. Then
\[
F_\catD\colon\catD'\longrightarrow\catD,\qquad
(u,\omega',x)\longmapsto(u,\,F\omega',\,j_{\omega'}\circ x),\qquad
(\varphi,\psi')\longmapsto(\varphi,\,F\psi'),
\]
is a functor with $\pr_\catU\circ F_\catD=\pr'_\catU$ and $\pr_\catO\circ F_\catD=F\circ\pr_{\catO'}$,
where $\pr'_\catU$ and $\pr_{\catO'}$ are the projections of $\catD'$, and for every monad $M$ on $\catC$ and every $M$-model $P$ over the given data, the family
$P'_{v,d'}\coloneqq P_{v,F_\catD d'}$ is an $M$-model over the design data
$(\catU,\catO',J_{\catO'},\Gamma,\Theta\circ F^{\op})$, the \emph{restriction} of $P$ along
$(F,j)$; its bridged model is $\mathbf P'=\mathbf P\circ(\id_\catV\times F_\catD^{\op})$.
\end{lemma}

\begin{proof}
Let $(\varphi,\psi')\colon(u,\omega',x)\to(u_1,\omega'_1,x_1)$ be a morphism of $\catD'$. The comma
condition $x_1\circ J_\catU\varphi=J_{\catO'}\psi'\circ x$ and the naturality of $j$ give
\[
(j_{\omega'_1}\circ x_1)\circ J_\catU\varphi
\;=\;j_{\omega'_1}\circ J_{\catO'}\psi'\circ x
\;=\;J_\catO(F\psi')\circ j_{\omega'}\circ x ,
\]
which is the comma condition for $(\varphi,F\psi')$ in $\catD$; identities and composites are
preserved because $F$ is a functor, and the two identities on the projections are read off the
definition. By Definition~\ref{def:Mmodel} the functors of the data over $\catO'$ are
$L'=\Theta\circ F^{\op}\circ\pr_{\catO'}^{\op}\circ\pr'_2=L\circ(\id_\catV\times F_\catD^{\op})$ and
$R'_M=M\circ\Gamma\circ(\id_\catV\times(\pr'_\catU)^{\op})=R_M\circ(\id_\catV\times F_\catD^{\op})$,
with $\pr'_2$ the projection of $\catV\times(\catD')^{\op}$, the first because
$\pr_\catO\circ F_\catD=F\circ\pr_{\catO'}$ and the second because
$\pr_\catU\circ F_\catD=\pr'_\catU$. Hence $P'=P\circ(\id_\catV\times F_\catD^{\op})$ is the
whiskering of the natural transformation $P\colon L\Rightarrow R_M$ with a functor, which is a
natural transformation $L'\Rightarrow R'_M$, and the same holds for $\mathbf P$ by
Theorem~\ref{thm:bridge}.
\end{proof}

When $j$ is an identity, i.e.\ $J_{\catO'}=J_\catO\circ F$, the restriction is the pullback of a
model along a functor of covariate schemes.

\section{Distribution monads valued in a semiring}\label{sec:semiring}

The theory of the following sections is developed for a general monad $M$. We introduce the multiset monads $\Dmon^+_S$ of Jacobs~\cite[Ex.~2(3)]{jacobs2009} and of Coumans and Jacobs~\cite{coumans2013}, with values in a commutative semiring $S$, and their submonads $\Dmon_S$ of normalised distributions, which are those of~\cite[Ex.~2(4)]{jacobs2009} and are studied as a source of Markov categories by Fritz, Gonda, Perrone and Rischel
\cite[Ex.~3.3]{fritz2023}; for a ring $S$ the monad $\Dmon^+_S$, whose algebras are the $S$-modules, is an exercise in
Mac~Lane~\cite[\S VI.4, Ex.~2]{maclane1998}. Only the monads and the models over them are defined here; what each
property of the general theory amounts to for $\Dmon_S$ is recorded in the section which uses it. 
Throughout, $S$ is a commutative semiring with $1\ne0$, and we
use the vocabulary of Section~\ref{sec:conventions}: entire, zero-sum-free, cancellative, idempotent, semifield.
A finitely supported function $p\colon X\to S$ with $\sum_{x\in X}p(x)=1$ is an \emph{$S$-valued
distribution} on the set $X$, a \emph{distribution} for short when $S$ is understood: a probability
distribution when $S=\R_{\ge0}$, a cost when $S$ is tropical, a subset when $S$ is Boolean
(Example~\ref{ex:threesemirings} below). Two further notions are relative to the normalisation. An
element $c\in S$ is \emph{admissible} if $c+d=1$ for some $d\in S$, i.e.\ if it occurs as a value
of a distribution; a finitely supported family $(a_y)_{y\in Y}$ in $S$ is \emph{admissible} if
$\sum_y a_y+t=1$ for some $t\in S$, i.e.\ if it occurs as part of a distribution.

\subsection{The monads \texorpdfstring{$\Dmon^+_S$ and $\Dmon_S$}{D+S and DS}}

\begin{definition}\label{def:DS}
Let $S$ be a commutative semiring with $1\ne0$. The \emph{multiset monad} $\Dmon^+_S=(\Dmon^+_S,\eta,\mu)$
of $S$ on $\Set$, so named by Coumans and Jacobs~\cite{coumans2013}, and the \emph{distribution
monad} $\Dmon_S=(\Dmon_S,\eta,\mu)$ of $S$, its submonad, consist of the following data.
\begin{enumerate}
\item The functor $\Dmon^+_S\colon\Set\to\Set$ sends a set $X$ to the set
\[
\Dmon^+_SX\;\coloneqq\;\bigl\{\,p\colon X\to S\ :\ \supp p\text{ is finite}\,\bigr\},\qquad
\supp p\;\coloneqq\;\{x\in X:p(x)\ne0\},
\]
of \emph{finitely supported $S$-valued functions} on $X$, and a map $f\colon X\to Y$ to the
\emph{pushforward}
\[
\Dmon^+_Sf\colon\Dmon^+_SX\longrightarrow\Dmon^+_SY,\qquad
(\Dmon^+_Sf)(p)(y)\;\coloneqq\;\sum_{x\in f^{-1}(y)}p(x),
\]
a finite sum; the support of $(\Dmon^+_Sf)(p)$, also written $f_*p$, is contained in
$f(\supp p)$.
\item The unit $\eta\colon\id_\Set\Rightarrow\Dmon^+_S$ has components
$\eta_X\colon X\to\Dmon^+_SX$, $\eta_X(x)\coloneqq\del_x$, where $\del_x(x')\coloneqq[x'=x]$ is the
function which is $1$ at $x$ and $0$ elsewhere, the Iverson bracket taking the values $1$ and $0$
of $S$.
\item The multiplication $\mu\colon\Dmon^+_S\Dmon^+_S\Rightarrow\Dmon^+_S$ has components
$\mu_X\colon\Dmon^+_S\Dmon^+_SX\to\Dmon^+_SX$,
\[
\mu_X(\Phi)(x)\;\coloneqq\;\sum_{p\in\Dmon^+_SX}\Phi(p)\,p(x),
\]
a finite sum, since $\Phi$ is a finitely supported function on the set $\Dmon^+_SX$; the support of $\mu_X(\Phi)$ is
contained in $\bigcup_{p\in\supp\Phi}\supp p$.
\item The symmetric monoidal structure consists of the maps
\[
\nabla_{X,Y}\colon\Dmon^+_SX\times\Dmon^+_SY\longrightarrow\Dmon^+_S(X\times Y),\qquad
\nabla_{X,Y}(p,q)(x,y)\;\coloneqq\;p(x)\,q(y),
\]
with support contained in $\supp p\times\supp q$, and of the map $1\to\Dmon^+_S1$, $*\mapsto\del_*$.
\item For a set $X$, $\Dmon_SX\subseteq\Dmon^+_SX$ is the set of the \emph{normalised}
functions, those with $\sum_{x\in X}p(x)=1$, i.e.\ of the $S$-valued distributions on $X$. The maps $\Dmon^+_Sf$, $\eta_X$, $\mu_X$ and
$\nabla_{X,Y}$ restrict to the normalised functions (Lemma~\ref{lem:DSmonad}(2) below), and
$\Dmon_S$ denotes the restricted data.
\end{enumerate}
A Kleisli morphism $k\colon X\rsq Y$ of $\Dmon^+_S$, i.e.\ a map $k\colon X\to\Dmon^+_SY$, is the
same thing as a function $k\colon X\times Y\to S$, $k(x,y)\coloneqq k(x)(y)$, whose rows
$k(x,\cdot)$ are finitely supported; we call it an \emph{$S$-kernel}, and a \emph{stochastic
$S$-kernel} when its rows are normalised, i.e.\ when it is a Kleisli morphism of $\Dmon_S$.
The Kleisli composite $k'\circ k=\mu_Z\circ\Dmon^+_Sk'\circ k$ of
$k\colon X\rsq Y$ and $k'\colon Y\rsq Z$, and the \emph{product}
$k\otimes k'\coloneqq\nabla_{Y,Y'}\circ(k\times k')\colon X\times X'\rsq Y\times Y'$ of $k\colon X\rsq Y$ and
$k'\colon X'\rsq Y'$, are
\[
(k'\circ k)(x,z)\;=\;\sum_{y\in Y}k(x,y)\,k'(y,z),\qquad
(k\otimes k')\bigl((x,x'),(y,y')\bigr)\;=\;k(x,y)\,k'(x',y'),
\]
and the Dirac kernel of a map $f$ is $\del f(x,y)=[y=f(x)]$.
\end{definition}

Recall that a functor $F$ between symmetric monoidal categories is \emph{lax symmetric monoidal} if
it is equipped with a morphism $F_0\colon I\to F(I)$ and natural morphisms
$F_{X,Y}\colon FX\otimes FY\to F(X\otimes Y)$, compatible with the associativity, unit and symmetry
isomorphisms of the two categories; it is \emph{strict} if $F_0$ and all $F_{X,Y}$ are identities.
A natural transformation $\alpha\colon F\Rightarrow G$ between lax symmetric monoidal functors is
\emph{monoidal} if $\alpha_{X\otimes Y}\circ F_{X,Y}=G_{X,Y}\circ(\alpha_X\otimes\alpha_Y)$ and
$\alpha_I\circ F_0=G_0$ \cite[\S XI.2]{maclane1998}, where the lax functors are called monoidal and
those compatible with the symmetry are called braided. Here both categories are $\Set$ with the
cartesian product, $F_{X,Y}=\nabla_{X,Y}$ and $F_0$ is the map $*\mapsto\del_*$ of
Definition~\ref{def:DS}(4).

\begin{lemma}\label{lem:DSmonad}
Let $S$ be a commutative semiring with $1\ne0$.
\begin{enumerate}
\item $(\Dmon^+_S,\eta,\mu)$ is a monad on $\Set$; the maps $\nabla_{X,Y}$ and $1\to\Dmon^+_S1$ make
the functor $\Dmon^+_S$ lax symmetric monoidal, and $\eta$ and $\mu$ are monoidal natural
transformations.
\item The pushforwards, the unit, the multiplication and the maps $\nabla_{X,Y}$ carry normalised
functions to normalised functions, so that $\Dmon_S$ is a submonad of $\Dmon^+_S$ with the same
monoidal data; $\Dmon_S1=\{1\}$ is a point, while $\Dmon^+_S1=S$ is not.
\item The composite and the product of two stochastic $S$-kernels are stochastic, and the Dirac
kernels are stochastic: the stochastic $S$-kernels are the morphisms of $\Kl(\Dmon_S)$.
\item The unit $\eta$ is monic, so that $F_{\Dmon_S}$ is faithful.
\end{enumerate}
\end{lemma}

\begin{proof}
(1) The structure maps are written out in \cite[Ex.~3.3]{fritz2023} and in
\cite[\S7.5.1; \S5.1 in the arXiv version]{coumans2013}; the verifications, left to the reader in
both, use only the rearrangement of finite sums, the distributivity and, for the symmetry of
$\nabla$ and the monoidality of $\mu$, the commutativity of the product. (2) is the preservation of
the total mass:
$\sum_y\sum_{f(x)=y}p(x)=\sum_xp(x)$,
$\sum_x\sum_p\Phi(p)p(x)=\sum_p\Phi(p)\sum_xp(x)=\sum_p\Phi(p)=1$ when $\Phi$ and all $p$ in its
support are normalised, $\sum_{x,y}p(x)q(y)=\sum_xp(x)\sum_yq(y)$, and $\del_x$ is normalised;
the only function $1\to S$ with sum $1$ takes the value $1$. (3) is (2) read through the
composition and product formulas: $\sum_z\sum_yk(x,y)k'(y,z)=\sum_yk(x,y)\sum_zk'(y,z)=1$, and
likewise for the product. (4) $\del_x=\del_{x'}$ forces $[x=x']=1\ne0$.
\end{proof}

\begin{example}\label{ex:threesemirings}
Three commutative semirings serve as running examples from now on.
\begin{enumerate}
\item The \emph{probabilistic semiring} $\R_{\ge0}=(\R_{\ge0},+,\cdot)$, the nonnegative reals with
the usual operations. It is a zero-sum-free semifield, hence entire and cancellative. A distribution
over $\R_{\ge0}$ is a finitely supported probability distribution, and a
stochastic $\R_{\ge0}$-kernel is a stochastic matrix with finitely supported rows.
\item The \emph{tropical semiring} $\T=([0,\infty],\oplus,\odot)$, with $a\oplus b=\min(a,b)$ and
$a\odot b=a+b$; its zero is $\infty$, its unit is $0$, and $\oplus$ is idempotent. It is entire,
since $a+b=\infty$ forces $a=\infty$ or $b=\infty$; zero-sum-free, since $\min(a,b)=\infty$ forces
$a=b=\infty$; and cancellative, since $a+c=b+c$ with $c<\infty$ forces $a=b$. It is not a
semifield: $a+b=0$ forces $a=b=0$, so the unit is the only invertible element. A function
$c\colon X\to[0,\infty]$ is called a \emph{cost} on $X$, the value $c(x)$ being the cost of $x$ and
$c(x)=\infty$ meaning that $x$ is impossible; it is \emph{normalised} if $\inf_xc(x)=0$: something
is free, or at least arbitrarily cheap, since the infimum need not be attained. In the
sense of $\T$, a cost is finitely supported if it is finite at finitely many points, and it is then
normalised if its minimum is $0$, an infimum over finitely many finite values being a minimum. Thus
a distribution over $\T$ is a normalised cost which is finite at finitely many points, a stochastic $\T$-kernel $k\colon X\rsq Y$ is a
function $k\colon X\times Y\to[0,\infty]$ whose rows are such costs, i.e.\ for finite $X$ and $Y$ a
matrix with entries in $[0,\infty]$ and a $0$ in every row, and the Kleisli composition is the $(\min,+)$ product
$(k'\circ k)(x,z)=\min_y\bigl(k(x,y)+k'(y,z)\bigr)$.
\item The \emph{Boolean semiring} $\B=(\{0,1\},\vee,\wedge)$, i.e.\ $\{0,1\}$ with $1+1=1$. It is an idempotent,
zero-sum-free semifield, hence entire and cancellative. A distribution over $\B$ is the indicator
of a finite nonempty subset, so $\Dmon_\B X$ is the set of finite nonempty subsets of
$X$, a stochastic $\B$-kernel $X\rsq Y$ is a relation in which every $x$ is related to finitely many
and at least one $y$, and the Kleisli composition is the composition of relations.
\end{enumerate}
\end{example}

\subsection{Statistical models over a semiring}\label{sec:modelsoverS}

A \emph{statistical model over $S$} is a $\Dmon_S$-model in the sense of Definition~\ref{def:Mmodel},
with $\catC=\Set$; over design data of power type (Definition~\ref{def:powerdata}) it is a family of
stochastic $S$-kernels
$\mathbf P_{v,d}\colon\Theta(\omega)\times v^u\to S$ such that, for every morphism
$(\varphi,\psi)\colon d\to d'$ of designs and every
$\theta'\in\Theta(\omega')$, $y\in v^u$,
\begin{equation}\label{eq:NUS}
\sum_{y'\in v^{u'},\ \res_\varphi y'=y}\mathbf P_{v,d'}(\theta',y')\;=\;\mathbf P_{v,d}\bigl(\Theta(\psi)\theta',y\bigr),
\end{equation}
together with the scale condition \eqref{cond:NV}. In the three instances of
Example~\ref{ex:threesemirings}: for $S=\R_{\ge0}$ this is a McCullagh--Br\o ns model with finitely
supported components; for $S=\T$ the sum is a minimum and~\eqref{eq:NUS} is the statement that
minimising a cost over the discarded units gives the cost at the smaller design; for $S=\B$ it says
that the projection of the set of possible outcomes is the set of possible outcomes of the smaller
design. Theorem~\ref{thm:bridge} and Proposition~\ref{prop:brons} hold for all of them, since they
hold for every monad. A \emph{statistical model}, with no semiring named, is a $\G$-model, a model
over the Giry monad on $\Meas$ (Section~\ref{sec:hexagon}).

\subsection{Completions: infinite supports without measure theory}\label{sec:complete}

The monads $\Dmon_S$ live on finitely supported functions because the addition of a semiring is a
binary operation: the axioms define the sum of finitely many terms and no other. An infinite sum is
additional structure, which some semirings admit and others do not; when $S$ is equipped with one,
in the sense of the following definition~\cite[Ch.~22]{golan1999}, the restriction to finite supports can be removed, and
this is where the probabilistic and the idempotent cases part ways.

\begin{definition}\label{def:complete}
A commutative semiring $S$ is \emph{complete} if it is equipped with a sum $\sum_{i\in I}a_i\in S$
for every family $(a_i)_{i\in I}$, which for finite $I$ is the iterated sum of $S$
(the empty sum being $0$), such that, for every partition $I=\bigsqcup_jI_j$ and every $b$, $\sum_{i\in I}a_i=\sum_{j\in J}\sum_{i\in I_j}a_i$ and
$b\sum_ia_i=\sum_iba_i$.
\end{definition}

The tropical semiring $\T$ is complete with $\sum=\inf$; the Boolean semiring with $\sum=\sup$;
more generally, every frame, i.e.\ every complete lattice in which binary meets distribute over
arbitrary joins, is a complete semiring with $(\vee,\wedge)$. The semiring $([0,\infty],+,\cdot)$, with $0\cdot\infty=0$,
is complete with the sum of a family defined as the supremum of its finite partial sums. The
last three are \cite[Ex.~22.1 and~22.2, Prop.~22.14]{golan1999}. The
semiring $\R_{\ge0}$ is not complete, since the sum $c$ of countably many terms $1$ would satisfy $c=1+c$. Every complete semiring is
zero-sum-free~\cite[Prop.~22.28]{golan1999}, and then $\sum_ia_i=0$ implies $a_i=0$ for every $i$,
by the partition of the index set into $\{i\}$ and its complement.

\begin{proposition}\label{prop:complete}
Let $S$ be complete. For a set $X$ let $\Dcp_SX\coloneqq S^X$ be the set of all functions
$p\colon X\to S$, made a covariant endofunctor of $\Set$ by the pushforward of Definition~\ref{def:DS}(1), and
$\Dc_SX\subseteq S^X$ the subset of those with $\sum_{x\in X}p(x)=1$. With the formulas of
Definition~\ref{def:DS}, in which the sums are now the sums of $S$, $\Dcp_S$ is a monad on $\Set$
with the monoidal data of Lemma~\ref{lem:DSmonad}, whose Kleisli morphisms are the $S$-kernels with
arbitrary rows, and $\Dc_S$ is a submonad containing $\Dmon_S$, with $\Dc_S1=\{1\}$, whose Kleisli
morphisms are the stochastic $S$-kernels with arbitrary rows. In particular:
\begin{enumerate}
\item for $S=\T$, $\Dc_\T X=\Trop(X)$ is the set of all normalised costs on $X$, and
$\TropStoch\coloneqq\Kl(\Dc_\T)$ is the category of sets and \emph{cost kernels}, the functions
$k\colon X\times Y\to[0,\infty]$ with $\inf_yk(x,y)=0$ for every $x$, composed by
$(k'\circ k)(x,z)=\inf_y(k(x,y)+k'(y,z))$;
\item for $S=\B$, $\Dc_\B$ is the nonempty powerset monad,
and $\Kl(\Dc_\B)$ is the category of sets and total relations, whose restriction to finite sets is
$\FinSetMulti$ \cite[Ex.~2.6 and~3.3]{fritz2020};
\item for $S=([0,\infty],+,\cdot)$, $\Dc_SX$ is the set of countably supported probability
distributions on $X$; the Kleisli
category of $\Dc_S$ is the Markov category of discrete probability of
\cite[Ex.~2.5, footnote~10]{fritz2020}, and $\Dc_S$ is not the Giry monad.
\end{enumerate}
\end{proposition}

\begin{proof}
The pushforward, the multiplication and the monoidal structure are well defined because the sums
exist, and the monad and monoidal-monad equations are the ones of the finite case, whose proofs use,
besides the commutativity of the product, only the rearrangement of sums over partitions and the
distributivity, both of which are postulated for the infinite sums; $\Dc_S1=\{1\}$ since the only function $1\to S$ with sum $1$
takes the value $1$, and $\Dc_S$ is a submonad of $\Dcp_S$ because the pushforward and the
multiplication preserve the total mass, by the same two computations as in
Lemma~\ref{lem:DSmonad}(2) with infinite sums. The identifications in (1)--(3) are the definitions:
a function with infimum $0$ is a normalised cost, a function to $\{0,1\}$ with supremum $1$ is the
indicator of a nonempty set, and a family in $[0,\infty]$ with sum $1$ has countably many nonzero
terms, each positive real being bounded below by $1/n$ for some $n$.
\end{proof}

For a complete $S$, a $\Dc_S$-model over design data of power type is again a family of stochastic
$S$-kernels, now with arbitrary rows, which satisfies~\eqref{eq:NUS}, with the sums of $S$,
and \eqref{cond:NV}.

\section{Models built unit by unit and the Markov structure}\label{sec:markov}

Section~\ref{sec:hexagon} used no property of $M$ and gave no example of a model. This section does
both of the things left out. It assumes $\catC$ cartesian and $M$ commutative, so
that $\Kl(M)$ has a tensor product, discard maps and
a notion of total morphism, and is a Markov category when $M$ is affine (Section~\ref{sec:markovrecall}). It reads the unit-side naturality
condition of the hexagon as marginalisation (Section~\ref{sec:marginalisation}), and defines the
models built unit by unit from a deterministic predictor and a channel, the product models of a
\emph{channel datum}, proving that they are natural in the design when the channel
is total, as it is for every affine $M$ (Section~\ref{sec:productmodels}). When $M$ is commutative but not affine, the same
statement singles out the models with total components, and this is the general form of the
distinction between proper and improper models; the monads of
Section~\ref{sec:semiring} are commutative, and $\Dmon_S$ is affine (Proposition~\ref{prop:DSbasic}).
The examples come last (Section~\ref{sec:examples}). They are the Gaussian linear model over the
Giry monad, where the totality of the channel is automatic, and a binary response over the
tropical semiring, where it is a condition.

Of this material, the Markov structure of the Kleisli categories (Theorem~\ref{thm:fritz}) is that
of Fritz~\cite[\S3]{fritz2020}; the Gaussian linear model, the one-way layout and logistic regression are examples of
McCullagh~\cite[\S\S4.2 and~5]{mccullagh2002} and of~\cite[\S2.3]{vaccarino2026}, and the reading
of~\eqref{cond:NU} as marginalisation is McCullagh's~\cite[p.~1236]{mccullagh2002},
see~\cite[Rem.~2.19]{vaccarino2026} for the Giry monad. What is
new is the channel datum over an arbitrary
commutative monad and Proposition~\ref{prop:product}, in particular its part (3).

\subsection{Kleisli categories as Markov categories}\label{sec:markovrecall}

A \emph{Markov category}, in the sense of Fritz~\cite[Def.~2.1]{fritz2020}, is a symmetric monoidal
category in which every object $X$ carries a commutative comonoid structure, with \emph{copy}
$\copyy_X\colon X\to X\otimes X$ and \emph{discard} $\dell_X\colon X\to I$, compatible with the tensor
product, and such that the discard maps are natural: $\dell_Y\circ f=\dell_X$ for every morphism
$f\colon X\to Y$. If the naturality of discard is dropped, one obtains the \emph{copy-discard
categories} of Cho and Jacobs~\cite[Def.~2.2]{cho2019}. A morphism $f$ of a
copy-discard category $\cat C$ is called \emph{total} if $\dell_Y\circ f=\dell_X$, and \emph{deterministic}
\cite[Def.~10.1]{fritz2020} if $\copyy_Y\circ f=(f\otimes f)\circ\copyy_X$: copying its output is
the same as applying $f$ independently to two copies of the input. The deterministic morphisms
contain the identities and the structure isomorphisms and are closed under composition and under
$\otimes$ \cite[Lemma~10.12 and Remark~10.13]{fritz2020}, so that they form a wide symmetric
monoidal subcategory $\cat C_{\mathrm{det}}$ of $\cat C$. In a copy-discard category a state on $X$ is a
morphism $I\to X$; for the Kleisli categories below, whose unit is $1$, this is the notion of
Section~\ref{sec:conventions}.

Let $\catC$ be a cartesian monoidal category: a category with finite products, with $\times$ as
tensor product and the terminal object $1$ as unit; we say \emph{cartesian} for short. Every object
$X$ of $\catC$ carries a unique
commutative comonoid structure, with the diagonal $\Delta_X\colon X\to X\times X$ as
comultiplication and the unique morphism $!_X\colon X\to1$ as counit. A \emph{commutative monad}
on $\catC$ is a symmetric monoidal monad: a monad $(M,\eta,\mu)$ with natural maps
$\nabla_{X,Y}\colon MX\times MY\to M(X\times Y)$ which, together with $\eta_1\colon1\to M1$, make
$M$ a lax symmetric monoidal functor and $\eta$, $\mu$ monoidal transformations, in the sense
recalled before Lemma~\ref{lem:DSmonad}. The notion and
the name are Kock's; his definition by a strength is equivalent to this one, on a closed category
by \cite[Thm.~2.3]{kock1972} and in general by \cite[Prop.~6.3.10]{brandenburg2014}. The monad is
\emph{affine}, again in Kock's terminology~\cite[Thm.~2.1]{kock1971}, if $M1\cong1$.

\begin{theorem}\label{thm:fritz}
Let $\catC$ be cartesian and $M$ a commutative monad on $\catC$. Then $\Kl(M)$ is a
symmetric monoidal category, with the tensor product of objects given by the product of $\catC$ and
the tensor product of Kleisli morphisms $f\colon A\to MX$, $g\colon B\to MY$ given by
$\nabla_{X,Y}\circ(f\times g)$, and the free functor $F_M\colon\catC\to\Kl(M)$ is strict symmetric
monoidal \cite[Prop.~3.1]{fritz2020}. The comonoid structures of $\catC$, transported along $F_M$,
make $\Kl(M)$ a copy-discard category, with $\copyy_X=\del(\Delta_X)$ and $\dell_X=\del(!_X)$. If
$M$ is affine then $I=1$ is terminal in $\Kl(M)$ and $\Kl(M)$ is a Markov category
\cite[Cor.~3.2]{fritz2020}.
\end{theorem}

For an affine monad, the theorem goes back to Golubtsov~\cite[Thm.~2]{golubtsov2002} and
is stated as \cite[Prop.~3.1]{fritz2023}. The converse holds as well: if
discard is natural, then $1$ is terminal in $\Kl(M)$, so that $\Kl(M)(X,1)=\catC(X,M1)$ is a
singleton for every $X$ and $M1$ is terminal in $\catC$. Thus \emph{affine} and \emph{Markov} are the
same condition on a commutative monad, and we shall speak of the two interchangeably. Following Kock, who reads a commutative monad as a theory of
distributions~\cite{kock2012}, we call a commutative affine monad a \emph{distribution monad}: the
states $I\rsq X$ of its Kleisli category are the elements of $MX$, the distributions on $X$ of the
theory, and its morphisms are the kernels between them. The Giry monad on $\Meas$ is a distribution
monad, and $\Stoch$ is a Markov category \cite[Lemma~4.1 and Cor.~3.2]{fritz2020}; its states on $X$ are
the probability measures
on $X$. In $\Stoch$, the tensor product of two kernels is the product of their values, discarding
a factor is marginalising over it, and every morphism is total.

\begin{proposition}\label{prop:total}
Let $\catC$ be cartesian and $M$ commutative. The total morphisms of $\Kl(M)$ form a wide
symmetric monoidal subcategory $\Kl(M)_{\mathrm{tot}}$ which contains the Dirac kernels and the
copy maps, and which is a Markov category. If $M$ is affine then $\Kl(M)_{\mathrm{tot}}=\Kl(M)$.
\end{proposition}

\begin{proof}
Identities are total, and composites and tensor products of total morphisms are total:
$\dell\circ g\circ f=\dell\circ f=\dell$ and $\dell_{Y\otimes Y'}\circ(f\otimes f')=(\dell_Y\circ f)\otimes(\dell_{Y'}\circ f')=\dell_X\otimes\dell_{X'}=\dell_{X\otimes X'}$,
using the compatibility of discard with the tensor product. Dirac kernels are total because $F_M$
preserves discard, and copy maps are total by the counit law. Hence the total morphisms inherit the
copy-discard structure, and discard is natural among them by definition. The last statement is the
naturality of discard in a Markov category.
\end{proof}

The subcategory of the total morphisms is the category $\mathrm{Caus}(\Kl(M))$ of Cho and Jacobs~\cite[\S7]{cho2019}, who call the total morphisms causal. For a non-affine commutative monad, the Kleisli category is thus a copy-discard category whose Markov part is the subcategory of the total morphisms. This is the general form of the distinction between proper and improper objects in statistics, and we call a Kleisli morphism \emph{proper} if it is total and \emph{improper} otherwise, and a model proper if its components are. The monad $\Dmon^+_S$ is not affine; its largest affine submonad is $\Dmon_S$, and the states of the Markov part are the normalised ones. The next proposition makes this explicit for the monads of Section~\ref{sec:semiring} and shows that $\Dmon_S$ is a distribution monad.

\begin{proposition}\label{prop:DSbasic}
Let $S$ be a commutative semiring with $1\ne0$.
\begin{enumerate}
\item $\Dmon^+_S$ and $\Dmon_S$ are commutative monads on $\Set$, with the monoidal data of
Lemma~\ref{lem:DSmonad}, and the tensor product of Theorem~\ref{thm:fritz} is the product of
kernels of Definition~\ref{def:DS}. The monad $\Dmon_S$ is affine, $\Dmon_S1=\{1\}$, while
$\Dmon^+_S1=S$ is not a point.
\item $\Kl(\Dmon^+_S)$ is a copy-discard category in which $\dell_Y\circ k$ is the row sum
$x\mapsto\sum_yk(x,y)$; its total morphisms are the stochastic $S$-kernels, so that
$\Kl(\Dmon^+_S)_{\mathrm{tot}}=\Kl(\Dmon_S)$ is a Markov category. On finite sets, $\Kl(\Dmon_S)$ is
the Markov category obtained by Fritz from the hypergraph category of $S$-matrices
\cite[Ex.~8.2]{fritz2020}.
\end{enumerate}
\end{proposition}

\begin{proof}
(1) A commutative monad is a symmetric monoidal monad, which is Lemma~\ref{lem:DSmonad}(1)--(2),
and the tensor product of Theorem~\ref{thm:fritz} is $\nabla_{Y,Y'}\circ(k\times k')$ by
definition. (2) By Theorem~\ref{thm:fritz} the Kleisli category of a commutative monad on
$\Set$ is a copy-discard category with $\dell_Y=\del(!_Y)$, and $(\dell_Y\circ k)(x)=\sum_yk(x,y)\cdot1$
by the composition formula. Totality is therefore the normalisation of the rows, and
Proposition~\ref{prop:total} gives the rest; the comparison with \cite[Ex.~8.2]{fritz2020} is the
definition of both sides.
\end{proof}

For $S=\R_{\ge0}$ the first statement of part~(2) is~\cite[Ex.~7.1]{cho2019}.

\subsection{Marginalisation}\label{sec:marginalisation}

Let $\varphi\colon u\hookrightarrow u'$ be an inclusion of units, so that $u'=\varphi(u)\sqcup w$ and
$v^{u'}\cong v^u\times v^w$. The restriction $\res_\varphi$ is the product projection (see Definition \ref{def:powerdata}), and since
$F_M$ is strict monoidal and preserves discard,
\[
\mathbf R(\id_v,(\varphi,\id_\omega)^{\op})\;=\;\del(\res_\varphi)\;=\;\id_{v^u}\otimes\dell_{v^w}
\]
up to the canonical isomorphisms. Thus the naturality condition at $(\id_v,(\varphi,\psi)^{\op})$,
which is \eqref{cond:NU} pasted with \eqref{cond:NO}, reads, for a morphism
$(\varphi,\psi)\colon d\to d'$ of designs,
\begin{equation}\label{eq:NU}
(\id_{v^u}\otimes\dell_{v^w})\circ\mathbf P_{v,d'}\;=\;\mathbf P_{v,d}\circ\del\Theta(\psi),
\end{equation}
and for $\psi=\id$ it is \eqref{cond:NU} itself: \emph{the marginal of the model at the larger
design on the retained units is the model at the subsample}; for general $\psi$ the parameter is
pulled back as well. This reading of \eqref{cond:NU} is available in the Kleisli category of every
commutative monad on a cartesian category, affine or not.

\subsection{Channel data and product models}\label{sec:productmodels}

The regression models of statistics have a common form, a deterministic \emph{predictor}, which
assigns a prediction to a parameter and a covariate value, followed by a
\emph{channel}, which turns a prediction into a state on the response scale, applied independently
to each unit. This is the decomposition of a generalised linear model into its systematic and random
components~\cite[\S2.2]{mccullagh1989} (Remark~\ref{rem:glm} below). It is the form of every morphism of the Gaussian
Markov category of Fritz~\cite[\S6]{fritz2020}, a linear map followed by Gaussian noise
independent of the input. We define it over an arbitrary commutative monad and isolate what makes such families
natural.

\begin{definition}\label{def:channeldatum}
Let $\catC$ be cartesian, $M$ commutative, and let design data of power type over $\catC$ be given
(Definition~\ref{def:powerdata}), the scale $v$ standing for the object $I(v)$ of $\catC$. A
\emph{channel datum} consists of
\begin{enumerate}
\item for every scale $v$, an object $\hat v$ of $\catC$ of \emph{predictions} and a Kleisli morphism
$\kappa_v\colon\hat v\rsq v$, the \emph{channel};
\item for every scale $v$, covariate space $\omega$ and point $a\in J_\catO\omega$, a
morphism $h^{v,\omega}_{a}\colon\Theta(\omega)\to\hat v$ of $\catC$, the \emph{predictor at $a$}, written $h^\omega_a$ when the scale is understood, such that (recall that $\Theta$ is contravariant, and that $\psi(a)$ stands for $J_\catO(\psi)(a)$, as in~\eqref{eq:comma})
\begin{equation}\label{eq:prednat}
h^{\omega}_{a}\circ\Theta(\psi)\;=\;h^{\omega'}_{\psi(a)}\qquad\text{for every }\psi\colon\omega\to\omega'\text{ and }a\in J_\catO\omega.
\end{equation}
\end{enumerate}
For a design $d=(u,\omega,x)$ let $H_{v,d}\coloneqq(h^\omega_{x(i)})_{i\in u}\colon\Theta(\omega)\to\hat v^{\,u}$
be the \emph{prediction vector}, and let
\[
\mathbf P_{v,d}\;\coloneqq\;\kappa_v^{\otimes u}\circ\del H_{v,d}\;\colon\;\Theta(\omega)\rsq v^u
\]
be the \emph{product model} of the datum. Here $\kappa_v^{\otimes u}\colon\hat v^{\,u}\rsq v^u$ is the
tensor power over the finite set $u$, which is well defined by the coherence of the symmetry, is
$\id_1$ for $u=\emptyset$, is equivariant under bijections of $u$ and satisfies
$\kappa_v^{\otimes u'}=\kappa_v^{\otimes u}\otimes\kappa_v^{\otimes w}$ for $u'=u\sqcup w$, up to
canonical isomorphisms.
\end{definition}

By~\eqref{eq:prednat} the predictors at a scale $v$ form a natural transformation from $J_\catO$ to
$\omega\mapsto\catC(\Theta(\omega),\hat v)$, a functor $\catO\to\Set$. In $\Set$ or $\Meas$, $h^\omega_a(\theta)=h_\theta(a)$ is the prediction of the parameter $\theta$ at
the covariate value $a$, and the predictors pull back along the changes
of covariates: $h_{\Theta(\psi)\theta'}=h_{\theta'}\circ\psi$. When $\catC=\Set$, a prediction is
\emph{reachable} if it is a value of some $h^\omega_a$.

\begin{proposition}\label{prop:product}
Let $\catU=\FinSet_{\mathrm{inj}}$ and let a channel datum be given.
\begin{enumerate}
\item The product model is natural at every morphism $(\varphi,\psi)$ of $\catD$ with $\varphi$
bijective, and in particular over the morphisms $(\id_u,\psi)$: condition \eqref{cond:NO} holds with no
hypothesis on the channel.
\item If the channel $\kappa_v$ is total for every $v$, then the product model is natural at every morphism of
$\catD$ with $\varphi$ injective, hence at every morphism of $\catD$: it satisfies \eqref{cond:NU} and
\eqref{cond:NO}, and it is an $M$-model whenever \eqref{cond:NV} holds, which is automatic when $\catV$ is
discrete. In particular, when $M$ is affine, every channel datum with $\catV$ discrete defines an
$M$-model.
\item At a scale $v$, the product model is natural at every subsample inclusion if and only if
$\kappa_v\circ\del h^\omega_a$ is total for every $\omega$ and every $a\in J_\catO\omega$. For
$M=\Dmon^+_S$, the multiset monad of Section~\ref{sec:semiring} for a commutative semiring $S$,
this says that $\sum_y\kappa_v(\hat y,y)=1$ at every reachable prediction $\hat y$.
\end{enumerate}
\end{proposition}

\begin{proof}
Fix $v$ and let $(\varphi,\psi)\colon d\to d'$ with $d=(u,\omega,x)$, $d'=(u',\omega',x')$ and
$\varphi$ injective, $u'=\varphi(u)\sqcup w$. The right-hand side of~\eqref{eq:NU} is
$\kappa^{\otimes u}\circ\del H_{v,d}\circ\del\Theta(\psi)=\kappa^{\otimes u}\circ\del(H_{v,d}\circ\Theta(\psi))$,
and by~\eqref{eq:prednat} and the comma condition~\eqref{eq:comma},
\[
H_{v,d}\circ\Theta(\psi)=\bigl(h^\omega_{x(i)}\circ\Theta(\psi)\bigr)_{i\in u}=\bigl(h^{\omega'}_{\psi x(i)}\bigr)_{i\in u}=\bigl(h^{\omega'}_{x'(\varphi i)}\bigr)_{i\in u}=\pr_u\circ H_{v,d'},
\]
where $\pr_u\colon\hat v^{u'}\to\hat v^{u}$ is the projection. The left-hand side of~\eqref{eq:NU} is
\[
(\id\otimes\dell_{v^w})\circ\kappa^{\otimes u'}\circ\del H_{v,d'}
=\bigl(\kappa^{\otimes u}\otimes(\dell_v\circ\kappa)^{\otimes w}\bigr)\circ\del H_{v,d'} .
\]
If $w=\emptyset$, the two sides agree, which proves (1). If $\kappa$ is total, then
$(\dell_v\circ\kappa)^{\otimes w}=\dell_{\hat v}^{\otimes w}=\dell_{\hat v^w}$ and the left-hand side
becomes $\kappa^{\otimes u}\circ(\id\otimes\dell_{\hat v^w})\circ\del H_{v,d'}=\kappa^{\otimes u}\circ\del(\pr_u\circ H_{v,d'})$,
which is the right-hand side; this proves (2), and the particular case follows from
Proposition~\ref{prop:total}. For (3), suppose first that the product model is natural at the
subsample inclusions, and let $a\in J_\catO\omega$. Take the design $d'=(\{j\},\omega,x')$ with one
unit and $x'(j)=a$, the design $d=(\emptyset,\omega,\emptyset)$ with no unit, at which
$\mathbf P_{v,d}=\del(!_{\Theta(\omega)})=\dell_{\Theta(\omega)}$, and the inclusion
$\emptyset\hookrightarrow\{j\}$: equation~\eqref{eq:NU} with $\psi=\id$ reads
$\dell_v\circ\kappa\circ\del h^\omega_a=\dell_{\Theta(\omega)}$, so that $\kappa\circ\del h^\omega_a$
is total. Conversely, suppose that these composites are total, and write
$H_w\coloneqq(h^{\omega'}_{x'(j)})_{j\in w}$, so that $H_{v,d'}=(\pr_u\circ H_{v,d'},H_w)$. Since
$F_M$ is strict monoidal and preserves copy,
$\del H_{v,d'}=\bigl(\del(\pr_u\circ H_{v,d'})\otimes\del H_w\bigr)\circ\copyy_{\Theta(\omega')}$ and
\[
(\dell_v\circ\kappa)^{\otimes w}\circ\del H_w
\;=\;\bigotimes_{j\in w}\bigl(\dell_v\circ\kappa\circ\del h^{\omega'}_{x'(j)}\bigr)\circ\copyy^{(w)}
\;=\;\dell_{\Theta(\omega')}^{\otimes w}\circ\copyy^{(w)}\;=\;\dell_{\Theta(\omega')},
\]
where $\copyy^{(w)}\colon\Theta(\omega')\rsq\Theta(\omega')^{w}$ is the Dirac kernel of the diagonal.
The left-hand side of~\eqref{eq:NU} is therefore
$\bigl((\kappa^{\otimes u}\circ\del(\pr_u\circ H_{v,d'}))\otimes\dell_{\Theta(\omega')}\bigr)\circ\copyy_{\Theta(\omega')}=\kappa^{\otimes u}\circ\del(\pr_u\circ H_{v,d'})$
by the counit law, which is the right-hand side. For $M=\Dmon^+_S$ the composite
$\dell_v\circ\kappa\circ\del h^\omega_a$ is the function $\theta\mapsto\sum_y\kappa(h^\omega_a(\theta),y)$,
by Lemma~\ref{lem:dirac} and Proposition~\ref{prop:DSbasic}(2), and $\dell_{\Theta(\omega)}$ is the
constant $1$.
\end{proof}

Proposition~\ref{prop:product}(2) makes the reason for the naturality of a product model
explicit: the marginal of a product of unit factors is the product of the retained factors
\emph{because the discarded factors are total}. In
$\Stoch$ totality is the axiom ``a Markov kernel has total mass one''; it is invisible, and a
product model over the Giry monad cannot fail to be natural on this account. Over $\Dmon^+_\T$ it is
the condition $\min_y\kappa(\hat y,y)=0$ on the channel, that every prediction has a free response,
and over $\Dmon^+_\B$ the condition that every prediction admits at least one possible response;
neither is automatic (Example~\ref{ex:tropbinary} below), and by (3) both are necessary at every
reachable prediction as well as sufficient. A product model is thus natural at
the subsample inclusions exactly when it is proper, since \eqref{eq:NU} at the inclusion of the
empty sample in a design is the totality of the component at that design. The injectivity of
$\varphi$ cannot be dropped: if two units have the same image, their responses are equal, not
independent, and the naturality square~\eqref{eq:natsquare} at such a map holds only if the
composites $\kappa_v\circ\del h^\omega_a$ are deterministic.

\subsection{Examples}\label{sec:examples}

We begin with the Giry monad. Here $\catC=\Meas$ and $M=\G$, so that $\Kl(\G)=\Stoch$ and a
Kleisli morphism $X\rsq Y$ is a Markov kernel; for a $\G$-model we write
$P_{v,d}(\cdot\mid\theta)$ for the law of the responses at the parameter $\theta$.

\begin{example}\label{ex:linear}
The \emph{Gaussian linear model} is the product model of the following channel datum. The design
data are of power type (Definition~\ref{def:powerdata}), with
$\catO=\mathrm{Vect}^{\mathrm{fd}}_\R$, the finite-dimensional real vector spaces, the
\emph{covariate spaces}, and all linear maps: a morphism $\psi\colon\omega'\to\omega$ is the
inclusion of the covariates of a submodel, a linear recoding of the covariates, or a composite of
such. $\catV$ has a single object and only its identity, and $I$ sends the object to $\R$ with its
Borel $\sigma$-algebra, so that \eqref{cond:NV} is empty; we write $\R$ for this scale as well, as
McCullagh does. A design $(u,\omega,x)$ assigns to each unit its covariate vector $x(i)\in\omega$;
once a basis of $\omega\cong\R^p$ and an enumeration of $u$ are chosen it is the $n\times p$
\emph{design matrix} $X$ whose $i$-th row is $x(i)$. The parameter functor is the dual,
$\Theta(\omega)=\omega^*\times\R_{>0}$ with $\Theta(\psi)(\beta,\sigma^2)=(\beta\circ\psi,\sigma^2)$:
a parameter is a linear functional on the covariate space, the \emph{regression coefficients}, and
a variance. The predictions are $\hat v=\R\times\R_{>0}$, the predictor is
$h^\omega_a(\beta,\sigma^2)=(\beta(a),\sigma^2)$, for which~\eqref{eq:prednat} reads
$(\beta\circ\psi)(a)=\beta(\psi(a))$, and the channel is $\kappa(t,\sigma^2)=\Norm(t,\sigma^2)$. The
product model is
\begin{equation}\label{eq:linmodel}
P_{\R,d}(\cdot\mid\beta,\sigma^2)\;=\;\bigotimes_{i\in u}\Norm\bigl(\beta(x(i)),\sigma^2\bigr)\;=\;\Norm_n\bigl(X\beta,\sigma^2I_n\bigr)\qquad\text{on }\R^u,
\end{equation}
the second expression in coordinates, with $\beta$ the column vector of the coefficients; when
the variance $\sigma_0^2$ is known one takes $\Theta(\omega)=\omega^*$, $\hat v=\R$,
$h^\omega_a(\beta)=\beta(a)$ and $\kappa(t)=\Norm(t,\sigma_0^2)$. The channel is a Markov kernel,
hence total, and~\eqref{eq:linmodel} is a $\G$-model by Proposition~\ref{prop:product}(2). In
coordinates, \eqref{cond:NU} says that the marginal of $\Norm_n(X\beta,\sigma^2I_n)$ on a subsample
is $\Norm_{n'}(X'\beta,\sigma^2I_{n'})$, with $X'$ the matrix of the retained rows: removing units
is removing rows of the design matrix, and the coefficients are untouched. For a linear map
$\psi\colon\omega'\to\omega$ with matrix $\Psi$ and a design over $\omega'$ with matrix $X'$, the
design read in $\omega$ has matrix $X=X'\Psi^\top$, and \eqref{cond:NO} says that
$\Norm_n(X\beta,\sigma^2I_n)=\Norm_n(X'(\Psi^\top\beta),\sigma^2I_n)$, where $\Psi^\top\beta$ is the
coordinate vector of $\beta\circ\psi$. A linear recoding of the covariates is thus compensated by
the dual recoding of the coefficients, and the law of a design whose covariate vectors lie in a
subspace depends on $\beta$ only through its restriction to the subspace, the parameter of the
submodel.

Two variants of the model are used in the sequel.
\begin{enumerate}
\item \emph{The Gaussian one-way layout.} Let $\catO_{\mathrm{lab}}$ be the full subcategory of
$\FinSet$ of the finite nonempty sets, the \emph{treatment label sets}; a morphism merges, selects
or relabels treatments, and a design is a treatment assignment. The \emph{dummy coding} is the
functor $F\colon\catO_{\mathrm{lab}}\to\mathrm{Vect}^{\mathrm{fd}}_\R$ which sends $\omega$ to the
free vector space $\R^\omega$ with basis $(e_a)_{a\in\omega}$ and $\psi$ to its linear extension
$e_a\mapsto e_{\psi(a)}$, with the natural maps $j_\omega\colon\omega\to\R^\omega$, $a\mapsto e_a$.
The one-way layout is the restriction of the linear model along $(F,j)$, a $\G$-model over
$\catO_{\mathrm{lab}}$ by Lemma~\ref{lem:restriction}. Writing $\mu_a=\beta(e_a)$, its parameter
functor is $\Theta(\omega)=\R^\omega\times\R_{>0}$ with
$\Theta(\psi)(\mu,\sigma^2)=(\mu\circ\psi,\sigma^2)$, a vector of \emph{group means} and a common
variance, its predictor is $h^\omega_a(\mu,\sigma^2)=(\mu_a,\sigma^2)$, and the model is
$P_{\R,d}(\cdot\mid\mu,\sigma^2)=\bigotimes_{i\in u}\Norm(\mu_{x(i)},\sigma^2)$ on $\R^u$. At the
merge $\{a,b\}\to\{*\}$, \eqref{cond:NO} says that the model with one treatment is the model with
two treatments on the diagonal $\mu_a=\mu_b$, the nested hypothesis of no treatment effect. The
functor $F$ is faithful and not full, and the finiteness of the hom-sets of
$\catO_{\mathrm{lab}}$, on which the cohomological and Bayesian computations
of~\cite[\S\S6 and~8]{vaccarino2026} rest, is lost in $\mathrm{Vect}^{\mathrm{fd}}_\R$.
\item \emph{Logistic regression}. The covariate spaces are those of the linear model,
$\Theta(\omega)=\omega^*$ with $\Theta(\psi)\beta=\beta\circ\psi$, and $\catV$ has two objects
$\mathbf 2$ and $\mathbf 1$, which $I$ sends to the label set $\{0,1\}$ and to the point $\{*\}$
with their discrete $\sigma$-algebras, and one morphism $!\colon\mathbf2\to\mathbf1$ besides the
identities, the coarsening which forgets the label. The predictions are $\R$ at both scales, the
predictor is the linear score $h^\omega_a(\beta)=\beta(a)$, and the channels are
$\kappa_{\mathbf 2}(t)=\Bern(\expit t)$, with $\expit(t)=(1+e^{-t})^{-1}$, and the unique kernel
$\kappa_{\mathbf 1}$ into the point. The product model is
$P_{\mathbf 2,d}(\cdot\mid\beta)=\bigotimes_{i\in u}\Bern(\expit\beta(x(i)))$ on $\{0,1\}^u$ at the
scale $\mathbf2$, and the unique probability measure on the point $\{*\}^u$ at the scale
$\mathbf1$. Both channels are total, so that \eqref{cond:NU} and \eqref{cond:NO} hold by
Proposition~\ref{prop:product}(2), and \eqref{cond:NV} at $!$ holds because every probability
measure pushes forward to the unique one on a point. This is the only kind of scale morphism which
the examples use (Remark~\ref{rem:scale} below).
\end{enumerate}
\end{example}

\begin{remark}\label{rem:glm}
The generalised linear models~\cite[\S2.2]{mccullagh1989} are channel data
over the Giry monad, with the covariate spaces of Example~\ref{ex:linear}, a single scale $v$ with only its identity and
$I(v)\subseteq\R$ a Borel set, and the parameter functor $\Theta(\omega)=\omega^*\times\Phi$,
$\Theta(\psi)(\beta,\phi)=(\beta\circ\psi,\phi)$. The channel is a Markov kernel
$\kappa\colon\mathcal M\times\Phi\rsq v$ formed by the laws of an exponential dispersion family,
which are indexed by their mean $\mu$, in an open interval $\mathcal M\subseteq\R$, and by a
dispersion $\phi\in\Phi\subseteq\R_{>0}$. The predictor is
$h^\omega_a(\beta,\phi)=(g^{-1}(\beta(a)),\phi)$, where $\eta=\beta(a)$ is the \emph{linear
predictor} and the \emph{link} $g$ is a diffeomorphism of $\mathcal M$ onto $\R$. The channel is
total, so that the product model is a $\G$-model by Proposition~\ref{prop:product}(2). The
Gaussian linear model is the case of the normal laws with the identity link, and logistic
regression, with its scale $\mathbf1$ added, that of the Bernoulli laws with the logit link
$g=\expit^{-1}$.

Condition~\eqref{eq:prednat} reads $g^{-1}((\beta\circ\psi)(a))=g^{-1}(\beta(\psi(a)))$ and holds
for every $g$: the three naturality conditions constrain the predictor through~\eqref{eq:prednat}
alone, and they do not see the link. The hexagon imposes the requirement that $g$ be onto $\R$: a nonzero functional on $\omega$ takes every real value, so a link whose range is a proper
interval, such as the identity link of a Poisson model or the reciprocal link of a gamma model,
admits no parameter functor with a nonzero coefficient, and the restriction of the linear predictor which such links require
in practice is not a naturality condition. The form with an intercept has for $\catO$ the
finite-dimensional real affine spaces and affine maps, and $\Theta(\omega)=\omega^\sharp\times\Phi$ with
$\omega^\sharp$ the space of affine functionals on $\omega$.
\end{remark}

A family indexed by the designs which is not a product model can also fail to be a model.

\begin{example}\label{ex:nonexamples}
Two families indexed by the designs fail to be models
\cite[Ex.~2.17 and~2.18]{vaccarino2026}. They are \emph{empirical centring} in the Gaussian linear
model (Example~\ref{ex:linear}), where the covariate vector of each unit is centred at the mean
$\bar x_d$ of the sample, and \emph{normalisation across the sample} in logistic regression
(Example~\ref{ex:linear}(2)), a softmax taken over the units. Both fail \eqref{cond:NU}, so that by Proposition~\ref{prop:product}(2) they are not product models; in both, the predictor at a unit
depends on the covariates of the other units, against the form of $H_{v,d}$.
\end{example}

\begin{remark}\label{rem:scale}
Naturality in the scale, condition \eqref{cond:NV}, is a separate matter which depends on how the
channels and the predictors at different scales are related. For the product models, over every
commutative monad, \eqref{cond:NV} holds at $\alpha\colon v\to v'$ if and only if
\[
\del(I(\alpha))\circ\kappa_v\circ\del h^{v,\omega}_a\;=\;\kappa_{v'}\circ\del h^{v',\omega}_a
\qquad\text{for every }\omega\text{ and every }a\in J_\catO\omega ,
\]
a condition on the channel after the predictor at one unit, as in Proposition~\ref{prop:product}(3): the 
designs with one unit give necessity and the tensor product the sufficiency. When the
predictors correspond under a map $\hat\alpha\colon\hat v\to\hat v'$ of predictions,
$h^{v',\omega}_a=\hat\alpha\circ h^{v,\omega}_a$, it follows from a condition on the channels alone,
$\del(I(\alpha))\circ\kappa_v=\kappa_{v'}\circ\del(\hat\alpha)$. The Gaussian linear model
is not natural over a one-object $\catV$ whose endomorphisms $I$ sends to the affine maps
$\alpha(y)=ay+b$ of $\R$: since $\Theta$ does not depend on $\catV$, \eqref{cond:NV} would ask
$\bigotimes_i\Norm(a\beta(x(i))+b,a^2\sigma^2)$ to equal $\bigotimes_i\Norm(\beta(x(i)),\sigma^2)$ at
the same parameter, which holds only for $(a,b)=(1,0)$. With McCullagh's distinct objects for
distinct scales, naturality at a conversion $\alpha\colon v\to v'$ is instead obtained by defining
$\mathbf P_{v',d}\coloneqq\del(I(\alpha)^u)\circ\mathbf P_{v,d}$, as~\cite[\S4]{vaccarino2026} does for a model
whose responses are quantised, and then it expresses nothing about the parameter. Either way the
affine equivariance of the model, the statement that it is a fixed point of an action on the
parameter, is not a naturality in the hexagon, where $\Theta$ is defined on $\catO^{\op}$ alone; it
is one in McCullagh's formulation, where the parameter depends on the response scale as
well~\cite[\S4.7]{mccullagh2002}, see~\cite[Rem.~2.14]{vaccarino2026}. This is why $\catV$ is taken
discrete in the regression examples, apart from the coarsening to a point of
Example~\ref{ex:linear}(2), at which \eqref{cond:NV} holds for every model over an affine monad, a
point carrying one state.
\end{remark}

We turn to the tropical semiring. Here $\catC=\Set$ and $M=\Dmon^+_\T$ is the multiset monad of
$\T$ (Example~\ref{ex:threesemirings}(2)), which sends a set $X$ to the set of costs on $X$
finite at finitely many points, normalised or not, and is commutative and not affine
(Proposition~\ref{prop:DSbasic}). A Kleisli morphism is a $\T$-kernel, a function with values in
$[0,\infty]$; the tensor product of two kernels is their sum; discarding a factor is minimising
over it, and a kernel is total when each row has minimum~$0$.

\begin{example}\label{ex:tropbinary}
Take the covariate spaces, the parameter functor $\Theta(\omega)=\omega^*$ and the predictor
$h^\omega_a(\beta)=\beta(a)$ of logistic regression (Example~\ref{ex:linear}(2)), regarded as sets
and maps, a single scale $v$ with only its identity and the binary responses $I(v)=\{\pm1\}$, the predictions
$\hat v=\R$, the \emph{scores}, and as channel a function
$\kappa\colon\R\times\{\pm1\}\to[0,\infty)$, the value $\kappa(t,y)$ being the cost of the response
$y$ at the score $t$. The product model is
\[
\mathbf C_d(\beta,y)\;=\;\sum_{i\in u}\kappa\bigl(\beta(x(i)),y_i\bigr),\qquad d=(u,\omega,x),\ \beta\in\omega^*,\ y\in\{\pm1\}^u .
\]
Every score is reachable, so that by Proposition~\ref{prop:product}(3) the family is natural at
the subsample inclusions if
and only if $\min_y\kappa(t,y)=0$ for every $t\in\R$, i.e.\ if and only if at every score one of the
two responses is free. The \emph{perceptron cost} $\kappa(t,y)=\max(0,-yt)$ satisfies the
condition, a response on the side of its score being free and one on the wrong side costing $|t|$;
its product model is natural by Proposition~\ref{prop:product}(2), and since its components are
total it is a $\Dmon_\T$-model (Proposition~\ref{prop:DSbasic}(2)), a statistical model over $\T$
in the sense of Section~\ref{sec:modelsoverS}. The \emph{logistic cost}
$\kappa(t,y)=\log(1+e^{-yt})$ does not satisfy it, since $\min_y\kappa(t,y)=\log(1+e^{-|t|})$ is
positive at every score. Discarding a unit $j$ from a design leaves the residual cost
$\log(1+e^{-|\beta(x(j))|})$, which is positive, so that \eqref{cond:NU} fails at every
proper subsample; it depends on $\beta$ as well. This cost is the negative logarithm of the Bernoulli channel of logistic
regression written on the labels $\pm1$, $e^{-\kappa(t,y)}=\expit(yt)$, which is total over the
Giry monad since $\expit(t)+\expit(-t)=1$.
\end{example}

\section{Deterministic morphisms and representability}\label{sec:det}

The Dirac kernels are deterministic, since $F_M$ preserves copy. The converse is a property of the
monad, and it is needed at several places: to identify the deterministic morphisms of $\Kl(M)$ with
maps, to compare the comma category of Br\o ns with the arrows of $\Kl(M)$, and to read the
deterministic quantities of a model as functionals of the parameter.

\begin{definition}\label{def:diracdet}
A commutative affine monad $M$ on a cartesian category $\catC$ has \emph{Dirac determinism} if the
canonical functor $\catC\to\Kl(M)_{\mathrm{det}}$ is an isomorphism of categories, i.e.\ if $F_M$ is
faithful and every deterministic morphism of $\Kl(M)$ is a Dirac kernel. The same is then said of
$\Kl(M)$, as the Kleisli category of $M$.
\end{definition}

Dirac determinism is a condition under which $\catC$ and $M$ are recovered from $\Kl(M)$ in the
following sense, due to Fritz, Gonda, Perrone and Rischel~\cite{fritz2023}. A \emph{distribution
object} for an object $X$ of a Markov category $\cat C$ is an object $PX$ together with a morphism
$\samp_X\colon PX\rsq X$, the \emph{sampling map}, such that for every object $A$ the composition
with $\samp_X$ is a bijection from the deterministic morphisms $A\to PX$ to the morphisms
$A\rsq X$: every morphism into $X$ is represented by a unique deterministic morphism into $PX$. A
Markov category is \emph{representable} if every object has a distribution object; then
$X\mapsto PX$ extends to a right adjoint of the inclusion $\cat C_{\mathrm{det}}\hookrightarrow\cat C$
with counit $\samp$ \cite[Def.~3.7, Lemma~3.9, Def.~3.10]{fritz2023}. The name is that of the
examples: in $\Kl(M)$ for a distribution monad $M$, the candidate for $PX$ is $MX$, the object of
distributions on $X$ of Section~\ref{sec:markovrecall}, with the Kleisli morphism represented by
$\id_{MX}$ as the sampling map, and the next theorem gives a condition under which the candidate works.

\begin{theorem}\label{thm:fgpr}
Let $M$ be a commutative affine monad on a cartesian category $\catC$.
\begin{enumerate}
\item $M$ has Dirac determinism if and only if, for every object $X$, the square
\[
\begin{tikzcd}[column sep=3.5em,row sep=2.2em]
X\arrow[r,"\eta_X"]\arrow[d,"(\eta_X{,}\eta_X)"'] & MX\arrow[d,"M(\id{,}\id)"]\\
MX\times MX\arrow[r,"\nabla_{X,X}"'] & M(X\times X)
\end{tikzcd}
\]
is a pullback \cite[Prop.~3.4]{fritz2023}.
\item A Markov category $\cat C$ is representable if and only if it is isomorphic, as a Markov
category, to $\Kl(P)$ for a commutative affine monad $P$ on the cartesian category $\cat C_{\mathrm{det}}$ \cite[Remark~10.13]{fritz2020}, with $P$ satisfying the
pullback condition of (1) \cite[Thm.~3.19]{fritz2023}.
\end{enumerate}
Consequently, if $M$ has Dirac determinism then $\Kl(M)$ is representable, with distribution object
$MY$ and with sampling map $\samp_Y\colon MY\rsq Y$ the Kleisli morphism represented by $\id_{MY}$,
which is the counit of the Kleisli adjunction.
\end{theorem}

In words, the pullback condition says that the only states which are independent of themselves are the Dirac states.
In $\Stoch$, a kernel is deterministic if and only if each of its values is a $\{0,1\}$-valued
probability measure \cite[Ex.~10.4]{fritz2020}. On standard Borel spaces such a measure is a Dirac
measure, so the Giry monad has Dirac determinism \cite[Ex.~10.5]{fritz2020} and
$\BorelStoch$ is representable \cite[Ex.~3.2 and~3.22]{fritz2023}; on arbitrary measurable spaces
it does not, because a $\{0,1\}$-valued probability measure need not be a Dirac measure
\cite[Ex.~10.4]{fritz2020}. The monads
$\Dmon_S$ have Dirac determinism, on all sets, for every entire $S$
(Proposition~\ref{prop:entire} below).

\begin{proposition}\label{prop:arrow}
Let $M$ be a commutative affine monad on a cartesian category $\catC$, and let
$\Arr_{\mathrm{det}}(\Kl(M))$ be the category whose objects are the Kleisli morphisms
$p\colon X\rsq Y$ and whose morphisms $p\to p'$ are the pairs $(r,f)$ of deterministic morphisms of
$\Kl(M)$ with $f\circ p=p'\circ r$. The functor
\[
\StatMod_M=(\id_\catC\downarrow M)\longrightarrow\Arr_{\mathrm{det}}(\Kl(M)),\qquad(r,f)\longmapsto(\del r,\del f),
\]
is well-defined and bijective on objects; it is faithful if and only if $F_M$ is faithful, and it is
an isomorphism of categories if and only if $M$ has Dirac determinism.
\end{proposition}

\begin{proof}
A morphism $(r,f)$ of the comma category satisfies $Mf\circ p=p'\circ r$ in $\catC$, which by
Lemma~\ref{lem:dirac} is $\del f\circ p=p'\circ\del r$ in $\Kl(M)$; Dirac kernels are deterministic,
so the functor is well defined, and it is the identity on objects. It is faithful if and only if
$F_M$ is, since $(r,r)$ and $(r',r')$ are morphisms $(X,X,\eta_X)\to(X',X',\eta_{X'})$ with the same
image when $\del r=\del r'$, and it is full if and only if every deterministic morphism is a Dirac
kernel, since the legs of a square in $\Arr_{\mathrm{det}}$ are arbitrary deterministic morphisms
and $(\varphi,\varphi)$ is a morphism $\id_Y\to\id_{Y'}$ of $\Arr_{\mathrm{det}}$ for every
deterministic $\varphi\colon Y\rsq Y'$.
\end{proof}

\begin{remark}\label{rem:arrowgiry}
For the Giry monad on $\Meas$, where Dirac determinism fails in general, the comparison of the
category of statistical models of Br\o ns with the arrows of $\Stoch$ holds on the objects which
satisfy two regularity hypotheses, essentially that the $\{0,1\}$-valued measures on the parameter
set and on the sample space are the Dirac measures; this is worked out in~\cite[Prop.~A.4]{vaccarino2026}
and not used here.
\end{remark}

\subsection{The case of the monads \texorpdfstring{$\Dmon_S$}{DS}}\label{sec:detDS}

\begin{proposition}\label{prop:entire}
The monad $\Dmon_S$ has Dirac determinism if and only if $S$ is not a product of two nonzero
semirings, that is, if and only if $1$ is not the sum of two nonzero elements whose product is $0$.
This is the case when $S$ is entire. The deterministic morphisms of $\Kl(\Dmon_S)$ are then the
Dirac kernels and $\Kl(\Dmon_S)_{\mathrm{det}}=\Set$; consequently $\Kl(\Dmon_S)$ is representable,
with distribution object $\Dmon_SY$, the set of distributions on $Y$, with the evaluation
$\samp_Y(p,y)=p(y)$ as sampling map, and $\StatMod_{\Dmon_S}\cong\Arr_{\mathrm{det}}(\Kl(\Dmon_S))$.
\end{proposition}

\begin{proof}
If $e+e'=1$ and $ee'=0$ then $e=e(e+e')=e^2$ and likewise $e'=e'^2$, and $a\mapsto(ae,ae')$ is an
isomorphism of $S$ onto the product of the semirings $Se$ and $Se'$, with inverse
$(b,b')\mapsto b+b'$; conversely, $(1,0)$ and $(0,1)$ are such a pair in a product, so that the two
conditions agree. By the formulas of Definition~\ref{def:DS}, a stochastic $S$-kernel $k$ is
deterministic if and only if $k(x,y)k(x,y')=[y=y']k(x,y)$ for all $x,y,y'$, that is, if and only if
the values of each of its rows are pairwise orthogonal, the values of a normalised row $r$ with
this property being multiplicatively idempotent since $r(y)=r(y)\sum_{y'}r(y')=r(y)^2$. If such a row has two nonzero
values $r(y_1)$ and $r(y_2)$, then $e=r(y_1)$ and $e'=\sum_{y\ne y_1}r(y)$ satisfy $e+e'=1$ and
$ee'=0$, with $e'\ne0$ because $e'r(y_2)=r(y_2)$. Hence, if $S$ is not a product, a deterministic
row has one nonzero value, which is $1$, and every deterministic kernel is a Dirac kernel;
$F_{\Dmon_S}$ is faithful by Lemma~\ref{lem:DSmonad}(4). Conversely, for $e,e'\ne0$ with $e+e'=1$
and $ee'=0$ the state $e\,\del_a+e'\del_b$ on a set with two points $a\ne b$ is deterministic and
is not a Dirac state, as in \cite[Ex.~3.5]{fritz2023}. An entire semiring has no such pair, and for it the pullback condition of
Theorem~\ref{thm:fgpr}(1) is verified in \cite[Prop.~3.6]{fritz2023}. The rest is the last
statement of Theorem~\ref{thm:fgpr} and Proposition~\ref{prop:arrow}.
\end{proof}

For a morphism $p\colon T\rsq A$ of a Markov category, two morphisms $f,g\colon A\rsq X$ are
\emph{$p$-almost surely equal}, $p$-a.s.\ equal for short \cite[Def.~13.1]{fritz2020}, if
\[
(\id_A\otimes f)\circ\copyy_A\circ p\;=\;(\id_A\otimes g)\circ\copyy_A\circ p .
\]

\begin{proposition}\label{prop:ascompat}
Suppose that cancellation holds at the admissible elements of $S$
(Section~\ref{sec:semiring}), the elements $c$ with $c+d=1$ for some $d\in S$: if $c\ne0$ is
admissible and $ac=bc$, then $a=b$. This holds in particular if $S$ is cancellative. Then $S$ is
not a product of two nonzero semirings, so that $\Kl(\Dmon_S)$ is representable
(Proposition~\ref{prop:entire}), and it is almost-surely-compatibly representable in the sense of
\cite[Def.~3.21]{fritz2023}: for all sets $T$, $A$ and $X$, every $p\colon T\rsq A$ and $f,g\colon A\rsq X$,
\[
f\;=\;g\quad p\text{-a.s.}\qquad\Longleftrightarrow\qquad \del f^\sharp\;=\;\del g^\sharp\quad p\text{-a.s.},
\]
where $f^\sharp,g^\sharp\colon A\to\Dmon_SX$ are the maps representing $f$ and $g$.
\end{proposition}

\begin{proof}
If $e+e'=1$ and $ee'=0$ with $e\ne0$, then $e$ is admissible and $e'e=0\cdot e$ gives $e'=0$, so
that $S$ is not a product. Unwinding the definition of almost sure equality in $\Kl(\Dmon_S)$, two
morphisms $f,g\colon A\rsq X$ are
$p$-a.s.\ equal if and only if $p(t,a)f(a,x)=p(t,a)g(a,x)$ for all $t,a,x$, and the
Dirac kernels $\del f^\sharp,\del g^\sharp$ are $p$-a.s.\ equal if and only if
$p(t,a)[q=f(a,\cdot)]=p(t,a)[q=g(a,\cdot)]$ for all $t,a$ and all $q\in\Dmon_SX$,
i.e.\ if and only if $f(a,\cdot)=g(a,\cdot)$ for every $a$ such that $p(t,a)\ne0$ for some
$t$. The implication from right to left is then clear (and holds in every representable Markov
category, since $f=\samp\circ f^\sharp$). Conversely, let $f=g$ $p$-a.s.\ and let $a$ and $t$
with $c\coloneqq p(t,a)\ne0$. The element $c$ is admissible, being a value of the normalised
row $p(t,\cdot)$, and $cf(a,x)=cg(a,x)$ for all $x$; cancellation gives $f(a,\cdot)=g(a,\cdot)$.
\end{proof}

\begin{remark}\label{rem:fgpr326}
The hypothesis cannot be dropped. The semiring $\{0<\varepsilon<1\}$ with $\max$ as sum and $\min$
as product is entire, $\varepsilon$ is admissible ($\varepsilon+1=1$) and
$\varepsilon\cdot\varepsilon=1\cdot\varepsilon$ with $\varepsilon\ne1$; the example of
\cite[Ex.~3.26]{fritz2023} shows that $\Kl(\Dmon_S)$ is representable but not a.s.-compatibly
representable for this $S$, and it is exactly the failure of cancellation at $\varepsilon$ which is
exploited there. Only admissible elements matter: in $([0,\infty],+,\cdot)$ the element $\infty$
is neither cancellable nor admissible.
\end{remark}

\section{Quantities, coherence and Tjur's criterion}\label{sec:tjur}

The Fisherian part of the theory concerns families of morphisms indexed by the covariate spaces and
their naturality over subclasses of morphisms of $\catO$. It uses no property of the monad beyond
the functoriality of $F_M$ and, where two deterministic quantities are compared, its faithfulness,
and it holds over every monad whose unit is monic. We first set up the definitions and then prove Tjur's criterion.

\subsection{Setting}\label{sec:tjursetting}

Throughout this section $M$ is a monad on $\catC$ and an $M$-model $\mathbf P$ is given. The design
data have $\cat E=\Set$, with $J_\catU$ and $J_\catO$ underlying-set functors. The category $\catO$
is a subcategory of $\FinSet$ which contains the subset inclusions between its objects, for instance $\catO_{\mathrm{lab}}$ of
Example~\ref{ex:linear}(1), or the nonempty finite subsets of $\R$ with their inclusions. The category $\catU$
is a full subcategory of $\FinSet_{\mathrm{inj}}$ which contains the underlying sets of the objects
of $\catO$ and, for any two of its objects $u$ and $u'$, a disjoint union, that is an object $w$
with injective maps $u\to w\leftarrow u'$ whose images are disjoint and cover $w$, for instance
$\FinSet_{\mathrm{inj}}$ itself. Under these hypotheses every subset inclusion between objects of
$\catO$ is a morphism of $\catU$, and for every $\omega$ the \emph{tautological design}
$(\omega,\omega,\id_\omega)$ exists. The regression examples, whose covariate spaces are vector
spaces, do not satisfy these hypotheses, which Definition~\ref{def:quantities} and parts (3) to (5)
of Theorem~\ref{thm:tjur} below do not use; Example~\ref{ex:linear}(1) shows how the one-way layout
sits inside the linear model.

A functor $\Lambda\colon\catO^{\op}\to\catC$, the \emph{target}, is also given; $\Lambda(\omega)$ is
the object of values at $\omega$.

\subsection{Quantifier classes and coherence}\label{sec:quantifier}

An \emph{insertion} is a proper inclusion $\omega'\subsetneq\omega$ between objects of $\catO$; it
is Tjur's ``removal of some of the $x$'s'' on the side of the covariate values
\cite[p.~1299]{tjur2002}. We denote by $\catO_{\mathrm{red}}\subseteq\catO$ (for \emph{reductions}) the subcategory generated
by the insertions, whose morphisms are the inclusions, proper or not, and by
$\catO_{\mathrm{inj}}\subseteq\catO$ the wide subcategory of the injective maps of $\catO$. When
$\catO$ is full in $\FinSet$ and closed under nonempty subsets, as $\catO_{\mathrm{lab}}$ is,
$\catO_{\mathrm{inj}}$ is generated by $\catO_{\mathrm{red}}$ and the isomorphisms of $\catO$, every
injection being a bijection onto its image followed by an inclusion, and every map of $\catO$ is a
surjection followed by an injection. In general
\[
\catO_{\mathrm{red}}\;\subseteq\;\catO_{\mathrm{inj}}\;\subseteq\;\catO
\]
are three nested classes, the first inclusion adding the relabellings and the second one the
mergings. They correspond to the three criteria which the literature uses: Tjur quantifies over
the design reductions alone \cite[p.~1299]{tjur2002}, McCullagh takes the morphisms of $\catO$ to be
injective \cite[\S4.1]{mccullagh2002}, and Br\o ns imposes no restriction \cite[p.~1281]{brons2002}.

\begin{definition}\label{def:coherence}
Let $F,G\colon\catO^{\op}\to\Kl(M)$ be functors and let $\cat Q\subseteq\catO$ be a subcategory
which contains all the objects, called a \emph{quantifier class}. A family
$t=(t_\omega\colon F(\omega)\rsq G(\omega))_{\omega\in\ob\catO}$ of Kleisli morphisms is
\emph{$\cat Q$-coherent} if
\begin{equation}\label{eq:coherence}
t_{\omega'}\circ F(\psi)\;=\;G(\psi)\circ t_\omega\qquad\text{for every }\psi\colon\omega'\to\omega\text{ in }\cat Q,
\end{equation}
i.e.\ if $t$ is a natural transformation $F|_{\cat Q^{\op}}\Rightarrow G|_{\cat Q^{\op}}$.
\end{definition}

Coherence over a class implies coherence over every subclass, and $\catO$-coherence is naturality.
By the pasting of squares, a family is $\cat Q$-coherent as soon as~\eqref{eq:coherence} holds at a
generating set of morphisms of $\cat Q$.

\subsection{Design-indexed and sample-indexed quantities}

\begin{definition}\label{def:quantities}
A \emph{design-indexed quantity} for $\mathbf P$ with target $\Lambda$ is a family of Kleisli
morphisms
\[
g_\omega\colon\Theta(\omega)\rsq\Lambda(\omega),\qquad\omega\in\ob\catO .
\]
It is \emph{deterministic} if it consists of Dirac kernels, $g_\omega=\del f_\omega$ for morphisms
$f_\omega\colon\Theta(\omega)\to\Lambda(\omega)$ of $\catC$, i.e.\ if it is an ordinary functional
of the parameter; under Dirac determinism this is the notion of Section~\ref{sec:markovrecall}. It is \emph{meaningful} if it is $\catO$-coherent in the sense of
Definition~\ref{def:coherence} with $F=F_M\circ\Theta$ and $G=F_M\circ\Lambda$, i.e.\ if
\begin{equation}\label{eq:tjursquare}
g_{\omega'}\circ\del\Theta(\psi)\;=\;\del\Lambda(\psi)\circ g_\omega\qquad\text{in }\Kl(M)
\end{equation}
for every $\psi\colon\omega'\to\omega$ in $\catO$, and \emph{Tjur-natural} if it is $\catO_{\mathrm{red}}$-coherent.
\end{definition}

In Example~\ref{ex:linear}(1) the vector of
group means $g_\omega(\mu,\sigma^2)=\mu$, with target $\Lambda(\omega)=\R^\omega$ and
$\Lambda(\psi)=\psi^*$, and the variance $g_\omega(\mu,\sigma^2)=\sigma^2$, with constant target
$\R_{>0}$, are both meaningful \cite[Ex.~5.3]{vaccarino2026}, since~\eqref{eq:tjursquare} reads $\mu\circ\psi=\psi^*\mu$ and
$\sigma^2=\sigma^2$ respectively.

Tjur's parameter functions are indexed by the finite samples of covariate values, with
multiplicities, and not by the covariate spaces: a sample is a design $(u,\omega,x)$ with $x$
surjective, the pair $(u,x)$ being the sample and $\omega$ its support.

\begin{definition}\label{def:tjurreduction}
Let $(u,\omega,x)$ be a design with $x$ surjective. A \emph{Tjur reduction} of $(u,\omega,x)$ is a
morphism of $\catD$
\[
(\varphi,\psi)\colon(u',\omega',x')\longrightarrow(u,\omega,x)
\]
where $\varphi\colon u'\to u$ is a morphism of $\catU$ which is not bijective, a proper subsample,
$\omega'=x(\varphi(u'))$ is the \emph{surviving support}, assumed to be an object of $\catO$, $x'$
is the corestriction of $x\circ\varphi$ to $\omega'$, and $\psi\colon\omega'\hookrightarrow\omega$ is
the inclusion.
\end{definition}

A Tjur reduction removes the sample points $u\setminus\varphi(u')$ together with the covariate
values which are no longer observed. Since the model is natural at $(\varphi,\psi)$, the marginal
law at the reduced design depends on $\theta$ only through $\Theta(\psi)\theta$, and the values at
$\omega$ are carried to $\omega'$ by $\Lambda(\psi)$; Tjur's condition, that reducing the design
leaves the associated parameter unchanged, is therefore the square~\eqref{eq:tjursquare} at
$\psi$, and we say that $g$ \emph{satisfies Tjur's condition} at the reduction if that square
commutes.

\begin{definition}\label{def:sampleindexed}
A \emph{sample-indexed quantity} for $\mathbf P$ with target $\Lambda$ is a family of Kleisli
morphisms
\[
G_d\colon\Theta(\omega)\rsq\Lambda(\omega),\qquad d=(u,\omega,x)\text{ a design with }x\text{ surjective}.
\]
It is \emph{Tjur-meaningful} if
\begin{equation}\label{eq:sampletjur}
G_{d'}\circ\del\Theta(\psi)\;=\;\del\Lambda(\psi)\circ G_d\qquad\text{in }\Kl(M)
\end{equation}
for every Tjur reduction $(\varphi,\psi)\colon d'\to d$, and \emph{support-indexed} if
$G_{(u,\omega,x)}=g_\omega$ for a design-indexed quantity $g$, i.e.\ if it depends on the sample
only through its support.
\end{definition}

Definitions~\ref{def:coherence}, \ref{def:quantities}, \ref{def:tjurreduction}
and~\ref{def:sampleindexed} are Definitions~5.1, 5.2, 5.5 and~5.7 of~\cite{vaccarino2026} with
$\Kl(M)$ in place of $\Stoch$.

In the two examples which follow, the unit of $M$ is assumed monic at the targets, $\eta_{\Lambda(\omega)}$
monic for every $\omega$, and the parameter sets $\Theta(\omega)$ nonempty, so that two deterministic
quantities are equal only if the maps which define them are.

\begin{example}\label{ex:sampleindexed}
Let $\catC=\Set$ or $\Meas$ and let $\Lambda$ be constant at $\R$ with $\Lambda(\psi)=\id$. The sample
size $G_{(u,\omega,x)}=\del(\theta\mapsto|u|)$ is a sample-indexed quantity. In the simple regression
model, with $\catO$ the nonempty finite subsets of $\R$ with their inclusions and
$\Theta(\omega)=\R^2\times\R_{>0}$ constant with
coordinates $(\alpha,\beta,\sigma^2)$, the covariate average weighted by the multiplicities gives the
sample-indexed quantity $G_{(u,\omega,x)}=\del\bigl((\alpha,\beta,\sigma^2)\mapsto\alpha+\beta|u|^{-1}\sum_{i\in u}x(i)\bigr)$,
the design-averaged expectation. These are the examples of Tjur \cite[pp.~1299--1300]{tjur2002},
see~\cite[Ex.~5.8]{vaccarino2026}, and neither of them is support-indexed; by
Theorem~\ref{thm:tjur}(2) below, neither is Tjur-meaningful. In the unreplicated case, that of a bijective design map, the second
one is the design-indexed quantity $g_\omega=\del(\alpha+\beta\bar x_\omega)$, with $\bar x_\omega$
the mean of $\omega$. It is neither Tjur-natural nor meaningful; see~\cite[Ex.~5.12]{vaccarino2026}, also for the
correlation coefficient.
\end{example}

\begin{example}\label{ex:tjurgap}
Let $\catO=\catO_{\mathrm{lab}}$, $\catC=\Set$ and
$\Lambda(\omega)=\R^{\omega\times\omega}$ with $\Lambda(\psi)=(\psi\times\psi)^*$. The deterministic
quantity $g_\omega(\theta)_{(a,b)}=[a\ne b]$ of~\cite[Ex.~5.13]{vaccarino2026}
satisfies~\eqref{eq:tjursquare} at $\psi$ if and only if
$[a\ne b]=[\psi a\ne\psi b]$ for all $a,b$ in the source of $\psi$, i.e.\ if and only if $\psi$ is
injective. Hence $g$ is
$\catO_{\mathrm{inj}}$-coherent, in particular Tjur-natural, and not meaningful: the difference
between Tjur-naturality and meaningfulness occurs at the mergings.
\end{example}

\subsection{Tjur's criterion over a monad}

The following theorem transfers Lemma~5.6, Proposition~5.9 and Proposition~5.11
of~\cite{vaccarino2026} from the Giry monad to an arbitrary monad.

\begin{theorem}\label{thm:tjur}
Let $M$ be a monad on $\catC$ and let the design data be as in Section~\ref{sec:tjursetting}.
\begin{enumerate}
\item A design-indexed quantity $g$ satisfies Tjur's condition at every Tjur reduction of every
design with surjective design map if and only if $g$ is Tjur-natural.
\item A sample-indexed quantity $G$ is Tjur-meaningful if and only if it is support-indexed,
$G_{(u,\omega,x)}=g_\omega$, with $g$ Tjur-natural. In this case $g$ is unique, namely
$g_\omega=G_{(\omega,\omega,\id_\omega)}$. In particular, a Tjur-meaningful sample-indexed quantity
depends neither on the sample size nor on the multiplicities.
\item Every meaningful quantity is Tjur-natural; the converse holds when
$\catO_{\mathrm{red}}=\catO$ and fails in general (Example~\ref{ex:tjurgap}).
\item Suppose that $\eta_{\Lambda(\omega)}$ is monic for every $\omega$, as when the unit of $M$ is
monic. A deterministic
quantity $g=\del f$ is meaningful if and only if the $f_\omega$ form a natural transformation
$\Theta\Rightarrow\Lambda$ in $\catC$, and Tjur-natural if and only if they do over
$\catO_{\mathrm{red}}$.
\item For arbitrary design data, meaningfulness is preserved by composition with the natural
transformations of targets
$F_M\circ\Lambda\Rightarrow F_M\circ\Lambda'$ in $\Kl(M)$, in particular with those induced by natural
transformations $\Lambda\Rightarrow\Lambda'$ in $\catC$, and by pullback along a functor
$F\colon\catO'\to\catO$ with a natural transformation $J_{\catO'}\Rightarrow J_\catO\circ F$, i.e.\
by a change of the covariate scheme, along which the model is restricted as in
Lemma~\ref{lem:restriction}.
\end{enumerate}
\end{theorem}

\begin{proof}
(1), (2) The proofs of~\cite[Lemma~5.6 and Prop.~5.9]{vaccarino2026} use the two functors into
$\Stoch$, which are $F_\G\circ\Theta$ and $F_\G\circ\Lambda$ in the present notation, only through
the fact that they preserve composites and identities, and the design data only through the
tautological designs and the disjoint unions of Section~\ref{sec:tjursetting}. They apply verbatim
with $F_M\circ\Theta$ and $F_M\circ\Lambda$.

(3) Tjur-naturality is~\eqref{eq:tjursquare} over the subclass $\catO_{\mathrm{red}}$.

(4) For $g=\del f$, by Lemma~\ref{lem:dirac} the square~\eqref{eq:tjursquare} reads
$\del(f_{\omega'}\circ\Theta(\psi))=\del(\Lambda(\psi)\circ f_\omega)$, which, the unit being monic
at the target $\Lambda(\omega')$, holds if and only if
$f_{\omega'}\circ\Theta(\psi)=\Lambda(\psi)\circ f_\omega$.

(5) Pasting~\eqref{eq:tjursquare} with the naturality square of $F_M\circ\Lambda\Rightarrow F_M\circ\Lambda'$
gives the first statement, and $F_M$ carries a natural transformation $\alpha\colon\Lambda\Rightarrow\Lambda'$
in $\catC$ to the natural transformation $F_M\circ\Lambda\Rightarrow F_M\circ\Lambda'$ in $\Kl(M)$ whose
components are the Dirac kernels $\del\alpha_\omega$, since a diagram of Dirac kernels commutes as soon
as the underlying diagram does (Lemma~\ref{lem:dirac}). For the pullback, the restricted family is an
$M$-model over $\catO'$ by Lemma~\ref{lem:restriction}, with parameter functor $\Theta\circ F^{\op}$, and $g_{F\omega'}$, with
target $\Lambda\circ F^{\op}$, is natural in $\omega'$ because $F$ sends morphisms of $\catO'$ to
morphisms of $\catO$.
\end{proof}

Thus Tjur's criterion, imposed on the quantities he considers, first forces the indexing by the
support and then coincides with naturality over the insertions, which is weaker than the criterion
of McCullagh; the three nested criteria are statements about the design data and about the
functor $F_M$, valid over every monad. What the monad contributes is only the class of the
\emph{non-deterministic} quantities, i.e.\ the quantities whose values are states rather than
points.

The unit of $\Dmon_S$ is monic (Lemma~\ref{lem:DSmonad}(4)), and so is the unit of $\Dc_S$ for a
complete $S$, since $\del_x=\del_{x'}$ still forces $[x=x']=1$; the theorem therefore applies in
full over every semiring.

\section{Priors as states and Bayesian inversion}\label{sec:priors}

In this section $\catC$ is cartesian and $M$ is commutative and affine, so that $\Kl(M)$ is a Markov
category. The design data have $\cat E=\Set$, with $J_\catU$ and $J_\catO$ underlying-set functors,
and covariate spaces for which the quantifier classes
$\catO_{\mathrm{red}}\subseteq\catO_{\mathrm{inj}}\subseteq\catO$ of Section~\ref{sec:quantifier} are
defined; they are of power type (Definition~\ref{def:powerdata}) where $v^u$ occurs; and every
covariate space $\omega$ admits a design map from the unit set $u$ which is fixed in
Section~\ref{sec:priorconv} below.

\subsection{Models as morphisms of a Markov category of diagrams}\label{sec:diagrams}

Theorem~\ref{thm:bridge} makes a model a natural transformation between two functors into
$\Kl(M)$, and Remark~\ref{rem:detdiagrams} observed that the two functors take values in the Dirac
kernels. We begin with the Markov category, due to Fritz, of which such natural transformations
are the morphisms. That the models of
McCullagh should fit into a category of this kind is suggested by
Fritz~\cite[Def.~14.1, footnote~29]{fritz2020}, who leaves the details open.

Let $\cat C$ be a Markov category and $J$ a small category. Fritz~\cite[\S7]{fritz2020} considers
the category whose objects are the functors $J\to\cat C_{\mathrm{det}}$, the \emph{deterministic
diagrams} in $\cat C$, and whose morphisms are all the natural transformations between them, with
not necessarily deterministic components; we denote it $\dsh{J}{\cat C}$ (Fritz writes
$\mathrm{Fun}(J,\cat C)$). It is the full subcategory of $[J,\cat C]$ spanned by the deterministic diagrams.
By \cite[Prop.~7.1]{fritz2020}, $\dsh{J}{\cat C}$ is a Markov category with the structure defined
pointwise, $(X\otimes Y)_j=X_j\otimes Y_j$ and $(\copyy_X)_j=\copyy_{X_j}$. Neither $[J,\cat C]$ nor
$[J,\cat C_{\mathrm{det}}]$ would do: the family $(\copyy_{X_j})_j$ is a natural transformation
$X\to X\otimes X$ exactly when every $X(f)$ is deterministic, so $[J,\cat C]$ has no copy maps and
the objects must be restricted \cite[the sentence after Prop.~7.1]{fritz2020}; and in
$[J,\cat C_{\mathrm{det}}]$ every morphism is deterministic, so nothing of statistical interest would
be a morphism. Since $F_M$ preserves copy, its image consists of deterministic morphisms, so that
the functors $\mathbf L$ and $\mathbf R$ of Theorem~\ref{thm:bridge} are objects of
$\dsh{\catV\times\catD^{\op}}{\Kl(M)}$ (the design categories of this article have small skeletons,
by which $J$ is replaced). This category is a full subcategory of $[\catV\times\catD^{\op},\Kl(M)]$, so that
the $M$-models, which by Theorem~\ref{thm:bridge} are the morphisms $\mathbf L\to\mathbf R$ of
$[\catV\times\catD^{\op},\Kl(M)]$, are the morphisms $\mathbf L\to\mathbf R$ of this Markov category.
A model is thus a natural transformation between two deterministic diagrams, with components
which need not be deterministic. In particular, one can speak of states on $\mathbf L$, which the priors coherent
over $\catO$ will give, and of deterministic models, the natural transformations whose components
are deterministic.

\subsection{Conditionals, almost sure equality, inversion}\label{sec:bayesnotions}

We recall the notions of conditional, almost sure equality and Bayesian inversion, which Cho and
Jacobs~\cite{cho2019} and Fritz~\cite{fritz2020} define in an arbitrary Markov category $\cat C$
by equations between its morphisms. Following Fritz~\cite[\S1]{fritz2020}, we call such
definitions, and the statements proved from them alone, \emph{synthetic}. After each equation we read it in $\Kl(\Dmon_S)$, by the
formulas of Definition~\ref{def:DS}, and in $\Stoch$, as in~\cite[\S7.2]{vaccarino2026}.

Let $\nu\colon I\rsq X\otimes Y$ be a state, the joint distribution of two variables, with
marginals $\nu_X$ and $\nu_Y$ obtained by discarding the other factor. A \emph{conditional} of
$\nu$ given $X$ is a morphism $\nu|_X\colon X\rsq Y$ with
\begin{equation}\label{eq:conditional}
\nu\;=\;(\id_X\otimes\nu|_X)\circ\copyy_X\circ\nu_X
\end{equation}
\cite[Def.~3.5]{cho2019}. The right-hand side draws $x$ from the marginal, copies it, keeps one
copy and passes the other to $\nu|_X$, and the equation says that the pair $(x,y)$ so obtained
has distribution $\nu$. It reads
\[
\nu(x,y)=\nu_X(x)\,\nu|_X(x,y)\ \text{ in }\Kl(\Dmon_S),\qquad
\nu(E\times F)=\int_E\nu|_X(F\mid x)\,\nu_X(dx)\ \text{ in }\Stoch,
\]
for measurable $E\subseteq X$ and $F\subseteq Y$. The first is the chain rule, and by the second, a
conditional in $\Stoch$ is a regular conditional probability, which exists when $Y$ is standard
Borel \cite[Thm.~3.11]{cho2019}. A conditional of $\nu$ given
$Y$ is a morphism $\nu|_Y\colon Y\rsq X$ with $\nu=(\nu|_Y\otimes\id_Y)\circ\copyy_Y\circ\nu_Y$,
and $\cat C$ \emph{has conditional distributions} if every state on a product has both
\cite[Def.~11.1]{fritz2020}. For a morphism $f\colon A\rsq X\otimes Y$, a joint distribution which
depends on a parameter, a conditional given $X$ is a morphism $f|_X\colon X\otimes A\rsq Y$
satisfying~\eqref{eq:conditional} with the parameter copied and passed to the marginal and to
$f|_X$, and $\cat C$ \emph{has conditionals} if every such $f$ has one
\cite[Def.~11.5]{fritz2020}.

For a state $\alpha$ on $X$, the almost sure equality defined before
Proposition~\ref{prop:ascompat} reads as follows. Two morphisms $f,g\colon X\rsq Y$ are
$\alpha$-almost surely equal, $\alpha$-a.s.\ equal for short, if
\[
(\id_X\otimes f)\circ\copyy_X\circ\alpha\;=\;(\id_X\otimes g)\circ\copyy_X\circ\alpha
\]
\cite[Def.~5.1]{cho2019}, \cite[Def.~13.1]{fritz2020}, i.e.\ if an input drawn from $\alpha$ and its output have the same
joint distribution under $f$ and under $g$. In $\Kl(\Dmon_S)$ this is
$\alpha(x)f(x,y)=\alpha(x)g(x,y)$ for all $x$ and $y$, which for a cancellative $S$ means that
$f$ and $g$ have the same rows on the support of $\alpha$. In $\Stoch$ it means that
$f(F\mid x)=g(F\mid x)$ for $\alpha$-almost every $x$, for every measurable $F\subseteq Y$
\cite[Ex.~13.3]{fritz2020}. Conditionals are determined up to this equality, two conditionals of
$\nu$ given $X$ being $\nu_X$-a.s.\ equal \cite[Prop.~13.7]{fritz2020}.

Let $\pi\colon I\rsq X$ be a state and $k\colon X\rsq Y$ a morphism. Their joint state
$\nu\coloneqq(\id_X\otimes k)\circ\copyy_X\circ\pi$ has marginals $\nu_X=\pi$ and
$\nu_Y=m\coloneqq k\circ\pi$, and $k$ is a conditional of $\nu$ given $X$, the definition of $\nu$
being~\eqref{eq:conditional}. A conditional of $\nu$ given $Y$ is a \emph{Bayesian inversion} of
$k$ with respect to $\pi$, written $k^\dagger_\pi\colon Y\rsq X$. It is a morphism with
\begin{equation}\label{eq:inversion}
(\id_X\otimes k)\circ\copyy_X\circ\pi\;=\;(k^\dagger_\pi\otimes\id_Y)\circ\copyy_Y\circ m ,
\end{equation}
unique up to $m$-a.s.\ equality. In statistical terms, $X$ is the parameter space, $Y$ the sample
space, $\pi$ the prior, $k$ the model, $\nu$ their joint distribution, $m$ the prior predictive and
$k^\dagger_\pi$ the posterior, and~\eqref{eq:inversion} says that drawing the parameter from the
prior and then the data from the model is the same as drawing the data from the prior predictive
and then the parameter from the posterior. This is Bayes' theorem,
\[
\pi(x)\,k(x,y)=m(y)\,k^\dagger_\pi(y,x)\ \text{ in }\Kl(\Dmon_S),\qquad
\int_Ek(F\mid x)\,\pi(dx)=\int_Fk^\dagger_\pi(E\mid y)\,m(dy)\ \text{ in }\Stoch.
\]
We assume that the Bayesian inversions used below exist in $\Kl(M)$. When a single kernel
$k\colon\Theta\rsq Y$ is considered, $\Theta$ is a set of parameters and not the parameter functor.

\subsection{Conventions}\label{sec:priorconv}

A scale $v$ and a unit set $u$ are fixed, and only the covariate space varies, as
in~\cite[\S8.1]{vaccarino2026}. Let
$\catD_u\subseteq\catD$ be the subcategory of the designs $(u,\omega,x)$ and the morphisms
$(\id_u,\psi)$, for which~\eqref{eq:comma} reads $x'=\psi\circ x$, so that the target design is
determined by $x$ and $\psi$. On $\catD_u^{\op}$ the sample side is constant,
$\mathbf R(u,\omega,x)=\Gamma(v,u)$ and $\mathbf R((\id_u,\psi)^{\op})=\id$, and we write
$\mathbf R(\omega)$ and $\mathbf R(\psi)=\id$. 
Throughout, $\mathbf P$ is an $M$-model, regarded through Theorem~\ref{thm:bridge} as a 
natural transformation $\mathbf L\Rightarrow\mathbf R$ of functors into $\Kl(M)$. 
We write $\mathbf P_\omega\coloneqq\mathbf P_{v,d}$ for a design $d=(u,\omega,x)$ over $\omega$; each
identity below is stated for every such $d$, with $\mathbf P_{\omega'}$ taken at the target design
$(u,\omega',\psi\circ x)$. Since every $\omega$ admits a design map from $u$, as in
Example~\ref{ex:linear}(1), a family indexed by $\ob\catO$ is coherent over a class if and only
if its pullback to $\catD_u$ is, which is why the conditions are stated over $\catO$. From here on a morphism of $\catO$ is written $\psi\colon\omega\to\omega'$, as in~\eqref{eq:comma},
with the primes of \eqref{cond:NO} and of Section~\ref{sec:tjur} exchanged. With these conventions
the naturality of $\mathbf P$ at $(\id_u,\psi)$, i.e.\ condition \eqref{cond:NO}, reads
\begin{equation}\label{eq:natfibre}
\mathbf P_{\omega'}\;=\;\mathbf P_\omega\circ\del\Theta(\psi)\qquad\text{for }\psi\colon\omega\to\omega' .
\end{equation}

\subsection{Priors and coherence}

\begin{definition}\label{def:prior}
A \emph{prior} for $\mathbf P$ is a family of states $\pi_\omega\colon I\rsq\Theta(\omega)$, one on the
parameter object of each covariate space $\omega$ of $\catO$. Its \emph{Bayesian model} at $\omega$ is the joint state
$(\id\otimes\mathbf P_\omega)\circ\copyy\circ\pi_\omega$ on $\Theta(\omega)\otimes\mathbf R(\omega)$, its
\emph{prior predictive} is the marginal $m_\omega\coloneqq\mathbf P_\omega\circ\pi_\omega$ on
$\mathbf R(\omega)$, and its \emph{posterior} is a Bayesian inversion $\mathbf P^\dagger_\omega$ of
$\mathbf P_\omega$ with respect to $\pi_\omega$. For a quantifier class $\cat Q$ (Definition~\ref{def:coherence}), the prior is
\emph{$\cat Q$-coherent} if
\begin{equation}\label{eq:priorsquare}
\pi_\omega\;=\;\del\Theta(\psi)\circ\pi_{\omega'}\qquad\text{for every }\psi\colon\omega\to\omega'\text{ in }\cat Q ,
\end{equation}
i.e.\ if it is $\cat Q$-coherent as a family $\Delta_I\Rightarrow F_M\circ\Theta$ in the sense of
Definition~\ref{def:coherence}, where $\Delta_I$ sends every covariate space of $\catO$ to $I$ and every morphism to $\id_I$; it is
\emph{coherent at $\psi$} if~\eqref{eq:priorsquare} holds at $\psi$, \emph{coherent} if it is
$\catO_{\mathrm{red}}$-coherent and \emph{relabelling-coherent} if it is
$\catO_{\mathrm{inj}}$-coherent.
\end{definition}

Like $\mathbf P_\omega$, the Bayesian model, the prior predictive and the posterior depend on the
design over $\omega$, with the convention of Section~\ref{sec:priorconv}.
By Lemma~\ref{lem:dirac} the right-hand side of~\eqref{eq:priorsquare} is the pushforward
$M\Theta(\psi)\circ\pi_{\omega'}$. A prior is coherent if the prior at a covariate space is the
marginal of the prior at every larger one which contains it. Thus quantities transform
contravariantly with the parameter and priors covariantly. A $\cat Q$-coherent prior is exactly a
state on the restriction of $F_M\circ\Theta$ to $\cat Q^{\op}$, in the Markov category
$\dsh{\cat Q^{\op}}{\Kl(M)}$ of the diagrams over $\cat Q^{\op}$ when $\cat Q$ has a small skeleton (Section~\ref{sec:diagrams}), which for $\catO_{\mathrm{red}}$
means that the objects of $\catO$ form a set; for
$\cat Q=\catO$ its pullback along $\pr_\catO^{\op}\circ\pr_2$ is a state on $\mathbf L$. Definition~\ref{def:prior} and the
following proposition are~\cite[Def.~8.1 and Prop.~8.2]{vaccarino2026} with $\Kl(M)$ in place of
$\BorelStoch$.

\begin{proposition}\label{prop:coherence}
Let $\pi$ be a prior for $\mathbf P$ and $\cat Q$ a quantifier class.
\begin{enumerate}
\item If $\pi$ is coherent at $\psi$ then $\pi_\omega$ is the pushforward of $\pi_{\omega'}$ along
$\Theta(\psi)$; in $\Kl(\Dmon_S)$ this implies that $\pi_\omega$ vanishes outside the image of
$\Theta(\psi)$, and in $\Stoch$ that it vanishes on the measurable sets disjoint from the image.
\item If $\pi$ is $\cat Q$-coherent and $\psi_1,\psi_2\colon\omega\to\omega'$ are parallel morphisms of
$\cat Q$, then $\del\Theta(\psi_1)\circ\pi_{\omega'}=\del\Theta(\psi_2)\circ\pi_{\omega'}$; in
particular $\catO_{\mathrm{inj}}$-coherence makes $\pi_\omega$ invariant under $\Theta(\Aut\omega)$,
while $\catO_{\mathrm{red}}$-coherence imposes no symmetry.
\item If $\pi$ is $\cat Q$-coherent then the prior predictives are natural over $\cat Q$:
$m_\omega=\mathbf R(\psi)\circ m_{\omega'}=m_{\omega'}$ for every $\psi$ in $\cat Q$, with $m_{\omega'}$
taken at the target design, i.e.\ they form a natural transformation $\Delta_I\Rightarrow\mathbf R$
over the morphisms $(\id_u,\psi)$ with $\psi$ in $\cat Q$.
\item If, for every $\omega$, the maps $\alpha\mapsto\mathbf P_{v,d}\circ\alpha$, with $d$ a design
over $\omega$, are jointly injective on a class of states on $\Theta(\omega)$ which contains
$\pi_\omega$, and these classes are stable under the pushforwards along the $\Theta(\psi)$ with
$\psi$ in $\cat Q$, then the naturality of the predictives over $\cat Q$ implies the
$\cat Q$-coherence of $\pi$.
\end{enumerate}
\end{proposition}

\begin{proof}
(1) is~\eqref{eq:priorsquare} read as a statement about $\pi_\omega$, together with
$(f_*\nu)(A)=\nu(f^{-1}A)=0$ for $A$ disjoint from $\im f$. (2) is~\eqref{eq:priorsquare} at
$\psi_1$ and $\psi_2$, with $\psi_1=\sigma$ and $\psi_2=\id$ for the automorphisms; an inclusion is
determined by its source and target, so $\catO_{\mathrm{red}}$ has no distinct parallel morphisms.
(3) By~\eqref{eq:natfibre} and~\eqref{eq:priorsquare},
$m_{\omega'}=\mathbf P_{\omega'}\circ\pi_{\omega'}=\mathbf P_\omega\circ\del\Theta(\psi)\circ\pi_{\omega'}=\mathbf P_\omega\circ\pi_\omega=m_\omega$.
(4) By~\eqref{eq:natfibre} and the naturality of the predictives,
$\mathbf P_\omega\circ(\del\Theta(\psi)\circ\pi_{\omega'})=\mathbf P_{\omega'}\circ\pi_{\omega'}=m_{\omega'}=m_\omega=\mathbf P_\omega\circ\pi_\omega$
at every design over $\omega$, and the joint injectivity gives the equality of the two states.
\end{proof}

\begin{remark}\label{rem:merge}
At a merge of the one-way layout $\Theta(\psi)$ is a diagonal, to which (1) confines the prior, and
this is why coherence of priors is imposed over $\catO_{\mathrm{red}}$ or $\catO_{\mathrm{inj}}$ and
not over $\catO$. Coherence over $\catO_{\mathrm{red}}$ is a Kolmogorov consistency condition over
the diagram of the insertions, and the invariance of (2) at the automorphisms of $\{1,\dots,n\}$ is
the finite counterpart of the exchangeability assumed by the categorical de~Finetti theorem of Fritz, Gonda and
Perrone~\cite[Def.~4.1 and Thm.~4.4]{fritz2021}; see~\cite[Rem.~8.3 and~8.7]{vaccarino2026}.
\end{remark}

\subsection{Naturality of the posteriors}

Whether the posteriors $(\mathbf P^\dagger_\omega)_\omega$ of a model with respect to a coherent
prior form a natural transformation was raised in~\cite{vaccarino2026} in connection with Fritz's
open problem on conditionals in diagram categories \cite[Problem~11.9]{fritz2020}. For priors which
are states, the answer is positive, up to almost sure equality, and synthetic, and so is its
converse once the predictives are assumed natural as well.

\begin{proposition}\label{prop:postnat}
Let $\pi$ be a prior for $\mathbf P$ and let $\psi\colon\omega\to\omega'$ be a morphism of $\catO$. If
$\pi$ is coherent at $\psi$, then $\del\Theta(\psi)\circ\mathbf P^\dagger_{\omega'}$ is a Bayesian
inversion of $\mathbf P_\omega$ with respect to $\pi_\omega$. More precisely, $\pi$ is coherent at
$\psi$ if and only if $m_{\omega'}=m_\omega$ and
\begin{equation}\label{eq:postnat}
\del\Theta(\psi)\circ\mathbf P^\dagger_{\omega'}\;=\;\mathbf P^\dagger_\omega\qquad m_\omega\text{-a.s.}
\end{equation}
Consequently $\pi$ is $\cat Q$-coherent if and only if, over the morphisms $(\id_u,\psi)$ with
$\psi$ in $\cat Q$, its predictives are natural and its posteriors satisfy~\eqref{eq:postnat}. Over
these morphisms the posteriors then form a natural transformation $\mathbf R\Rightarrow\mathbf L$,
up to almost sure equality.
\end{proposition}

\begin{proof}
Write $t\coloneqq\del\Theta(\psi)$, which is deterministic. Apply $t\otimes\id$ to both sides of the
defining equation~\eqref{eq:inversion} of $\mathbf P^\dagger_{\omega'}$. On the left,
using~\eqref{eq:natfibre} and then the determinism of $t$ in the form $(t\otimes t)\circ\copyy=\copyy\circ t$,
\[
(t\otimes\mathbf P_{\omega'})\circ\copyy\circ\pi_{\omega'}
=(\id\otimes\mathbf P_\omega)\circ(t\otimes t)\circ\copyy\circ\pi_{\omega'}
=(\id\otimes\mathbf P_\omega)\circ\copyy\circ(t\circ\pi_{\omega'}).
\]
On the right we obtain $((t\circ\mathbf P^\dagger_{\omega'})\otimes\id)\circ\copyy\circ m_{\omega'}$, and
$m_{\omega'}=\mathbf P_{\omega'}\circ\pi_{\omega'}=\mathbf P_\omega\circ(t\circ\pi_{\omega'})$. Hence,
with no hypothesis on $\pi$, the morphism $t\circ\mathbf P^\dagger_{\omega'}$
satisfies~\eqref{eq:inversion} for the model $\mathbf P_\omega$ and the prior $t\circ\pi_{\omega'}$,
with predictive $m_{\omega'}$. If $\pi$ is coherent at $\psi$ this prior is $\pi_\omega$ and
$m_{\omega'}=m_\omega$, and two Bayesian inversions with respect to the same prior are
$m_\omega$-a.s.\ equal, which is~\eqref{eq:postnat}. Conversely, let $m_{\omega'}=m_\omega$ and
let~\eqref{eq:postnat} hold. Then
\begin{align*}
(\id\otimes\mathbf P_\omega)\circ\copyy\circ(t\circ\pi_{\omega'})
&=((t\circ\mathbf P^\dagger_{\omega'})\otimes\id)\circ\copyy\circ m_\omega
=(\mathbf P^\dagger_\omega\otimes\id)\circ\copyy\circ m_\omega\\
&=(\id\otimes\mathbf P_\omega)\circ\copyy\circ\pi_\omega ,
\end{align*}
the second equality being the definition of almost sure equality and the third
equation~\eqref{eq:inversion} at $\omega$, and discarding the data on the two sides gives
$t\circ\pi_{\omega'}=\pi_\omega$. The last two statements are the naturality square of the family of
posteriors at $(\id_u,\psi)$, since $\mathbf R(\psi)=\id$, together with the naturality of the
predictives.
\end{proof}

Without the predictives the converse fails: a deterministic model given by an injective map, for
instance an identity, has the same posterior kernel for every prior with full support, the point
mass at the parameter over $y$. The naturality of the posteriors alone forces the coherence of the
prior for models which are nonvanishing in a suitable sense, and we prove it for the monads $\Dmon_S$
in Section~\ref{sec:converse} below.

\subsection{Conditionals and Bayesian inversion over a semiring}\label{sec:conditionals}

\begin{definition}\label{def:admitscond}
The semiring $S$ \emph{admits conditionals} if for every set $Y$ and every finitely supported
family $(a_y)_{y\in Y}$ in $S$ which is admissible (Section~\ref{sec:semiring}), that is with
$\sum_ya_y+t=1$ for some $t\in S$, and has sum $s\coloneqq\sum_ya_y\ne0$, there is a normalised
$q\in\Dmon_SY$ with $s\,q(y)=a_y$ for all $y\in Y$. If $S$ is complete, it \emph{admits
conditionals in the complete sense} if the same holds for arbitrary families which are admissible
for the sum of $S$, with $q\in\Dc_SY$.
\end{definition}

\begin{proposition}\label{prop:conditionals}
Let $S$ be a commutative semiring with $1\ne0$.
\begin{enumerate}
\item $\Kl(\Dmon_S)$ has conditional distributions in the sense of \cite[Def.~11.1]{fritz2020} if
and only if $S$ is zero-sum-free and admits conditionals.
\item In that case $\Kl(\Dmon_S)$ has conditionals in the sense of \cite[Def.~11.5]{fritz2020}: for
$f\colon A\rsq X\otimes Y$ with marginal $f_X(a;x)=\sum_yf(a;x,y)$, a conditional
$f|_X\colon X\otimes A\rsq Y$ is any stochastic $S$-kernel with
\[
f_X(a;x)\,f|_X(x,a;y)\;=\;f(a;x,y)\qquad\text{for all }a,x,y .
\]
In particular, every $k\colon\Theta\rsq Y$ has a Bayesian inversion with respect to every state
$\pi$ on $\Theta$, unique up to $m$-a.s.\ equality for $m=k\circ\pi$, and it is any stochastic
$S$-kernel $k^\dagger_\pi\colon Y\rsq\Theta$ with
\begin{equation}\label{eq:bayesS}
m(y)\,k^\dagger_\pi(y,\theta)\;=\;\pi(\theta)\,k(\theta,y)\qquad\text{for all }\theta,y ,
\end{equation}
Bayes' theorem over $S$.
\item A semifield admits conditionals, with $q(y)=a_ys^{-1}$; so do the tropical
semiring $\T$ of Example~\ref{ex:threesemirings}, with $q(y)=a_y-s$, and the Boolean semiring $\B$,
with $q=a$.
Hence $\Kl(\Dmon_S)$ has conditionals for $S=\R_{\ge0}$, $\mathbb Q_{\ge0}$, $\T$ and $\B$, which are
zero-sum-free.
\item If $S$ is zero-sum-free and admits conditionals then $\Kl(\Dmon_S)$ is positive, strictly
positive and causal in the sense of \cite[Def.~11.22, 13.16 and 11.31]{fritz2020}, the last being a
property of the category and not the totality of Section~\ref{sec:markovrecall}; in particular the
synthetic theorems of Fisher--Neyman, Basu and Bahadur \cite[Thms.~14.5, 15.8 and 16.3]{fritz2020}
hold in $\Kl(\Dmon_S)$.
\end{enumerate}
\end{proposition}

\begin{proof}
(1) Suppose that conditional distributions exist. If $a+b=0$ with $a\ne0$, consider the state
$\nu$ on $\{1,2\}\times\{1,2\}$ with $\nu(1,1)=a$, $\nu(1,2)=b$, $\nu(2,1)=1$, $\nu(2,2)=0$, which is
normalised. Its first marginal vanishes at $1$, so a conditional $\nu|_X$ would give
$\nu(1,1)=\nu_X(1)\nu|_X(1,1)=0$, a contradiction; hence $S$ is zero-sum-free. If $(a_y)$ is
admissible with $\sum_ya_y+t=1$ and $s=\sum_ya_y\ne0$, pick $y_0\in Y$ and consider the state
$\nu$ on $\{1,2\}\times Y$ with $\nu(1,y)=a_y$, $\nu(2,y_0)=t$ and $\nu(2,y)=0$ for $y\ne y_0$; it
is normalised, $\nu_X(1)=s$, and the row $q\coloneqq\nu|_X(1,\cdot)$ of a conditional satisfies
$sq(y)=\nu(1,y)=a_y$; hence $S$ admits conditionals. Conversely, assume both properties and let
$f\colon A\rsq X\otimes Y$; we may assume $Y\ne\emptyset$, since otherwise $A=\emptyset$. For each
$(x,a)$ with $f_X(a;x)\ne0$ the family $(f(a;x,y))_y$ is admissible, being part of the normalised
row $f(a;\cdot,\cdot)$, so there is a normalised $q_{x,a}$ with $f_X(a;x)q_{x,a}(y)=f(a;x,y)$; for
the other $(x,a)$ let $q_{x,a}$ be any element of $\Dmon_SY$. Put $f|_X(x,a;y)\coloneqq q_{x,a}(y)$.
The right-hand side of the defining equation of a conditional, which in $\Kl(\Dmon_S)$ reads
$f(a;x,y)=f_X(a;x)f|_X(x,a;y)$, agrees with the left-hand side when $f_X(a;x)\ne0$ by construction
and when $f_X(a;x)=0$ because then $f(a;x,y)=0$ for all $y$ by zero-sum-freeness. This proves (1)
and (2); the statement on inversions is the case of the joint state $(\theta,y)\mapsto\pi(\theta)k(\theta,y)$
conditioned on $Y$, whose $Y$-marginal is $k\circ\pi$, and the uniqueness is
\cite[Prop.~13.7]{fritz2020}. (3) In a semifield $\sum_ya_ys^{-1}=ss^{-1}=1$, and the
semifields $\R_{\ge0}$ and $\mathbb Q_{\ge0}$ are zero-sum-free. In $\T$ the sum is $s=\min_ya_y$, finite since $s\ne\infty$, and $q(y)=a_y-s$ has
minimum $0$ and is $\infty$ exactly where $a_y$ is; $\T$ is zero-sum-free because $\min(a,b)=\infty$
forces $a=b=\infty$. In $\B$ the sum is $s=\max_ya_y=1$ and $q=a$ works. (4) Conditionals imply
positivity, strict positivity and causality by \cite[Lemma~11.24, Lemma~13.18 and Prop.~11.34]{fritz2020};
the Fisher--Neyman and Bahadur theorems are proved there for strictly positive Markov categories and
Basu's theorem for arbitrary ones.
\end{proof}

\begin{remark}\label{rem:condexamples}
Both conditions of (1) are needed, and neither implies the other. A field admits conditionals, by
(3), and like every ring, it is not zero-sum-free: on finite sets, $\Kl(\Dmon_{\R})$ is the category of ``signed stochastic matrices''
$\FinStoch_\pm$ of \cite[Ex.~11.27]{fritz2020}, which has no conditionals and is not positive. The
semiring of nonnegative dyadic rationals is zero-sum-free and does not admit conditionals: the
admissible family $(\tfrac14,\tfrac12)$ has sum $\tfrac34$ and there is no normalised $q$ with
$\tfrac34q=(\tfrac14,\tfrac12)$, since $\tfrac13$ is not dyadic. The semiring
$\{0<\varepsilon<1\}$ of Remark~\ref{rem:fgpr326} is zero-sum-free and admits conditionals (take
$q(y)=1$ where $a_y=s$ and $q(y)=a_y$ elsewhere), so that its Kleisli category has conditionals
without being a.s.-compatibly representable.
\end{remark}

\subsection{The converse of the naturality of posteriors}\label{sec:converse}

Over a semiring with enough cancellation, the condition
on the predictives of Proposition~\ref{prop:postnat} follows from the one on the posteriors, for models whose kernels have no zeros
at a data vector.

\begin{proposition}\label{prop:postconverse}
Let $S$ be zero-sum-free, admit conditionals, and satisfy cancellation at the admissible
elements (Proposition~\ref{prop:ascompat}), the elements $c$ with $c+d=1$ for some $d\in S$. Let
$\mathbf P$ be a $\Dmon_S$-model, $\pi$ a prior and $\psi\colon\omega\to\omega'$ a
morphism of $\catO$, with the conventions of Section~\ref{sec:priorconv}, and suppose that
$\mathbf P_\omega$ is \emph{nonvanishing at a data vector} $y_0\in v^u$:
$\mathbf P_\omega(\theta,y_0)\ne0$ for all $\theta\in\Theta(\omega)$. Then $m_\omega(y_0)$ and
$m_{\omega'}(y_0)$ are not $0$, the rows at $y_0$ of the posteriors $\mathbf P^\dagger_\omega$ and
$\mathbf P^\dagger_{\omega'}$ are unique, and
\[
(\del\Theta(\psi)\circ\mathbf P^\dagger_{\omega'})(y_0,\cdot)\;=\;\mathbf P^\dagger_\omega(y_0,\cdot)
\qquad\Longleftrightarrow\qquad
\pi_\omega\;=\;\del\Theta(\psi)\circ\pi_{\omega'} .
\]
In particular, if $\mathbf P_\omega$ is \emph{nonvanishing}, that is nonvanishing at every data vector, then
$\del\Theta(\psi)\circ\mathbf P^\dagger_{\omega'}=\mathbf P^\dagger_\omega$ if and only if $\pi$ is
coherent at $\psi$.
\end{proposition}

\begin{proof}
Write $k\coloneqq\mathbf P_\omega$, $t\coloneqq\Theta(\psi)$ and $\tilde\pi\coloneqq\del t\circ\pi_{\omega'}$,
the pushforward $\tilde\pi(\theta)=\sum_{t\theta'=\theta}\pi_{\omega'}(\theta')$. By~\eqref{eq:natfibre},
$\mathbf P_{\omega'}(\theta',y)=k(t\theta',y)$, so $\mathbf P_{\omega'}$ is nonvanishing at $y_0$ as well, and
grouping the parameters by their image,
\[
m_{\omega'}(y)=\sum_{\theta'}\pi_{\omega'}(\theta')k(t\theta',y)=\sum_\theta\tilde\pi(\theta)k(\theta,y)=(k\circ\tilde\pi)(y).
\]
The values $k(\theta,y_0)$ are nonzero and admissible, being values of normalised rows, so they can
be cancelled, and in particular $a\,k(\theta,y_0)=0=0\cdot k(\theta,y_0)$ implies $a=0$. Since
$\pi_\omega$ and $\tilde\pi$ are normalised, they have nonzero values, whose products with the
$k(\theta,y_0)$ are therefore nonzero, and the sums are nonzero because $S$ is zero-sum-free:
$m_\omega(y_0)\ne0$ and $m_{\omega'}(y_0)\ne0$. These two values are admissible as well and can be
cancelled, so that two Bayesian inversions with respect to the same prior, which
satisfy~\eqref{eq:bayesS}, have the same row at $y_0$; the posteriors exist by
Proposition~\ref{prop:conditionals}. Multiplying $(\del t\circ\mathbf P^\dagger_{\omega'})(y,\theta)=\sum_{t\theta'=\theta}\mathbf P^\dagger_{\omega'}(y,\theta')$
by $m_{\omega'}(y)$ and using~\eqref{eq:bayesS} at $\omega'$,
\[
m_{\omega'}(y)\,(\del t\circ\mathbf P^\dagger_{\omega'})(y,\theta)=\sum_{t\theta'=\theta}\pi_{\omega'}(\theta')k(t\theta',y)=\tilde\pi(\theta)k(\theta,y),
\]
so that $\del t\circ\mathbf P^\dagger_{\omega'}$ is the Bayesian inversion of $k$ with respect to
$\tilde\pi$, while $\mathbf P^\dagger_\omega$ is the inversion of $k$ with respect to $\pi_\omega$. If
$\tilde\pi=\pi_\omega$ their rows at $y_0$ coincide. Conversely, suppose that they coincide and call
the common row $q$. Then
\[
\tilde\pi(\theta)k(\theta,y_0)\,m_\omega(y_0)=m_{\omega'}(y_0)\,q(\theta)\,m_\omega(y_0)=m_{\omega'}(y_0)\,\pi_\omega(\theta)k(\theta,y_0),
\]
and cancelling $k(\theta,y_0)$ gives $\tilde\pi(\theta)m_\omega(y_0)=m_{\omega'}(y_0)\pi_\omega(\theta)$
for all $\theta$. Summing over $\theta$ gives $m_\omega(y_0)=m_{\omega'}(y_0)$, and cancelling it
gives $\tilde\pi=\pi_\omega$.
\end{proof}

The nonvanishing hypothesis cannot be dropped, as the injective deterministic models show; over $\T$
it is the finiteness of the costs at $y_0$, over $\R_{\ge0}$ the positivity of the likelihood at
$y_0$. Nor can the cancellation: over the semiring $\{0<\varepsilon<1\}$ of
Remark~\ref{rem:fgpr326}, which is zero-sum-free and admits conditionals
(Remark~\ref{rem:condexamples}), the nonvanishing model with two parameters, two outcomes and the rows
$(\varepsilon,1)$ and $(1,\varepsilon)$ has the kernel with the same two rows as a Bayesian
inversion with respect to each of the priors $(\varepsilon,1)$ and $(1,\varepsilon)$, so that with
$\Theta(\psi)=\id$ the posteriors are natural for a prior which is not coherent.

\section{Changing the semiring}\label{sec:changing}

\subsection{Completions}\label{sec:completeresults}

The results of Sections~\ref{sec:markov}--\ref{sec:priors} for the monads $\Dmon_S$ extend to the
completions of Proposition~\ref{prop:complete}.

\begin{proposition}\label{prop:completeresults}
Let $S$ be complete. Then $\Dcp_S$ is a commutative monad on $\Set$ and $\Dc_S$ a commutative affine
submonad, with $\Kl(\Dcp_S)_{\mathrm{tot}}=\Kl(\Dc_S)$, and Propositions~\ref{prop:entire},
\ref{prop:ascompat}, \ref{prop:conditionals} and~\ref{prop:postconverse} hold for $\Dc_S$ with the
same proofs, ``admits conditionals'' being taken in the complete sense
(Definition~\ref{def:admitscond}). In particular $\TropStoch$, $\Kl(\Dc_\B)$ and the category of
discrete probability, $\Kl(\Dc_S)$ for $S=([0,\infty],+,\cdot)$, are representable, a.s.-compatibly
representable Markov categories with conditionals, in which the deterministic morphisms are the
maps.
\end{proposition}

\begin{proof}
The monad and monoidal-monad equations hold by Proposition~\ref{prop:complete}, so
Proposition~\ref{prop:DSbasic} applies with infinite sums. The proofs of the four propositions use,
besides the rules postulated for the infinite sums, that a sum of zeros is zero, by the
distributivity with $b=0$, and that a sum with a single nonzero term equals that term, by the partition
rule. The hypotheses on $S$ are those of Propositions~\ref{prop:entire} and~\ref{prop:ascompat},
which concern single elements, the admissible elements being the same whether the families are
finite or not; zero-sum-freeness, which holds in every complete semiring
(Section~\ref{sec:complete}); and the existence of conditionals, which is now assumed for arbitrary
admissible families. The semirings $\T$, $\B$ and $([0,\infty],+,\cdot)$ are entire, and
cancellation holds at their admissible elements, which for the third are the elements of $[0,1]$
(Remark~\ref{rem:fgpr326}). They admit conditionals in the complete sense, the first two by the
proof of Proposition~\ref{prop:conditionals}(3) with $\min$ and $\max$ replaced by $\inf$ and $\sup$, and the third
because an admissible family with sum $s\ne0$ has $0<s\le1$, so that $q=a/s$ is defined.
\end{proof}

\begin{remark}\label{rem:price}
For $\T$ and $\B$, the infinite
sum is an infimum or a supremum, every family is summable, and every function $X\to S$ is a
``measure'' determined by its values at points; the completion of $\Dmon_S$ to arbitrary supports costs
nothing and keeps Dirac determinism, representability and conditionals. For $S=\R_{\ge0}$ the
summable families have countably many nonzero terms, the completion only reaches discrete probability, and the passage
to continuous probability distributions requires a change of base category, from $\Set$ to $\Meas$, where sums
become integrals and measures are no longer determined by their values at points. The pathologies
of $\Stoch$, the $\{0,1\}$-valued measures which are not Dirac measures and the failure of
conditionals \cite[Ex.~10.4 and 11.3]{fritz2020}, live in this measurable completion and have no
counterpart over $\T$ or $\B$. Measure theory is the price of non-idempotency.
\end{remark}

\subsection{Functoriality in the semiring}\label{sec:functorial}

The morphisms of monads $\Dmon^+_S\Rightarrow\Dmon^+_{S'}$ and $\Dmon_S\Rightarrow\Dmon_{S'}$ of
part~(1) of the following proposition are those of Jacobs~\cite[Lemma~6]{jacobs2009}.

\begin{proposition}\label{prop:functorial}
Let $\phi\colon S\to S'$ be a homomorphism of commutative semirings.
\begin{enumerate}
\item The maps $\phi_*\colon\Dmon_SX\to\Dmon_{S'}X$, $p\mapsto\phi\circ p$, form a morphism of
monads $\Dmon_S\Rightarrow\Dmon_{S'}$ compatible with the monoidal structures; the same holds for
$\Dmon^+_S\Rightarrow\Dmon^+_{S'}$ and, if $S$, $S'$ are complete and $\phi$ preserves the infinite
sums, for $\Dc_S\Rightarrow\Dc_{S'}$.
\item The induced functor $\Phi\colon\Kl(\Dmon_S)\to\Kl(\Dmon_{S'})$, which is the identity on
objects and sends a kernel $k$ to $\phi\circ k$, is a strict symmetric monoidal functor which
preserves copy and discard and satisfies $\Phi\circ F_{\Dmon_S}=F_{\Dmon_{S'}}$: it is a Markov
functor in the sense of \cite[Def.~10.14]{fritz2020}, and the functor
$\Kl(\Dmon^+_S)\to\Kl(\Dmon^+_{S'})$ defined by the same formula preserves totality.
\item Consequently $\Phi$ carries $\Dmon_S$-models to $\Dmon_{S'}$-models over the same design data,
priors to priors, $\cat Q$-coherent priors to $\cat Q$-coherent priors, meaningful and Tjur-natural
quantities to such quantities, prior predictives to prior predictives, conditionals to conditionals
and Bayesian inversions to Bayesian inversions: every equation of the Markov language which holds
over $S$ holds over $S'$ after applying $\phi$ to the entries.
\item If $\Dmon_S$ has Dirac determinism, $\Phi$ fixes the deterministic morphisms, which are
Dirac kernels; if $\Dmon_{S'}$ has it as well, $\Phi$ restricts to the identity of $\Set$ on them.
\end{enumerate}
Parts (2) to (4) hold for $\Dc_S$ and $\Dc_{S'}$ as well when $S$ and $S'$ are complete and $\phi$
preserves the infinite sums.
\end{proposition}

\begin{proof}
(1) $\phi\circ p$ is finitely supported and $\sum_x\phi(p(x))=\phi(\sum_xp(x))=\phi(1)=1$. Naturality
in $X$, compatibility with the units and with $\nabla$ are the facts that $\phi$ preserves finite
sums, $0$, $1$ and products. For the multiplication, let $\Xi\in\Dmon_S\Dmon_SX$; the composite
$\mu'\circ\phi_*\circ\Dmon_S(\phi_*)$ sends it to
$x\mapsto\sum_{q}\phi\bigl(\sum_{\phi\circ p=q}\Xi(p)\bigr)q(x)=\sum_p\phi(\Xi(p))\phi(p(x))=\phi\bigl(\sum_p\Xi(p)p(x)\bigr)$,
which is $\phi_*\circ\mu$. The complete case, here and in (2) to (4), is the same with infinite
sums. (2) A morphism of
monads induces a functor between the Kleisli categories which is the identity on objects and
commutes with the free functors; explicitly
$\phi\bigl(\sum_yk(x,y)k'(y,z)\bigr)=\sum_y\phi(k(x,y))\phi(k'(y,z))$ and
$\phi(k(x,y)k'(x',y'))=\phi(k(x,y))\phi(k'(x',y'))$. Since copy and discard are Dirac kernels,
$\Phi$ preserves them, and a strict monoidal functor which preserves the comonoids is a Markov
functor. Row sums are preserved because $\phi$ preserves sums, which gives totality. (3) A model
is a natural transformation $\mathbf L\Rightarrow\mathbf R$ between functors with values in the Dirac
kernels (Theorem~\ref{thm:bridge}); applying $\Phi$ to the components gives a natural
transformation $\Phi\mathbf L\Rightarrow\Phi\mathbf R$, and $\Phi\mathbf L$, $\Phi\mathbf R$ are the
corresponding functors over $S'$ because $\Phi$ fixes the Dirac kernels. Priors, coherence,
meaningfulness, predictives, conditionals and inversions are all defined by equations between
composites and tensor products of morphisms, copy and discard maps, and a Markov functor preserves
all of these. (4) Dirac kernels are fixed by $\Phi$ and, when $\Dmon_S$ has Dirac determinism, are all the
deterministic morphisms of $\Kl(\Dmon_S)$.
\end{proof}

\begin{example}\label{ex:homs}
For a semiring $S$ the map $S\to\B$, $a\mapsto[a\ne0]$, is a homomorphism if and only if $S$ is
entire and zero-sum-free: it preserves the sums exactly when $S$ is zero-sum-free, the products
exactly when $S$ has no zero divisors, and the unit exactly when $1\ne0$; Jacobs notes the ``if''
half in the paragraph after~\cite[Def.~7]{jacobs2009}. For a complete entire $S$ it preserves the
infinite sums
(Section~\ref{sec:complete}). The first two of the following four maps are instances of it, and all
four are homomorphisms which preserve the infinite sums of the complete semirings
involved.
\begin{enumerate}
\item The \emph{support} map $\supp\colon\R_{\ge0}\to\B$, $a\mapsto[a\ne0]$. It carries a
probability distribution to its support and a $\Dmon_{\R_{\ge0}}$-model to the $\Dmon_\B$-model of
its supports. It extends to $([0,\infty],+,\cdot)$.
\item The \emph{finiteness} map $\fin\colon\T\to\B$, $a\mapsto[a<\infty]$, the zero of $\T$ being
$\infty$. It carries a cost to the set where it is finite and a $\Dc_\T$-model to the
$\Dc_\B$-model of its finite part.
\item The embedding $\iota\colon\B\to\T$, $0\mapsto\infty$, $1\mapsto0$, which is a section of
$\fin$. It exhibits every $\Dc_\B$-model as a $\Dc_\T$-model with the exact cost, $0$ on the
possible outcomes and $\infty$ elsewhere.
\item The isomorphism $\T\cong([0,1],\max,\cdot)$, $a\mapsto e^{-a}$, which identifies
$\TropStoch$ with the second of the two categories of fuzzy information transformers of
Golubtsov~\cite[\S8.5]{golubtsov2002}, recalled on finite sets in \cite[Ex.~8.2]{fritz2020}.
\end{enumerate}
\end{example}

\begin{lemma}\label{lem:nohom}
There is no homomorphism from an idempotent semiring to a semiring in which $1+1\ne1$;
in particular there is none $\T\to\R_{\ge0}$ or $\B\to\R_{\ge0}$. The only homomorphism
$\R_{\ge0}\to\T$ is $\iota\circ\supp$, which sends every positive number to $0$ and $0$ to $\infty$.
\end{lemma}

\begin{proof}
If $a+a=a$ for all $a$ then $\phi(1)+\phi(1)=\phi(1+1)=\phi(1)$, i.e.\ $1+1=1$ in the target. Let
$\phi\colon\R_{\ge0}\to\T$ be a homomorphism; then $\phi(1)=0$, and for $a>0$,
$\phi(a)+\phi(a^{-1})=\phi(1)=0$ with both terms in $[0,\infty]$, so $\phi(a)=0$; and
$\phi(0)=\infty$.
\end{proof}

The lemma says that the passage from probabilities to costs cannot be a homomorphism of
semirings unless it forgets the probabilities: the map $-\log$, which is what statistics and
learning use and which has its values in $\T$ on $[0,1]$ only, preserves products and units but
turns the sum $a+b$ into $-\log\bigl(e^{-x}+e^{-y}\bigr)$, where $x=-\log a$ and $y=-\log b$.

\subsection{Dequantisation as a lax morphism}\label{sec:maslov}

This subsection measures how far the map $-\beta^{-1}\log$, for a constant $\beta>0$, is from a
homomorphism of semirings, and what a statistical model over $\R_{\ge0}$ becomes under it. The map is taken in two
steps. The first is an isomorphism of $\R_{\ge0}$ with a semiring $S_\beta$ whose product is the
sum of real numbers and whose sum is a smooth minimum; nothing is lost, and finitely
supported probability is rewritten on a logarithmic scale. The second replaces the smooth minimum
by the minimum; it preserves the products and the units, and a sum of $n$ terms up to an error of
at most $\beta^{-1}\log n$. Consequently, the negative log-likelihoods of such a model
satisfy the equations of a model over $\T$ up to an explicit error, zero where no sum is taken.

Fix $\beta>0$. The map $\Lambda_\beta\colon\R_{\ge0}\to(-\infty,\infty]$,
$a\mapsto-\beta^{-1}\log a$, with $\Lambda_\beta(0)=\infty$, is a bijection with inverse
$x\mapsto e^{-\beta x}$, where $e^{-\beta\infty}=0$. It turns the product $ab$ into the sum
$\Lambda_\beta(a)+\Lambda_\beta(b)$ and the sum $a+b$ into
$\Lambda_\beta(a)\oplus_\beta\Lambda_\beta(b)$, where
\[
x\oplus_\beta y\;\coloneqq\;-\beta^{-1}\log\bigl(e^{-\beta x}+e^{-\beta y}\bigr).
\]
Hence $S_\beta\coloneqq\bigl((-\infty,\infty],\oplus_\beta,+\bigr)$ is a commutative semiring with
zero element $\infty=\Lambda_\beta(0)$ and unit $0=\Lambda_\beta(1)$, and
$\Lambda_\beta\colon\R_{\ge0}\to S_\beta$ is an isomorphism of semirings. In the language of
statistical mechanics, where a configuration of energy $x$ has a probability proportional to
$e^{-\beta x}$, the number $\Lambda_\beta(a)$ is the \emph{energy} of the probability $a$ at the
\emph{inverse temperature} $\beta$; for $\beta=1$ it is $-\log a$.

By Proposition~\ref{prop:functorial}, applied to $\Lambda_\beta$ and to its inverse, the functor
$k\mapsto\Lambda_\beta\circ k$ is an isomorphism of Markov categories
$\Kl(\Dmon_{\R_{\ge0}})\cong\Kl(\Dmon_{S_\beta})$, and what Part~I gives for
$\Kl(\Dmon_{\R_{\ge0}})$ holds in $\Kl(\Dmon_{S_\beta})$. The second category is the
first one written in energies. An $S_\beta$-valued distribution on a set $X$ is the function
$x\mapsto-\beta^{-1}\log p(x)$ for a finitely supported probability distribution $p$ on $X$, with
values in $[0,\infty]$ since $p(x)\le1$, and equal to $\infty$ outside the support of $p$. A
stochastic $S_\beta$-kernel $k\colon X\rsq Y$ is a function $k\colon X\times Y\to[0,\infty]$ whose
rows are of this form, and its composite with a stochastic $S_\beta$-kernel $k'\colon Y\rsq Z$ is
given by the formula of Definition~\ref{def:DS} with $\oplus_\beta$ as the sum and $+$ as the
product,
\begin{equation}\label{eq:lsecomp}
(k'\circ k)(x,z)\;=\;-\beta^{-1}\log\sum_{y\in Y}e^{-\beta(k(x,y)+k'(y,z))},\qquad x\in X,\ z\in Z.
\end{equation}
The right-hand side is a sum in $S_\beta$. We write such sums with the symbol $\lse$, for
log-sum-exp, the usual name of the function $z\mapsto\log\sum_ye^{z_y}$, and $\lse_\beta$ for the $\beta$-scaled 
and sign-changed form of it. 
For a family $a=(a_y)_{y\in Y}$ in $(-\infty,\infty]$, indexed by a set $Y$ and with finitely many
entries different from $\infty$, let
\[
\lse_\beta(a)\;\coloneqq\;-\beta^{-1}\log\sum_{y\in Y}e^{-\beta a_y}
\]
be its sum in $S_\beta$. Then $x\oplus_\beta y=\lse_\beta(x,y)$, and the $S_\beta$-sum
in~\eqref{eq:lsecomp} is $\lse_\beta\bigl(k(x,y)+k'(y,z)\bigr)_{y\in Y}$.

Let $\R_{\min}\coloneqq((-\infty,\infty],\min,+)$ be the semiring of~\cite[\S2]{litvinov1998}, of
which $\T$ is the subsemiring on $[0,\infty]$ and whose admissible elements are those of $\T$. It
has the elements, the product, the zero and the unit of $S_\beta$, and it differs from $S_\beta$
in the sum alone. Let $\iota_\beta\colon S_\beta\to\R_{\min}$ be the identity map of
$(-\infty,\infty]$. The \emph{dequantisation} at the inverse temperature $\beta$ is the composite
$\mathrm{Dq}_\beta\coloneqq\iota_\beta\circ\Lambda_\beta\colon\R_{\ge0}\to\R_{\min}$, that is the
map $-\beta^{-1}\log$ with $\R_{\min}$ as its target. For a stochastic $\R_{\ge0}$-kernel $k$, a
stochastic kernel for short, we write $\mathrm{Dq}_\beta k$ for the function $-\beta^{-1}\log k$,
a $\T$-kernel since the entries of $k$ are at most $1$. The passage from $\R_{\ge0}$ to
$\R_{\min}$ through the semirings $S_\beta$ is the Maslov
dequantisation~\cite[\S2]{litvinov1998}, \cite[\S2.1]{viro2001}. Each $S_\beta$ is isomorphic to
$\R_{\ge0}$; their operations converge pointwise to those of $\R_{\min}$ as $\beta\to\infty$, and
in the terminology of quantisation they are the quantum objects and their limit, taken at fixed
energies, is the classical one. At fixed probabilities,
$\mathrm{Dq}_\beta=\beta^{-1}\mathrm{Dq}_1$ converges pointwise to the homomorphism
$\iota\circ\supp$ of Lemma~\ref{lem:nohom}.

\begin{lemma}\label{lem:lse}
For a finite nonempty family $a=(a_y)_{y\in Y}$ in $(-\infty,\infty]$,
\[
\min_ya_y-\beta^{-1}\log|Y|\ \le\ \lse_\beta(a)\ \le\ \min_ya_y .
\]
\end{lemma}

\begin{proof}
$\sum_ye^{-\beta a_y}$ lies between $e^{-\beta\min a}$ and $|Y|e^{-\beta\min a}$; apply
the decreasing map $-\beta^{-1}\log$.
\end{proof}

A sum in $S_\beta$ is thus a minimum, up to an error whose bound depends on the number of the terms
alone and tends to $0$ as $\beta\to\infty$. A map of semirings which preserves the zero, the unit
and the products, and the sums up to an inequality, is called here a \emph{lax} homomorphism, as
a monoidal functor which preserves the product up to a morphism is called lax
(Section~\ref{sec:semiring}).

\begin{proposition}\label{prop:lax}
Let $\iota_\beta$ and $\mathrm{Dq}_\beta=\iota_\beta\circ\Lambda_\beta$ be the maps defined before
Lemma~\ref{lem:lse}.
\begin{enumerate}
\item $\iota_\beta$ preserves $0$, $1$ and products, and
$\iota_\beta(x\oplus_\beta y)\le\min(\iota_\beta(x),\iota_\beta(y))\le\iota_\beta(x\oplus_\beta y)+\beta^{-1}\log2$
for all $x,y$, in the order of $(-\infty,\infty]$: it is a lax homomorphism, exact on products.
\item $\mathrm{Dq}_\beta$ sends a stochastic kernel $k\colon X\rsq Y$ to a $\T$-kernel whose row at
$x$ has minimum in $[0,\beta^{-1}\log n_x]$, where $n_x\coloneqq|\supp k(x,\cdot)|\le|Y|$; it sends
Dirac kernels to Dirac kernels and tensor products to tensor products exactly; and for composable
$k\colon X\rsq Y$, $k'\colon Y\rsq Z$,
\[
\mathrm{Dq}_\beta(k'\circ k)(x,z)\ \le\ (\mathrm{Dq}_\beta k'\circ\mathrm{Dq}_\beta k)(x,z)\ \le\ \mathrm{Dq}_\beta(k'\circ k)(x,z)+\beta^{-1}\log n_x ,
\]
where the composition in the middle is the $(\min,+)$ composition of $\T$-kernels.
\item $\fin\circ\mathrm{Dq}_\beta=\supp$ on $[0,1]$: the finiteness set of the dequantised kernel is the support
of the kernel, exactly and for every $\beta$.
\item If $\mathbf P$ is a statistical model over $\R_{\ge0}$, the family $\mathrm{Dq}_\beta\mathbf P_{v,d}$ of
negative log-likelihoods satisfies the naturality equation~\eqref{eq:NUS} over $\T$ up to an
additive error in $[0,\beta^{-1}\log N]$ at a morphism of designs discarding the units $w$, where
$N\le|v|^{|w|}$ is the number of points of the fibre of the restriction at which the model is not
$0$. The equation holds with no error when $N\le1$, both sides being $\infty$ when $N=0$, and
hence at the morphisms which discard no unit, where the fibre is a point.
\end{enumerate}
\end{proposition}

\begin{proof}
(1) is Lemma~\ref{lem:lse} with two terms, $\iota_\beta$ being the identity map between two
semirings with the same product, zero and unit.
(2) A normalised row has $\lse_\beta=0$, so its minimum lies in $[0,\beta^{-1}\log n_x]$ by the
lemma applied to its $n_x$ finite entries;
$-\log$ of $[y=f(x)]$ is $[y\ne f(x)]\cdot\infty$, the tropical Dirac; $-\log$ of a product is the
sum. For the composition, $\mathrm{Dq}_\beta(k'\circ k)(x,z)=\lse_\beta(\mathrm{Dq}_\beta k(x,y)+\mathrm{Dq}_\beta k'(y,z))_y$
by~\eqref{eq:lsecomp}, the family being over the $y$ in the support of $k(x,\cdot)$, and the lemma
brackets it between the minimum over these $y$ minus $\beta^{-1}\log n_x$ and the minimum, which is
the $(\min,+)$ composite. (3) $-\beta^{-1}\log a<\infty$
if and only if $a>0$. (4) The left-hand side of~\eqref{eq:NUS} over $\R_{\ge0}$ is a sum over
$y''\in v^w$, and its dequantisation is the $\lse_\beta$ of the dequantised terms, which the lemma,
applied to the $N$ terms which are not $\infty$, places within $\beta^{-1}\log N$ of their minimum,
the left-hand side over $\T$, both being $\infty$ when $N=0$; the right-hand sides correspond
exactly.
\end{proof}

By parts~(2) and~(4), the Maslov dequantisation acts on kernels and on models as a Markov
functor does, up to errors of at most $\beta^{-1}$ times the logarithm of a number of terms; in this sense it
is a lax Markov functor, with a defect proportional to $\beta^{-1}$, as the costs of a fixed
kernel are. Exactly preserved is what involves no sum, namely the Dirac kernels, which are the
deterministic morphisms, the tensor products and hence the independence structure, the supports,
which are the Boolean image, and the naturality equation~\eqref{eq:NUS} of a model where no unit is discarded. What
involves a sum, the composition of kernels and the marginalisation of a model over the discarded
units or over the fibres of a map of scales, is preserved up to the error, the sum becoming a minimum.

The normalisation of a row is a sum as well, and $\mathrm{Dq}_\beta k$ need not be a stochastic
$\T$-kernel, whose rows have the minimum $0$. By part~(2) the minimum of its row at $x$ lies
in $[0,\beta^{-1}\log n_x]$, and is $0$ exactly when $k(x,\cdot)$ is a Dirac state. In the
language of Section~\ref{sec:markov}, the dequantised kernels are $\Dmon^+_\T$-kernels which are
total only up to $\beta^{-1}\log n_x$, and the Markov part of $\Kl(\Dmon^+_\T)$ is reached by the
\emph{tropical renormalisation} $c\mapsto c-\min c$ of the rows. It recovers every stochastic
$\T$-kernel $c$, at every $\beta$, from $\mathrm{Dq}_\beta$ of $e^{-\beta c}$ with normalised
rows. For Gaussian kernels on $\R^n$, where the sums are integrals, the error term of
Lemma~\ref{lem:lse} is replaced by an exact constant, by Laplace's method, and on such kernels
the dequantisation is exact up to a constant.

\begin{remark}\label{rem:gibbs}
Read in $\Kl(\Dmon_{\R_{\ge0}})$, the Bayesian inversions of $\Kl(\Dmon_{S_\beta})$ have the form
which statistical learning theory calls a Gibbs posterior. Let $k\colon\Theta\rsq Y$ be a
stochastic $S_\beta$-kernel and $\pi$ a prior, a probability distribution with finite support on
$\Theta$. The stochastic kernel whose energies are given by $k$ is $e^{-\beta k}$, and by Bayes'
theorem~\eqref{eq:bayesS} its Bayesian inversion with respect to $\pi$ has at $y$ the weights
$\pi(\theta)e^{-\beta k(\theta,y)}$, divided by their sum over $\theta$ when the sum is not $0$.
The Gibbs posterior~\cite[p.~6]{catoni2007} has the weights
$\pi(\theta)e^{-\beta\hat R(\theta,y)}$, divided by their sum, for an empirical risk $\hat R$, a
function with values in $[0,\infty)$ of the parameter and of the data such as the classification
error, the fraction of the labels in $y$ which $\theta$ gets wrong. An empirical risk is not a
stochastic $S_\beta$-kernel in general, since its normaliser
$Z(\theta)\coloneqq\sum_{y\in Y}e^{-\beta\hat R(\theta,y)}$, for a finite set $Y$ of data, need
not be $1$. When $Z$ does not depend on $\theta$, the function $\hat R+\beta^{-1}\log Z$ is a
stochastic $S_\beta$-kernel; the constant cancels in the quotient, and the Gibbs posterior of
$\hat R$ is the Bayesian inversion of this kernel. This is the case of the classification error,
for which $Z(\theta)=(1+(m-1)e^{-\beta/n})^n$ with $n$ units and $m$ labels. When $Z$ depends on
$\theta$, the Bayesian inversion of the normalised kernel has the weights
$\pi(\theta)e^{-\beta\hat R(\theta,y)}/Z(\theta)$, those of the Gibbs posterior only if $Z$ is
constant on the support of $\pi$. The PAC-Bayes bounds which control the Gibbs
posterior~\cite[Thm.~1.2.1 and~1.2.6]{catoni2007} are not statements of this category. They
compare the empirical risk of a posterior with its risk under the distribution from which the
data are drawn, covariates included, and the design data have no place for such a distribution, a
design being chosen and not drawn.
\end{remark}

\part{Three instances}

\section{The probabilistic instance: \texorpdfstring{$S=\R_{\ge0}$}{S = R+}}\label{sec:prob}

Recall from Example~\ref{ex:threesemirings} that $\R_{\ge0}=(\R_{\ge0},+,\cdot)$ is a zero-sum-free
semifield, so that every hypothesis which Part~I makes on the semiring, completeness apart, is
satisfied. The Kleisli
category of $\Dmon_{\R_{\ge0}}$ is the category of sets and finitely supported stochastic kernels, whose restriction to
finite sets is $\FinStoch$ \cite[Ex.~2.5]{fritz2020}. It is a Markov category with Dirac
determinism, representable with the simplex of finitely supported probability distributions as
distribution object, a.s.-compatibly representable, with conditionals given by the usual conditional
probabilities \cite[Ex.~11.6]{fritz2020} and Bayesian inversions given by Bayes' theorem. A
$\Dmon_{\R_{\ge0}}$-model is a McCullagh--Br\o ns model with finitely supported components whose
parameter functor takes values in sets (Section~\ref{sec:modelsoverS}). The logistic model of
Example~\ref{ex:linear}(2), read over $\Set$, is one, and so is every product model of
Proposition~\ref{prop:product} with a stochastic channel for which \eqref{cond:NV} holds. The models with countable sample spaces, such as the Poisson
regression model with the log link, are models over the completion $\Dc_S$ of
$S=([0,\infty],+,\cdot)$, the monad of the countably supported laws, for which Part~I holds as well
(Proposition~\ref{prop:completeresults}). The Fisherian part (Theorem~\ref{thm:tjur}) and the Bayesian part
(Propositions~\ref{prop:coherence}, \ref{prop:postnat} and~\ref{prop:postconverse}) apply under
their own hypotheses on the design data and on the model; in particular, the posteriors of the logistic model with respect to finitely
supported priors on $\omega^*$ are natural at $\psi$ if and only if the prior is coherent at
$\psi$, since the Bernoulli kernels of the logistic model have no zeros.

The probabilistic theory of~\cite{vaccarino2026} works instead in $\Stoch$, the Kleisli category of
the Giry monad on $\Meas$, which Remark~\ref{rem:price} describes as the measurable completion of
$\Dmon_{\R_{\ge0}}$: it is needed for the Gaussian models of Example~\ref{ex:linear},
whose sample spaces are $\R^u$. Of Part~I, the bridge (Theorem~\ref{thm:bridge}) and the Markov
structure (Theorem~\ref{thm:fritz}) hold in $\Stoch$, and so do parts (1), (2), (3) and (5) of
Theorem~\ref{thm:tjur}, which use no property of the monad. The unit $x\mapsto\del_x$ of the Giry
monad is injective at a measurable space if and only if the $\sigma$-algebra of the space separates
points \cite[Lemma~3.4(1)]{vaccarino2026}, so that it is not monic on $\Meas$; part (4) of the
theorem, which asks the unit to be monic at the targets $\Lambda(\omega)$ only, holds when their
$\sigma$-algebras separate points \cite[Prop.~5.11(1)]{vaccarino2026}. Dirac determinism fails in
general \cite[Ex.~10.4]{fritz2020}, which
is why the identification of the deterministic quantities with functionals of the parameter, and
the comparison of Remark~\ref{rem:arrowgiry}, require regularity hypotheses on the spaces; and
conditionals fail in general \cite[Ex.~11.3]{fritz2020}, which is why the Bayesian part is
restricted to the kernels whose inversions exist. On the full subcategory $\BorelStoch$ of standard
Borel spaces all four hypotheses hold: Dirac determinism \cite[Ex.~10.5]{fritz2020},
representability and a.s.-compatibility \cite[Ex.~3.2 and~3.22]{fritz2023}, conditionals
\cite[Ex.~11.7]{fritz2020}. Hence, for design data whose parameter and sample spaces are standard
Borel, Proposition~\ref{prop:postnat} applies verbatim: \emph{the Bayesian inversions of a
statistical model with respect to a coherent prior form a natural transformation over the class of
coherence, up to almost sure equality with respect to the prior predictive, and a prior whose
predictives and inversions are natural over a class is coherent over it}. This answers, for
proper priors on standard Borel parameter spaces, the question raised in~\cite{vaccarino2026}; the
question remains open for improper priors, which are states of no Markov category considered
here.

\begin{remark}\label{rem:densities}
In $\BorelStoch$ the naturality of the posteriors alone implies the coherence of the prior for
models with positive densities, by the argument of Proposition~\ref{prop:postconverse} with sums replaced by integrals.
Let $\mathbf P_\omega(\theta,dy)=p(y\mid\theta)\,\lambda(dy)$ with $p>0$ jointly measurable, for a $\sigma$-finite measure
$\lambda$ on the sample space, and let
$\tilde\pi\coloneqq\Theta(\psi)_*\pi_{\omega'}$. As in that proof, $m_{\omega'}(y)=\int p(y\mid\theta)\tilde\pi(d\theta)$
and the pushforward along $\Theta(\psi)$ of the posterior at $\omega'$ is the measure
$\tilde\pi(d\theta)p(y\mid\theta)/m_{\omega'}(y)$, the posterior of $\mathbf P_\omega$ under $\tilde\pi$.
If it equals $\pi_\omega(d\theta)p(y\mid\theta)/m_\omega(y)$ for $m_\omega$-almost all $y$, then
$m_\omega(y)\tilde\pi(d\theta)=m_{\omega'}(y)\pi_\omega(d\theta)$ as measures in $\theta$ for almost
all $y$, since $p(y\mid\theta)>0$ can be cancelled; integrating over $\theta$ gives
$m_\omega=m_{\omega'}$ almost everywhere, and then $\tilde\pi=\pi_\omega$. Thus, for proper priors
and positive likelihoods, the posteriors are natural if and only if the prior is coherent, which is
consistent with the theorem of Dawid, Stone and Zidek~\cite[p.~194]{dawid1973} that marginalisation
paradoxes do not arise from proper priors.
\end{remark}

The \emph{probabilistic}, the \emph{tropical} and the \emph{Boolean hexagon} are the
hexagon~\eqref{eq:hexagon} over the Giry monad, over $\Dc_\T$ and over $\Dc_\B$. A \emph{flat prior} is
constant on the parameter space, as a function with values in the semiring or, in $\Stoch$, as a density
with respect to a reference measure, such as Lebesgue measure on $\omega^*$.
What the probabilistic hexagon does not contain for the Gaussian linear model with known variance is the posterior of the flat prior, of which the
maximum likelihood estimator is the mean and the mode, as a Bayesian inversion: the flat prior on
$\omega^*$ is not a state when $\omega\ne0$; under full column rank the mean of the Gaussian ridge
posterior converges to the least squares estimator, and the posterior to that of the flat prior, as
the prior variance tends to infinity; and the estimator itself
is a deterministic morphism $\R^u\rsq\omega^*$ only under full column rank.

\section{The tropical instance: \texorpdfstring{$S=\T$}{S = T}}\label{sec:trop}

\subsection{The tropical semiring and the category \texorpdfstring{$\TropStoch$}{TropStoch}}\label{sec:tropstoch}

Recall from Example~\ref{ex:threesemirings} that the tropical semiring is
$\T=([0,\infty],\oplus,\odot)$ with $a\oplus b=\min(a,b)$ and $a\odot b=a+b$, with zero $\infty$,
unit $0$ and idempotent $\oplus$, and that it is entire, cancellative and zero-sum-free; it is
complete with $\sum=\inf$ (Section~\ref{sec:complete}) and admits conditionals by subtraction
(Proposition~\ref{prop:conditionals}(3)), also in the complete sense
(Proposition~\ref{prop:completeresults}). The following dictionary is used throughout.
\begin{center}
\small
\begin{tabular}{@{}lll@{}}
\toprule
in $(\R_{\ge0},+,\cdot)$ & in $\T=([0,\infty],\min,+)$ & meaning for costs\\
\midrule
sum $\sum_ia_i$ & $\inf_ia_i$ & the cheapest of several alternatives\\
product $ab$ & $a+b$ & the cost of doing two things\\
integral $\int f\,d\mu$ & $\inf_s\bigl(f(s)+c(s)\bigr)$ & the cheapest point, weighted by a cost\\
total mass $\int d\mu=1$ & $\inf c=0$ & normalisation: something is (nearly) free\\
$\mu(A)=0$ & $c=\infty$ on $A$ & the impossible event\\
density $d\nu/d\mu$ & difference $c'-c$ where $c<\infty$ & conditioning is subtraction\\
\bottomrule
\end{tabular}
\end{center}
By Proposition~\ref{prop:complete}, $\Dc_\T X=\Trop(X)$ is the set of all normalised costs on $X$
in the sense of Example~\ref{ex:threesemirings}, the functions $c\colon X\to[0,\infty]$ with
$\inf c=0$, with no restriction on the set where they are finite; the pushforward along
$f\colon X\to Y$ is
the inf-pushforward $(f_*c)(y)=\inf_{f(x)=y}c(x)$, with $\inf\emptyset=\infty$, called the
inf-marginal when $f$ is a projection; the Dirac state at $x$
is the cost which is $0$ at $x$ and $\infty$ elsewhere; the tensor product of costs is their sum
$(c\otimes c')(x,x')=c(x)+c'(x')$, whose marginals are $c$ and $c'$ because the other factor has
infimum $0$. The category $\TropStoch=\Kl(\Dc_\T)$ of Proposition~\ref{prop:complete}(1) has as
morphisms $k\colon X\rsq Y$ the cost kernels, the functions $k\colon X\times Y\to[0,\infty]$ with $\inf_yk(x,y)=0$ for every
$x$, composed by the $(\min,+)$ product
\begin{equation}\label{eq:minplus}
(k'\circ k)(x,z)=\inf_{y\in Y}\bigl(k(x,y)+k'(y,z)\bigr),
\end{equation}
which is the algebra of shortest paths: the cost of going from $x$ to $z$ is the infimum of
the costs through an intermediate $y$, and the associativity of~\eqref{eq:minplus} is Bellman's principle that
a sub-path of an optimal path is optimal. The Dirac kernel of a map $f$ is $\del f(x,y)=0$ if
$y=f(x)$ and $\infty$ otherwise, and $\FinTropStoch$ is the full subcategory of the finite sets,
whose morphisms are the matrices with entries in $[0,\infty]$ and a $0$ in every row. The
normalised costs are the densities of the cost measures of Akian, Quadrat and
Viot~\cite[\S2]{akian1998}, that is, the normalised idempotent measures on all subsets of Maslov's
idempotent analysis
\cite[\S1.4 and Appendix, \S2]{kolokoltsov1997}, \cite[Ex.~5.2]{litvinov1998}, which Zarichnyi
studies on compact spaces~\cite[Def.~2.1 and Thm.~3.4]{zarichnyi2010}, and the cost kernels between
finite sets are the transition costs of their Bellman chains~\cite[\S7]{akian1998};
here they live on sets, where no topology is needed because every family in $[0,\infty]$ has an
infimum.

\begin{corollary}\label{cor:tropprops}
$\TropStoch$ is a Markov category, with $\copyy_X=\del\Delta_X$ and $\dell_X=\del!_X$, and:
\begin{enumerate}
\item a cost kernel is deterministic if and only if it is a Dirac kernel, so that
$\TropStoch_{\mathrm{det}}=\Set$ with no hypothesis on the objects;
\item it is representable, with distribution object $\Trop(Y)$ and with the evaluation
$\samp_Y(c,y)=c(y)$ as sampling map, and it is a.s.-compatibly representable: two cost kernels
$f,g\colon X\rsq Y$ are $\alpha$-a.s.\ equal, for a state $\alpha$ on $X$, if and only if
$f(x,\cdot)=g(x,\cdot)$ for every $x$ with $\alpha(x)<\infty$;
\item it has conditionals: for a state $\nu$ on $X\otimes Y$ with marginal $\nu_X(x)=\inf_y\nu(x,y)$,
one may take $\nu|_X(x,y)=\nu(x,y)-\nu_X(x)$ where $\nu_X(x)<\infty$ and $0$ elsewhere; the prior
predictive of a prior $\pi$ on $\Theta$ and a kernel $k\colon\Theta\rsq Y$ is
$m(y)=\inf_\theta(\pi(\theta)+k(\theta,y))$, and the Bayesian inversion is
\begin{equation}\label{eq:tropbayes}
k^\dagger_\pi(y,\theta)=\pi(\theta)+k(\theta,y)-m(y)\quad\text{where }m(y)<\infty,\qquad
\pi(\theta)+k(\theta,y)=k^\dagger_\pi(y,\theta)+m(y),
\end{equation}
Bayes' theorem with products replaced by sums;
\item it is strictly positive and causal, so that the synthetic theorems on sufficient statistics
of \cite[\S\S14--16]{fritz2020} hold in it.
\end{enumerate}
\end{corollary}

\begin{proof}
Propositions~\ref{prop:entire}, \ref{prop:ascompat} and~\ref{prop:conditionals} for the complete
semiring $\T$, through Proposition~\ref{prop:completeresults}; the explicit formulas are the formulas of
those propositions written in $\T$, where the product $f_X(a;x)\cdot q(y)=f(a;x,y)$ reads
$\nu_X(x)+q(y)=\nu(x,y)$ and is solved by subtraction.
\end{proof}

Part (1) should be compared with the situation in $\Stoch$, where the identification of the
deterministic kernels with maps is proved for countably generated separating $\sigma$-algebras
\cite[Ex.~10.4, 10.5]{fritz2020} (Section~\ref{sec:det}); tropically it is pointwise, because a
cost is a function
on $X$ and not a measure on a $\sigma$-algebra. Part (3) is the tropical form of
Section~\ref{sec:bayesnotions}, and its conditional is the conditional cost excess
of~\cite[Def.~2.5 and~2.6]{akian1998}; what the corollary adds is that it is a conditional of a
Markov category. The state $\pi(\theta)+k(\theta,y)$ in~\eqref{eq:tropbayes} is
the joint cost of parameter and data.

\subsection{Learning models}\label{sec:learning}

\begin{definition}\label{def:ermdatum}
An \emph{ERM datum} (ERM for empirical risk minimisation) is a channel datum (Definition~\ref{def:channeldatum}) over the completed
monad $\Dcp_\T$ of Proposition~\ref{prop:complete}: for every response scale $v$ a set $\hat v$ of
\emph{predictions} and a \emph{loss} $\ell_v\colon v\times\hat v\to[0,\infty]$ on the set $v$ of
responses (the set $I(v)$ of Definition~\ref{def:powerdata}, the base category being $\Set$), regarded as the
$\T$-kernel $\kappa_v(\hat y,y)\coloneqq\ell_v(y,\hat y)$, and for every covariate space $\omega$ and point
$a\in\omega$ a \emph{predictor} $h^\omega_a=h^{v,\omega}_a\colon\Theta(\omega)\to\hat v$, $\theta\mapsto h_\theta(a)$,
natural in the sense of~\eqref{eq:prednat}. The product model of the datum is called its
\emph{cost family} $\mathbf C$. Its component at a scale $v$ and a design $d=(u,\omega,x)$ is the
$\T$-kernel $\mathbf C_{v,d}\colon\Theta(\omega)\rsq v^u$ with
\begin{equation}\label{eq:costfamily}
\mathbf C_{v,d}(\theta,y)\;=\;\sum_{i\in u}\ell_v\bigl(y_i,h_\theta(x(i))\bigr),\qquad \theta\in\Theta(\omega),\ y\in v^u,
\end{equation}
and the number $\mathbf C_{v,d}(\theta,y)$ is the \emph{total empirical risk} of $\theta$ on the data $y$ of the design $d$. The \emph{tropical
normaliser} of the loss is $\Zt_v(\hat y)\coloneqq\inf_{y\in v}\ell_v(y,\hat y)$, the cost of the
best possible response to $\hat y$, and the loss is \emph{tropically normalised} if $\Zt_v\equiv0$,
i.e.\ if the channel $\kappa_v$ is total. A \emph{learning model} is a $\Dc_\T$-model.
\end{definition}

The predictors of all the models of Example~\ref{ex:linear} are of this form, with a loss in the
place of the channel, and so are those of the generalised linear models of Remark~\ref{rem:glm}: the one-way layout with
$h_{(\mu,\sigma^2)}(a)=\mu_a$, linear regression with $h_\beta(x)=\beta(x)$, and classification
with a linear score; so is a feed-forward network whose first layer is linear
(Example~\ref{ex:mlp} below). The cost~\eqref{eq:costfamily} is the total
risk and not the average $|u|^{-1}\mathbf C_{v,d}$. For a tropically normalised loss and an
inclusion of $u$ in $u'$, the inf-marginal of the average at $u'$ is $|u|/|u'|$ times the average
at $u$, so that the averaged family fails \eqref{cond:NU} at every inclusion which discards a unit,
wherever the cost is neither $0$ nor $\infty$. The sample size by which the average divides is, by
analogy, the sample-indexed quantity of Example~\ref{ex:sampleindexed}, on which no Tjur-meaningful
quantity can depend. The same applies to every quantity ``per observation''.

In machine learning, $\ell_v(y,\hat y)$ is read at a fixed response $y$, as the error of the
prediction $\hat y$, a cost on the predictions. Definition~\ref{def:ermdatum} reads the same number at a fixed
prediction, as a cost on the responses, since a model is a kernel from the parameters to the data.
This is the reading of a loss as a likelihood, as when the squared error $(y-\hat y)^2$ is the
negative log-density, up to an additive constant, of a Gaussian response with mean $\hat y$.
Empirical risk minimisation fixes the data $y$ and minimises $\mathbf C_{v,d}(\theta,y)$ over
$\theta$. It reads the cost family in its other variable, as the likelihood function reads a
statistical model.
The two readings are normalised differently. The normaliser $\Zt_v(\hat y)$ is an infimum over the
responses, and it can be positive when $\inf_{\hat y}\ell_v(y,\hat y)=0$ for every $y$, as for the
logistic loss $\log(1+e^{-yt})$ of a label $y=\pm1$ at a score $t$, where
$\Zt(t)=\log(1+e^{-|t|})$.

\begin{example}\label{ex:mlp}
A feed-forward network with rectified linear units is an ERM datum, whatever its architecture
and its loss. Take
$\catO=\mathrm{Vect}^{\mathrm{fd}}_\R$, $\catV$ with a single object and only its identity,
$I(v)=\R$, $\hat v=\R$, and widths $k_0=\dim\omega$, $k_1,\dots,k_{L-1}\ge1$, $k_L=1$. The
parameter functor is
\[
\Theta(\omega)\;=\;\Hom(\omega,\R^{k_1})\times\Theta_{\mathrm{rest}},\qquad
\Theta_{\mathrm{rest}}\;\coloneqq\;\R^{k_1}\times\prod_{l=2}^{L}\bigl(\Hom(\R^{k_{l-1}},\R^{k_l})\times\R^{k_l}\bigr),
\]
a parameter being $\theta=(W_1,b_1,W_2,b_2,\dots,W_L,b_L)$, with
$\Theta(\psi)(W_1,\vartheta)=(W_1\circ\psi,\vartheta)$: only the first layer sees the covariates.
The predictor is
\[
h_\theta(a)\;=\;W_L\,\sigma\bigl(W_{L-1}\cdots\sigma(W_1a+b_1)\cdots+b_{L-1}\bigr)+b_L,\qquad
\sigma(z)_j=\max(0,z_j),
\]
and \eqref{eq:prednat} reads $h_{\Theta(\psi)\theta}(a)=h_\theta(\psi a)$, which holds because
$(W_1\circ\psi)a=W_1(\psi a)$ and the other layers do not depend on $a$; every real number is a
reachable prediction, by the bias $b_L$. The hexagon sees nothing of the architecture beyond the
first layer. Batch normalisation in its training mode is excluded for the reason of
Example~\ref{ex:nonexamples}: the prediction at a unit depends on the covariates of the other
units of the batch, and the family is not a product model. Two bounded losses on $\R$ are the
biweight loss of Tukey \cite[\S7]{beaton1974},
\[
\ell(y,\hat y)\;=\;\rho_c(y-\hat y),\qquad
\rho_c(z)\;=\;\frac{c^2}{6}\Bigl(1-\bigl(1-(z/c)^2\bigr)^3\Bigr)\ \text{for }|z|\le c,\quad
\rho_c(z)\;=\;\frac{c^2}{6}\ \text{for }|z|\ge c,
\]
and the clipped absolute loss $\min(|y-\hat y|,c)$. Both are functions of $y-\hat y$ with
infimum $0$, and hence tropically normalised.
\end{example}

\begin{remark}\label{rem:fixeddesign}
A design is chosen, not drawn: the design map carries no probability measure, and a learning model
is a cost on $v^u$ given the design and the parameter, as a statistical model is a law on $v^u$
given the same data. The product form~\eqref{eq:costfamily} is the independence of the units given
$\theta$ and the design, and the naturality in $\catU$ is, at the bijections, the invariance under
a relabelling of the units with their covariates, that is, the exchangeability of the units with
the same covariate value, and at the proper inclusions the consistency of the marginals. The hypothesis
that the pairs $(x(i),y_i)$ are drawn independently from one fixed probability distribution is a
state on $(\omega\times v)^u$, which appears nowhere in Part~I; the statements of learning theory
which quantify over it, such as the generalisation bounds, concern the pairing of a cost of
$\TropStoch$ with a state of $\Stoch$ on the same object, and not the objects of either hexagon.
\end{remark}

\begin{proposition}\label{prop:naturality}
Fix an ERM datum and a scale $v$. For every morphism $(\varphi,\psi)\colon d\to d'$ of designs,
where $u'=\varphi(u)\sqcup w$, and for every $\theta'\in\Theta(\omega')$,
\begin{equation}\label{eq:star}
\bigl(\id_{v^u}\otimes\dell_{v^w}\bigr)\circ\mathbf C_{v,d'}(\theta',\cdot)\;=\;\mathbf C_{v,d}\bigl(\Theta(\psi)\theta',\cdot\bigr)\;+\;\sum_{j\in w}\Zt_v\bigl(h_{\theta'}(x'(j))\bigr)
\end{equation}
as costs on $v^u$: the inf-marginal of the cost at the larger design is the cost at the smaller
design plus a constant, the \emph{defect}, which is the sum of the normalisers at the discarded
predictions. Consequently:
\begin{enumerate}
\item the cost family is natural at every morphism with $\varphi$ bijective, in particular over
the subcategory $\catD_u$ of Section~\ref{sec:priorconv}: condition \eqref{cond:NO} always holds;
\item if $\Zt_v$ is finite at the reachable predictions, as for every loss with finite values, it
is natural at $(\varphi,\psi)$ if and only if $\Zt_v$ vanishes at the predictions of the discarded
units;
\item $\mathbf C_{v,d}(\theta,\cdot)$ is a normalised cost for all $(d,\theta)$ if and only if
$\Zt_v$ vanishes on the reachable predictions, and then the cost family is a learning model
whenever \eqref{cond:NV} holds, as when $\catV$ is discrete: this is
Proposition~\ref{prop:product}(3) for the monad $\Dcp_\T$, with the defect made explicit.
\end{enumerate}
\end{proposition}

\begin{proof}
The inf-marginal over the coordinates in $w$ of a sum of terms each depending on one coordinate
is the sum of the retained terms plus the sum of the infima of the discarded ones:
\begin{multline*}
\inf_{y''\in v^w}\Bigl(\sum_{i\in u}\ell\bigl(y_i,h_{\theta'}(x'(\varphi i))\bigr)+\sum_{j\in w}\ell\bigl(y''_j,h_{\theta'}(x'(j))\bigr)\Bigr)\\
=\sum_{i\in u}\ell\bigl(y_i,h_{\theta'}(x'(\varphi i))\bigr)+\sum_{j\in w}\Zt\bigl(h_{\theta'}(x'(j))\bigr).
\end{multline*}
By~\eqref{eq:prednat} and the comma condition~\eqref{eq:comma}, $h_{\theta'}(x'(\varphi i))=h_{\theta'}(\psi x(i))=h_{\Theta(\psi)\theta'}(x(i))$,
so the first sum is $\mathbf C_{v,d}(\Theta(\psi)\theta',y)$. This is~\eqref{eq:star}. (1): the defect
is an empty sum. (2): the cost $\mathbf C_{v,d}(\Theta(\psi)\theta',\cdot)$ is finite at some
response, its infimum being a finite sum of values of $\Zt$, so that the defect can be cancelled
and the family is natural at $(\varphi,\psi)$ if and only if the defect vanishes at every $\theta'$;
a sum of nonnegative terms vanishes if and only if each term does. (3):
$\inf_y\mathbf C_{v,d}(\theta,y)=\sum_i\Zt(h_\theta(x(i)))$, which vanishes for all $(d,\theta)$ if and
only if $\Zt$ vanishes on the reachable predictions, as the designs with one unit show. The
components are then cost kernels which satisfy \eqref{cond:NO} by (1) and \eqref{cond:NU} by (2),
and with \eqref{cond:NV} they form a $\Dc_\T$-model, Theorem~\ref{thm:bridge} for $\Dc_\T$ needing
no finiteness or measurability hypothesis. The condition is that of
Proposition~\ref{prop:product}(3), the composite $\dell_v\circ\kappa_v\circ\del h^\omega_a$ being the
function $\theta\mapsto\Zt_v(h_\theta(a))$.
\end{proof}

The deterministic learning models are the natural families of maps $\Theta(\omega)\to v^u$, i.e.\
the hypothesis families with the \emph{exact loss}, $0$ if $y=\hat y$ and $\infty$ otherwise, which
is normalised: this is the realisable case of learning theory, and it is a learning model with no
condition at all. The non-examples of Example~\ref{ex:nonexamples}, empirical centring and
normalisation across the sample, are not product models, since their predictor at a unit depends on
the covariates of the other units. Condition \eqref{cond:NV} is computed in the same way: when
$\hat v=I(v)$ and the predictors are natural in the scale, $h^{v',\omega}_a=I(\alpha)\circ h^{v,\omega}_a$,
\eqref{cond:NV} holds at $\alpha\colon v\to v'$
if and only if $\ell_{v'}(y',I(\alpha)\hat y)=\inf_{y\in I(\alpha)^{-1}(y')}\ell_v(y,\hat y)$ for all $y'$ and
all reachable $\hat y$; the $0$--$1$ loss $[y\ne\hat y]$ satisfies it under every surjective coarsening of the labels, while
the squared loss satisfies it under $y\mapsto\pm y+b$ and not under rescalings, which is
Remark~\ref{rem:scale} again: the behaviour of least squares under a conversion of the response scale is an
equivariance, not a naturality, and $\catV$ is taken discrete for the regression examples.

\begin{example}\label{ex:oneway}
In the one-way layout (Example~\ref{ex:linear}(1)) with the squared loss and $\omega'=\{a,b\}$,
$u'=\{1,2,3\}$, $x'(1)=x'(2)=a$, $x'(3)=b$, the cost at $d'$ is $(y_1-\mu_a)^2+(y_2-\mu_a)^2+(y_3-\mu_b)^2$; removing the unit $3$ and
restricting to $\omega=\{a\}$ is a Tjur reduction, and the infimum over $y_3$ of the last term is
$0$: the square commutes. With the logistic loss $\log(1+e^{-yt})$ of a label $y=\pm1$ at the score $t=\mu_{x(i)}$, the infimum over
$y_3$ is the residual cost $\log(1+e^{-|\mu_b|})>0$ of Example~\ref{ex:tropbinary}, which depends
on $\mu_b$, and the logistic cost family is not a learning model. The logistic model is
nevertheless a statistical model (Example~\ref{ex:linear}(2)); the next subsection explains the
discrepancy.
\end{example}

\subsection{Two normalisations of a loss}\label{sec:losses}

Fix a response scale $v$, a reference measure $\nu$ on $I(v)$, counting measure if $I(v)$ is
countable and Lebesgue measure if it is an interval, and a loss
$\ell\colon v\times\hat v\to[0,\infty]$ which is measurable in the response.

\begin{definition}\label{def:twonorm}
The \emph{probabilistic normaliser} of $\ell$ is $\Zp(\hat y)\coloneqq\int_ve^{-\ell(y,\hat y)}\nu(dy)\in[0,\infty]$.
The loss is \emph{probabilistically normalisable} if $\Zp$ is finite, positive and constant on the
reachable predictions, and \emph{tropically normalisable} if $\Zt$ (see Definition \ref{def:ermdatum}) is finite and constant on them.
\end{definition}

When $I(v)=\hat v=\R$ with Lebesgue measure, a loss of the form $\ell(y,\hat y)=f(y-\hat y)$, with
$f\colon\R\to[0,\infty]$ measurable, is called \emph{translation-invariant}. Its two normalisers
are constant, $\Zt=\inf f$ and, by the invariance of Lebesgue measure, $\Zp=\int e^{-f}$. It is
tropically normalised when $\inf f=0$ and probabilistically normalisable exactly when
$0<\int e^{-f}<\infty$. In that case it is, up to an additive constant, the negative log-density of
a \emph{location family}, the family of the translates $p(y-\hat y)$ of the probability density
$p=e^{-f}/\int e^{-f}$.

\begin{proposition}\label{prop:twonorm}
Let an ERM datum be given with $\catV$ discrete.
\begin{enumerate}
\item If $\ell$ is probabilistically normalisable with constant $\Zp$, then the formula
$\kappa(dy\mid\hat y)=e^{-\ell(y,\hat y)}\nu(dy)/\Zp$ defines a Markov kernel from the reachable
predictions to $v$, and the product model $\bigotimes_{i\in u}\kappa(\cdot\mid h_\theta(x(i)))$ is a
statistical model, the parameter sets and the predictions carrying their discrete
$\sigma$-algebras (Remark~\ref{rem:bronsvertex}), whose negative log-density is
$\mathbf C_{v,d}(\theta,y)+|u|\log\Zp$; its maximum likelihood estimator is the empirical risk
minimiser of $\ell$ at every design. Conversely, a loss which is, up to an additive constant, the
negative log-density of a Markov kernel with respect to $\nu$ is probabilistically normalisable.
\item If $\ell$ is tropically normalisable with constant $\Zt$, then $\ell-\Zt$, restricted to the
reachable predictions, is a tropically normalised loss, its cost family is a learning model, and it
has the same empirical risk minimisers as $\ell$ at every design.
\item If $\ell=-\log p(\cdot\mid\hat y)$ for a family $p(\cdot\mid\hat y)$ of probability mass functions on a countable $v$, then
$\Zt(\hat y)=-\log\max_yp(y\mid\hat y)=H_\infty(p(\cdot\mid\hat y))$, the min-entropy of the
predictive distribution: the defect of Proposition~\ref{prop:naturality} is the sum of the
min-entropies of the discarded predictions.
\end{enumerate}
\end{proposition}

\begin{proof}
(1) The kernel is well defined at the reachable predictions, where its normaliser is the constant,
and with the discrete $\sigma$-algebras the predictors and the kernel are measurable; the product
model is natural by
Proposition~\ref{prop:product}(2) in $\Stoch$, since a Markov kernel is total, and \eqref{cond:NV} is
empty. The density of the product is $\prod_ie^{-\ell(y_i,\hat y_i)}/\Zp$, whose negative logarithm is
$\mathbf C_{v,d}(\theta,y)+|u|\log\Zp$ with a constant independent of $\theta$. The converse is the
definition. (2) $\inf_y(\ell(y,\hat y)-\Zt(\hat y))=0$, and the cost family of $\ell-\Zt$ is
$\mathbf C_{v,d}-|u|\Zt$, so Proposition~\ref{prop:naturality}(3) applies and the minimisers are
unchanged. (3) is the definition of $\Zt$.
\end{proof}

A loss is \emph{natural in the probabilistic hexagon}, for the reference measure $\nu$, if it is
probabilistically normalisable, and \emph{natural in the tropical hexagon} if it is tropically
normalisable. By Proposition~\ref{prop:twonorm}, for a discrete $\catV$, its cost family is then, up to a constant for each
unit, the negative log-density of a statistical model in the first case and a learning model in the
second, and the hexagon is said to carry a natural object.

The two losses which statistics attaches to a generalised linear model, the negative
log-likelihood and the deviance, can fall on different sides of this distinction. The channel of such
a model (Remark~\ref{rem:glm}) is a family of the
form~\cite[\S2.2.2, eq.~(2.4)]{mccullagh1989}, which we now write out. Let the scale $v$ have
$I(v)\subseteq\R$ a Borel set carrying a reference measure $\nu$, counting measure or Lebesgue
measure. An \emph{exponential dispersion family} on $I(v)$ consists of an open interval
$N\subseteq\R$ of \emph{canonical parameters}, a smooth strictly convex function $b\colon N\to\R$,
a set $\Phi\subseteq\R_{>0}$ of \emph{dispersions} and a function $c$ such that
\[
p(y\mid\theta,\phi)\;=\;\exp\Bigl(\frac{y\theta-b(\theta)}{\phi}+c(y,\phi)\Bigr),\qquad\theta\in N,\ \phi\in\Phi,
\]
is a probability density with respect to $\nu$. Its mean is $\mu=b'(\theta)$, where $b'$ is the derivative of $b$. The derivative $b'$ is a
diffeomorphism of $N$ onto an open interval $\mathcal M$, the \emph{mean domain}, whose inverse we
write $\theta(\mu)$. The channel is $\kappa(\mu,\phi)=p(\cdot\mid\theta(\mu),\phi)\,\nu$, a Markov
kernel $\mathcal M\times\Phi\rsq v$ which is measurable in $(\mu,\phi)$. The Gaussian family is
$b(\theta)=\theta^2/2$ with $\nu$ Lebesgue measure on $\R$, $\mathcal M=\R$ and $\Phi=\R_{>0}$ or
$\{\sigma_0^2\}$; the Bernoulli family is $b(\theta)=\log(1+e^\theta)$ with $\nu$ counting measure
on $\{0,1\}$, $\mathcal M=(0,1)$ and $\Phi=\{1\}$.

Fix such a family and a dispersion $\phi\in\Phi$, write $\mathcal Y\coloneqq I(v)$ for its set of
responses, and take $\nu$ as the reference measure of Definition~\ref{def:twonorm}. The predictor
is $h^\omega_a(\beta)=g^{-1}(\eta)$ on $\Theta(\omega)=\omega^*$, as in Remark~\ref{rem:glm}, with
$\eta=\beta(a)$ the linear predictor and the link $g$ a diffeomorphism of $\mathcal M$ onto $\R$,
so that the reachable predictions fill $\hat v=\mathcal M$. The \emph{unit deviance} of the family is
\[
d(y,\mu)\;\coloneqq\;2\Bigl(\sup_{\theta'\in N}\bigl(y\theta'-b(\theta')\bigr)-\bigl(y\,\theta(\mu)-b(\theta(\mu))\bigr)\Bigr),
\qquad y\in \mathcal Y,\ \mu\in\mathcal M,
\]
which is $\phi$ times twice the log-likelihood ratio against the saturated model
\cite[\S2.3.1]{mccullagh1989}. Put
\[
\ell^{\log}(y,\mu)\;\coloneqq\;-\log p\bigl(y\mid\theta(\mu),\phi\bigr),\qquad
\ell^{\mathrm{dev}}(y,\mu)\;\coloneqq\;\frac{d(y,\mu)}{2\phi},
\]
the \emph{log-loss} and the \emph{deviance loss}. The log-loss has values in $(-\infty,\infty]$, and
in $[0,\infty]$ when the densities are at most $1$, as with counting measure;
Definition~\ref{def:twonorm} applies as written. With
$a(y,\phi)\coloneqq-\phi^{-1}\sup_{\theta'\in N}\bigl(y\theta'-b(\theta')\bigr)-c(y,\phi)$, one has
$e^{-a(y,\phi)}=\sup_{\theta\in N}p(y\mid\theta,\phi)$, the maximised likelihood, so that the deviance
loss is the log-loss minus its infimum over the predictions. With counting measure the maximised likelihood is at most $1$, so
that the unit deviance is finite on $\mathcal Y$.

\begin{proposition}\label{prop:glmloss}
Let $\ell^{\log}$ and $\ell^{\mathrm{dev}}$ be the log-loss and the deviance loss, at a dispersion
$\phi$, of an exponential dispersion family whose unit deviance is finite on $\mathcal Y$.
\begin{enumerate}
\item $\ell^{\log}-\ell^{\mathrm{dev}}=a(y,\phi)$ does not depend on $\mu$. Hence the two cost families have the same empirical risk minimisers at
every design, and the two losses agree up to an additive constant if and only if $a(\cdot,\phi)$ is
constant on $\mathcal Y$.
\item $\Zp(\ell^{\log})\equiv1$, and $\Zt(\ell^{\log})(\mu)=-\log\sup_{y\in \mathcal Y}p(y\mid\theta(\mu),\phi)$,
the min-entropy of the predictive law when $\mathcal Y$ is countable.
\item $d(y,\mu)\ge0$, with equality if and only if $y=\mu$; in particular $d(y,\mu)>0$ for every
$\mu$ when $y\in \mathcal Y\setminus\mathcal M$. For $\mu\in\mathcal M$,
$\Zt(\ell^{\mathrm{dev}})(\mu)=0$ if and only if $\mu$ is in the closure of $\mathcal Y$. Hence
$\ell^{\mathrm{dev}}$ is tropically normalised on $\mathcal M$ if and only if $\mathcal M$ is
contained in the closure of $\mathcal Y$, as for the Gaussian, gamma and inverse Gaussian families;
for a discrete $\mathcal Y$ it is not, and for the Bernoulli, binomial and Poisson families $\Zt$
vanishes on $\mathcal M\cap\mathcal Y$ only, the families being those of
\cite[Table~2.1]{mccullagh1989}.
\item $\Zp(\ell^{\mathrm{dev}})(\mu)=\int_{\mathcal Y}e^{a(y,\phi)}p(y\mid\theta(\mu),\phi)\,\nu(dy)$, the
expectation of $e^{a(Y,\phi)}$ under the predictive law. It is finite and constant in $\mu$ if and
only if $a(\cdot,\phi)$ is constant $\nu$-almost everywhere, that is, if and only if the two losses
agree up to an additive constant, $\nu$-almost everywhere.
\item If $N=\R$ and the link is the canonical one, $g=(b')^{-1}$, so that $\eta=\theta$, then both
losses are convex in $\eta$, and the two cost families are convex in $\beta$ at every design.
\end{enumerate}
\end{proposition}

\begin{proof}
(1) Since $-\log p(y\mid\theta,\phi)=-\phi^{-1}(y\theta-b(\theta))-c(y,\phi)$, adding and
subtracting $\phi^{-1}\sup_{\theta'}(y\theta'-b(\theta'))$ gives the identity; the cost families
differ by $\sum_ia(y_i,\phi)$, which does not depend on $\theta$.

(2) $e^{-\ell^{\log}}$ is the
density of a probability measure, and the formula for $\Zt$ is its definition. 

(3) The supremum
is at least the value at $\theta'=\theta(\mu)$. Since $b$ is strictly convex,
$\theta'\mapsto y\theta'-b(\theta')$ is strictly concave on $N$ with derivative $y-b'(\theta')$, so
it has a critical point if and only if $y\in b'(N)=\mathcal M$, in which case the supremum is
attained at the unique $\theta'$ with $b'(\theta')=y$, i.e.\ at $\theta(y)$, and $d(y,\mu)=0$ if and
only if $\theta(\mu)=\theta(y)$, i.e.\ $\mu=y$; if $y\notin\mathcal M$ the function is strictly
monotone on the open interval $N$, the supremum is not attained, and $d(y,\mu)>0$ for every $\mu$.
This argument does not use that $y\in\mathcal Y$: for every real $y$ the supremum, finite or not,
defines $d(y,\mu)\in[0,\infty]$, which vanishes at $y=\mu$ alone, is convex in $y$, as a supremum of
affine functions, and is continuous at $\mu$, being finite on the open interval $\mathcal M$. If
$\mathcal Y$ does not meet $(\mu-\varepsilon,\mu+\varepsilon)$, the infimum of $d(\cdot,\mu)$ over
$\mathcal Y$ is at least the smaller of $d(\mu-\varepsilon,\mu)$ and $d(\mu+\varepsilon,\mu)$, by
convexity, and is positive; if $y_n\to\mu$ in $\mathcal Y$ then $d(y_n,\mu)\to0$. An open interval is
not contained in the closure of a discrete set.

(4) $e^{-\ell^{\mathrm{dev}}}=e^{a(y,\phi)}e^{-\ell^{\log}}$, which gives the formula and one
implication. If $\Zp(\ell^{\mathrm{dev}})$ equals a constant $C<\infty$ on $\mathcal M$ then, with
$Q\coloneqq e^{c(\cdot,\phi)}\nu$,
$\int e^{y\theta/\phi}e^{a(y,\phi)}Q(dy)=C\int e^{y\theta/\phi}Q(dy)<\infty$ for every $\theta\in N$;
two measures whose Laplace transforms are finite and equal on an open interval are equal, so that
$e^{a(\cdot,\phi)}=C$ $\nu$-almost everywhere. 

(5) Under the canonical link
$\ell^{\log}(y,\mu)=\phi^{-1}(b(\eta)-y\eta)-c(y,\phi)$ is convex in $\eta$ because $b$ is,
$\ell^{\mathrm{dev}}$ differs from it by a term independent of $\eta$, and $\eta=\beta(x(i))$ is
linear in $\beta$.
\end{proof}

Part (5) is where the canonical link $g=(b')^{-1}$, available when $N=\R$, is distinguished; the
naturality conditions of the probabilistic hexagon do not see the link at all (Remark~\ref{rem:glm}).

\begin{example}\label{ex:table}
The two normalisations are independent, and the usual losses fall into all four classes, named
in the table by the normalisers for which the loss is normalisable.
\begin{center}
\small
\begin{tabular}{@{}l>{\raggedright\arraybackslash}p{6.7cm}>{\raggedright\arraybackslash}p{6.3cm}@{}}
\toprule
normalisable & loss & comment\\
\midrule
both & translation-invariant losses $\ell=f(y-\hat y)$, $\int e^{-f}<\infty$ & squared, absolute, Huber, pinball, $\epsilon$-insensitive\\
 & $0$--$1$ on a finite label set & $\Zp=1+(|v|-1)e^{-1}$: the symmetric channel\\
\addlinespace
$\Zp$ only & logistic $\log(1+e^{-yt})$, $y=\pm1$ & $\Zt(t)=\log(1+e^{-|t|})$; it is the Bernoulli deviance loss\\
 & Poisson log-loss on $y\in\N$ & $\Zt(\lambda)=-\log\max_y\mathrm{Pois}(y;\lambda)$\\
 & log-loss of the gamma and inverse Gaussian families & gamma, $\phi\le1$: $\Zt(\mu)=\log\mu+\text{const}$\\
\addlinespace
$\Zt$ only & relative squared error $((y-\hat y)/\hat y)^2$, $y,\hat y>0$ & $\Zp(\hat y)=\hat y\sqrt\pi\,(1+\operatorname{erf}1)/2$\\
 & unit deviance of the gamma and inverse Gaussian families & gamma: $\Zp(\mu)=\mu e^2/4$ for the loss $d$\\
\addlinespace
neither & Poisson unit deviance $2(y\log(y/\lambda)-y+\lambda)$ & $\Zt(\lambda)=0$ only for $\lambda\in\N$\\
 & hinge $\max(0,1-yt)$, $y=\pm1$ & $\Zt(t)=\max(0,1-|t|)$; $\Zp(0)=2/e$, $\Zp(2)=1+e^{-3}$\\
\bottomrule
\end{tabular}
\end{center}
\emph{Both.} For the translation-invariant losses named, $\Zp=\int e^{-f}$ is finite and
$\Zt=\inf f=0$. For the $0$--$1$ loss, $\Zp=\sum_ye^{-[y\ne\hat y]}=1+(|v|-1)e^{-1}$ and
$\Zt=\min_y[y\ne\hat y]=0$. Its probabilistic reading is the symmetric channel, which puts mass
$e/(e+|v|-1)$ on $\hat y$ and spreads the rest uniformly, and its empirical risk minimiser is
the maximum likelihood estimator of a deterministic predictor followed by this channel, not by the
Bernoulli one of Example~\ref{ex:linear}(2).

\emph{$\Zp$ only.} For the logistic loss, $e^{-\ell(y,t)}=\expit(yt)$ and
$\expit(t)+\expit(-t)=1$, so that $\Zp=1$, while $\Zt(t)=\min_y\ell(y,t)=\log(1+e^{-|t|})$ is
positive and depends on $t$. It is both the log-loss and the deviance loss of the Bernoulli family,
whose saturated log-likelihood is $0$. For the Poisson log-loss, $\Zp=\sum_ye^{-\ell}=1$, while
$\Zt=\min_y\ell$, the min-entropy of the Poisson law, is not constant. For the log-losses of the
gamma and the inverse Gaussian families, $\Zp=1$ and $\Zt$ is minus the logarithm of the supremum
of the density (Proposition~\ref{prop:glmloss}(2)), which depends on the mean. For the gamma family
the supremum is proportional to $\mu^{-1}$ when $\phi\le1$, so that $\Zt(\mu)=\log\mu$ up to a constant, and
infinite when $\phi>1$, where $\Zt=-\infty$.

\emph{$\Zt$ only.} For the relative squared error on $(0,\infty)$, $\Zt=0$, while
$\Zp(\hat y)=\int_0^\infty e^{-\ell}dy=\hat y\int_{-1}^\infty e^{-z^2}dz=\hat y\sqrt\pi\,(1+\operatorname{erf}1)/2$.
For the unit deviances of the gamma and the inverse
Gaussian families, $\Zt=0$ by Proposition~\ref{prop:glmloss}(3), the mean domain being
$\mathcal Y=(0,\infty)$, and they are not probabilistically normalisable by part (4), with
$a(\cdot,\phi)$ equal to $\log y$ up to a constant for the first and
$\tfrac32\log y+\tfrac12\log(2\pi\phi)$ for the second. For the gamma family,
$d(y,\mu)=2(y/\mu-\log(y/\mu)-1)$ and
$\int_0^\infty e^{-d}dy=\mu e^2\int_0^\infty s^2e^{-2s}ds=\mu e^2/4$, the normaliser of the
deviance loss at $\phi=\tfrac12$.

\emph{Neither.} The Poisson unit deviance $d(y,\lambda)=2(y\log(y/\lambda)-y+\lambda)$ has
$\Zt(\lambda)=0$ exactly when $\lambda\in\N$ (Proposition~\ref{prop:glmloss}(3)), and
$\Zp(\lambda)=e^{-2\lambda}\sum_{y\in\N}(e\lambda/y)^{2y}$ is not constant. The Poisson log-loss,
which is ``$\Zp$ only'', differs from $d/2$ by $\log y!-y\log y+y$. For the hinge loss,
$\Zt(t)=\max(0,1-|t|)$, and $\Zp(t)=e^{-\max(0,1-t)}+e^{-\max(0,1+t)}$ takes the values $2/e$ at
$0$ and $1+e^{-3}$ at $2$.
\end{example}

\begin{example}\label{ex:perceptron}
The tropical renormalisation of the logistic loss is the perceptron loss, the perceptron cost of
Example~\ref{ex:tropbinary}:
\[
\log(1+e^{-yt})-\log(1+e^{-|t|})=\max(0,-yt),\qquad y=\pm1 ,
\]
since for $yt\ge0$ the two logarithms coincide and for $yt<0$ the difference is
$\log\bigl((1+e^{|t|})/(1+e^{-|t|})\bigr)=|t|$. The learning model underlying logistic regression
penalises nothing on the correct side of the decision boundary and the margin on the wrong side;
the residual cost of a discarded unit with score $t$ is the min-entropy $\log(1+e^{-|t|})$ of
$\Bern(\expit t)$. For the hinge loss, the same computation gives
$\max(0,1-yt)-\max(0,1-|t|)=[yt<0]\min(2|t|,1+|t|)$. Neither renormalisation keeps the
minimisers in general, the normaliser depending on the score.
\end{example}

The table of Example~\ref{ex:table} gives a precise content to the common sentence ``maximum likelihood equals empirical
risk minimisation; only the interpretation differs''. The
translation-invariant losses which are probabilistically normalisable and the $0$--$1$
loss are natural in both hexagons. For the
logistic and the Poisson models, the probabilistic hexagon carries a natural object whose cost
family, the negative log-likelihood, is not natural over $\T$: discarding a unit leaves a tropical
residue, and the residue is an entropy. For the unit deviances of the gamma and the inverse
Gaussian families, only the tropical hexagon carries a natural object. For the log-losses of the
same families, only the probabilistic one: the two losses of these families have the same minimisers
and are natural in different hexagons, while for the Gaussian family, where they coincide up to a
constant, both are normalisable in both (Proposition~\ref{prop:glmloss}). For the Poisson deviance,
relative to the counting measure, and for the hinge loss, neither hexagon carries a natural
object. In each case the minimiser
is the same; what differs is the hexagon in which the common objective is a natural model.

Whether $\Zp$ is constant depends on the reference measure, and Proposition~\ref{prop:glmloss}(1)
shows what the dependence means: two losses which differ by a function $a(y)$ of the response alone
have the same empirical risk minimisers at every design, and $\ell+a$ is probabilistically
normalisable with respect to $\nu$ if and only if $\ell$ is with respect to $e^{-a}\nu$. Thus every
deviance loss is the log-loss of its family up to $a(y,\phi)$ and is probabilistically normalisable
with respect to $e^{-a}\nu$: the empirical risk minimiser of the unit deviance of the gamma family,
``$\Zt$ only'' in the table, is a maximum likelihood estimator after all.

The invariant notion is the following. A loss $\ell$ on the scale $v$ has a \emph{statistical
shadow} if there are a $\beta>0$ and a measure $\nu'$ on $I(v)$, for which the functions
$\ell(\cdot,\hat y)$ are measurable, such that
$\int_ve^{-\beta\ell(y,\hat y)}\nu'(dy)$ is finite, positive and constant on the reachable
predictions. The pair $(\beta,\nu')$ is then a \emph{shadow} of $\ell$ at $\beta$. By
Proposition~\ref{prop:twonorm}(1), with $\nu'$ as reference measure, this is the
case exactly when $\beta\mathbf C_{v,d}$ is, on the support of $\nu'$ and up to an additive
constant, the negative log-likelihood of a statistical model with the same predictor, the
\emph{statistical model of the shadow}. The
cost family is then the dequantisation $\mathrm{Dq}_\beta$ of this model, that is $-\beta^{-1}\log$ of its
density, up to a function of the response and a constant. A loss has a shadow at $\beta$ exactly when its Gibbs posterior at
$\beta$ (Remark~\ref{rem:gibbs}) is the Bayesian inversion of a statistical model
with the same predictor. A measure carried by responses at which the loss does not depend on the
prediction gives a shadow, whose statistical model does not depend on the parameter.

\begin{proposition}\label{prop:noshadow}
Let $\ell\colon v\times\hat v\to[0,\infty]$ be a loss, measurable in the response for the
$\sigma$-algebra on which the measure of a shadow is taken, the Borel one in the applications,
and $\hat v_0\subseteq\hat v$ its set of reachable predictions.
\begin{enumerate}
\item Suppose that there are a constant $M<\infty$, measurable sets $A_1\subseteq A_2\subseteq\cdots$ with
$\bigcup_nA_n=v$ and predictions $\hat y'_n\in\hat v_0$ with $\ell(y,\hat y'_n)\le M$ for all
$y\in A_n$; and that there are a sequence $(\hat y_n)$ in $\hat v_0$ and a function
$\ell_\infty\colon v\to[0,\infty]$ with $\ell(y,\hat y_n)\to\ell_\infty(y)$ for every $y$, such
that $\ell(y,\hat y)\le\ell_\infty(y)$ for all $y\in v$ and $\hat y\in\hat v_0$, and such that
countably many predictions $\hat y''_k\in\hat v_0$ satisfy
$v=\bigcup_k\{y:\ell(y,\hat y''_k)<\ell_\infty(y)\}$. Then $\ell$ has no statistical shadow.
\item Let $v=\{\pm1\}$, $\hat v=\hat v_0=\R$ and $\ell(y,t)=\chi(yt)$ for a function
$\chi\colon\R\to[0,\infty)$. Then the cost family of $\ell$ is a learning model if and only if
$\min(\chi(t),\chi(-t))=0$ for every $t$, which for a nonincreasing $\chi$ says that $\chi$ vanishes
on $[0,\infty)$, and such a loss has a statistical shadow if and only if $\chi\equiv0$.
\end{enumerate}
\end{proposition}

\begin{proof}
(1) Let $\beta>0$ and $\nu'$ be such that $Z(\hat y)\coloneqq\int_ve^{-\beta\ell(y,\hat y)}\nu'(dy)$
equals a constant $Z\in(0,\infty)$ on $\hat v_0$. Since $e^{-\beta\ell(\cdot,\hat y'_n)}\ge e^{-\beta M}$
on $A_n$, $Z\ge e^{-\beta M}\nu'(A_n)$, so $\nu'(v)=\lim_n\nu'(A_n)\le Ze^{\beta M}<\infty$. By
dominated convergence, $0\le e^{-\beta\ell}\le1$ and $\nu'$ being finite,
$Z=\lim_nZ(\hat y_n)=\int_ve^{-\beta\ell_\infty}d\nu'$. For every $\hat y\in\hat v_0$ the
function $e^{-\beta\ell(\cdot,\hat y)}-e^{-\beta\ell_\infty}$ is nonnegative, with integral
$Z(\hat y)-Z=0$, so it vanishes $\nu'$-a.e., i.e.\ $\nu'(\{y:\ell(y,\hat y)<\ell_\infty(y)\})=0$.
Applied to the $\hat y''_k$ this gives $\nu'(v)=0$, hence $Z=0$, a contradiction.

(2) The tropical normaliser is $\Zt(t)=\min(\chi(t),\chi(-t))$, which is $\chi(|t|)$ when $\chi$ is
nonincreasing; by Proposition~\ref{prop:naturality}(3) its vanishing is the condition for the cost
family to be a learning model, every $t$ being reachable. A measure on $\{\pm1\}$ is a pair of
weights $w_\pm\ge0$, and $Z(t)=w_+e^{-\beta\chi(t)}+w_-e^{-\beta\chi(-t)}$. If $\Zt\equiv0$ then
$\chi(0)=0$ and $Z(0)=w_++w_-$, and $Z(t)=Z(0)$ reads
$w_+(1-e^{-\beta\chi(t)})+w_-(1-e^{-\beta\chi(-t)})=0$, a sum of two nonnegative terms, for every
$t$. Since $w_++w_-=Z>0$, at least one weight is positive, and either gives $\chi\equiv0$.
Conversely, $\chi\equiv0$ has the constant normaliser $w_++w_-$.
\end{proof}

Tukey's biweight and the clipped absolute loss of Example~\ref{ex:mlp} satisfy (1) with $A_n=\R$,
$M=\ell_\infty=\sup\rho$, $\hat y_n=n$ and the rational predictions as the $\hat y''_k$, whose
windows $(\hat y''_k-c,\hat y''_k+c)$ cover $\R$; the relative squared error on $\R_{>0}$ satisfies
it with $A_n=(0,n]$, $\hat y'_n=n/2$, $M=1$, $\hat y_n=1/n$ and $\ell_\infty=\infty$, and the
relative absolute error $|y-\hat y|/y$ with $A_n=[1/n,\infty)$, $\hat y'_n=2/n$, $M=1$,
$\hat y_n=n$ and $\ell_\infty=\infty$.
All four are tropically normalised, so their cost families are learning models for every natural
predictor, and, when every prediction is reachable, none is the dequantisation of a statistical
model at any temperature.

The losses which are ``$\Zt$ only'' thus split in two: the unit deviances of the gamma and the inverse
Gaussian families, which have a shadow at every $\beta$, with the family at the dispersion $1/2\beta$ as its statistical
model, and the bounded
and relative losses, which have none. The class ``neither'' splits in the same way: the Poisson unit deviance has a shadow whose
statistical model is the Poisson family, with $\beta=\tfrac12$ and the weights $y^ye^{-y}/y!$ on $\N$, and the hinge
loss has none, since a normaliser $w_+e^{-\beta\max(0,1-t)}+w_-e^{-\beta\max(0,1+t)}$ which is
constant for $t\ge1$ forces $w_-=0$, and one which is constant for $t\le-1$ forces $w_+=0$. Part (2) says that on the label set, with scores as predictions, the two hexagons have no
natural loss of the form $\chi(yt)$ with finite values in common, the constant losses apart: the $0$--$1$ loss belongs to both only when the prediction is a
label, as in the table, since at the score $t=0$ its two conventions $[yt<0]$ and $[yt\le0]$ give
$\Zp(0)=2$ and $2e^{-1}$ against $1+e^{-1}$ elsewhere, and the perceptron loss of
Example~\ref{ex:perceptron}, which is natural in the tropical hexagon, has no shadow.

For the network of Example~\ref{ex:mlp} it is the loss, and not the architecture, which decides
whether it is a statistical model in disguise. With the squared or the absolute loss, the
network is a statistical model by Proposition~\ref{prop:twonorm}(1), Gaussian or Laplace noise
around $h_\theta$, exactly as the linear model is. With the biweight loss
$\int_\R e^{-\beta\rho_c}=\infty$ for every $\beta>0$, and by Proposition~\ref{prop:noshadow} no change of
reference measure and no temperature make $\rho_c$ the negative log-density of a Markov kernel. The
network trained with the biweight loss is a learning model which is the dequantisation of no
statistical model, the situation of the redescending M-estimators of robust statistics
\cite[\S4.8]{huber2009}, whose $\rho$ is bounded.

\subsection{Regularisers as tropical priors}\label{sec:tropriors}

The conventions of Section~\ref{sec:priorconv} are in force. A scale $v$ and a unit set $u$ are
fixed, and $\mathbf C_\omega$ is the component at a design over $\omega$ of the cost family of an
ERM datum. The cost family is a learning model when the loss is tropically normalised and
\eqref{cond:NV} holds (Proposition~\ref{prop:naturality}(3)), and for every loss it is natural over $\catD_u$
(Proposition~\ref{prop:naturality}(1)), so that~\eqref{eq:natfibre} reads
$\mathbf C_{\omega'}(\theta',y)=\mathbf C_\omega(\Theta(\psi)\theta',y)$.

\begin{definition}\label{def:tropprior}
A \emph{tropical prior}, or \emph{regulariser}, for $\mathbf C$ is a prior in the sense of
Definition~\ref{def:prior}: a family of normalised costs $\pi_\omega$ on the parameter sets
$\Theta(\omega)$. Its \emph{joint objective} is $(\theta,y)\mapsto\pi_\omega(\theta)+\mathbf C_\omega(\theta,y)$,
its prior predictive is $m_\omega(y)=\inf_\theta(\pi_\omega(\theta)+\mathbf C_\omega(\theta,y))$, and
its \emph{landscape} is
\[
\mathbf C^\dagger_\omega(y,\theta)=\pi_\omega(\theta)+\mathbf C_\omega(\theta,y)-m_\omega(y)\qquad\text{where }m_\omega(y)<\infty,
\]
the joint objective shifted so that its infimum is $0$; its zero set is the set of
regularised empirical risk minimisers.
\end{definition}

When $\mathbf C$ is a learning model, the joint objective is a state and the landscape is the
posterior, the Bayesian inversion~\eqref{eq:tropbayes}. Coherence over a quantifier class
is~\eqref{eq:priorsquare}, which reads $\pi_\omega=\Theta(\psi)_*\pi_{\omega'}$ with the
inf-pushforward: the regulariser of a smaller covariate space is obtained from that of a larger one
by minimising out the parameters which disappear.

Two features distinguish the tropical setting. The zero cost $\pi_\omega\equiv0$ is a state on
every nonempty parameter set, so that the landscape of the unregularised risk, whose zero set is
the set of the empirical risk minimisers, is the Bayesian inversion of the cost model with respect
to a legitimate prior, with prior predictive $\inf_\theta\mathbf C_\omega(\theta,y)$, the infimum of
the empirical risk; in $\Stoch$ a flat prior of infinite mass is not a state
(Section~\ref{sec:prob}). And for finite costs the landscape is a
morphism, defined at every data vector: taking it, rather than a minimiser, as the learner costs
nothing when the minimiser is not unique or the infimum is not attained, keeps the whole objective, and makes regulariser, cost,
joint objective and learner four morphisms of one category. For a learning model Propositions~\ref{prop:coherence} and~\ref{prop:postnat} hold verbatim. So
does Proposition~\ref{prop:postconverse}, through Proposition~\ref{prop:completeresults},
nonvanishing at a data vector being the finiteness of the costs there, and its conclusion holds
for the landscapes of every loss with finite values.

\begin{proposition}\label{prop:troppost}
Let $\mathbf C$ be the cost family of a loss with finite values, tropically normalised or not,
$\pi$ a tropical prior and $\psi\colon\omega\to\omega'$ a morphism of $\catO$. Then $\pi$ is
coherent at $\psi$ if and only if the inf-pushforward along $\Theta(\psi)$ of the landscape at
$\omega'$ is the landscape at $\omega$,
\[
\del\Theta(\psi)\circ\mathbf C^\dagger_{\omega'}=\mathbf C^\dagger_\omega ,
\]
at one data vector, and the equality then holds at every data vector. Hence the landscapes form a
natural transformation $\mathbf R\Rightarrow\mathbf L$ over $\cat Q$ if and
only if the regulariser is $\cat Q$-coherent.
\end{proposition}

\begin{proof}
Let $\tilde\pi\coloneqq\Theta(\psi)_*\pi_{\omega'}$. By the naturality of $\mathbf C$ over $\catD_u$,
$m_{\omega'}(y)=\inf_\theta(\tilde\pi(\theta)+\mathbf C_\omega(\theta,y))$, which is finite, and the
inf-pushforward of the landscape at $\omega'$ is
$\tilde\pi(\theta)+\mathbf C_\omega(\theta,y)-m_{\omega'}(y)$. If it equals
$\pi_\omega(\theta)+\mathbf C_\omega(\theta,y)-m_\omega(y)$ for every $\theta$ at one $y$, the finite
$\mathbf C_\omega(\theta,y)$ cancels, the infimum over $\theta$ gives $m_{\omega'}(y)=m_\omega(y)$,
both priors being normalised, and then $\tilde\pi=\pi_\omega$. Conversely, if $\tilde\pi=\pi_\omega$
the two landscapes agree at every $y$.
\end{proof}

No almost-sure qualification is needed, since the prior predictive is finite as soon as the costs
are. The zero prior $\pi\equiv0$ is coherent at $\psi$ exactly when $\Theta(\psi)$ is surjective,
its inf-pushforward being $\infty$ outside the image of $\Theta(\psi)$. By the proposition, the
landscapes of the unregularised risk of a loss with finite values are natural exactly at these
$\psi$, which are the injective ones for the linear model of Example~\ref{ex:linear} and for the
network of Example~\ref{ex:mlp}, where $\Theta(\psi)$ composes the coefficients, or the first
layer, with $\psi$.

From here on and in the next subsection, $\catO$ is the full subcategory of
$\mathrm{Vect}^{\mathrm{fd}}_\R$ whose objects are the linear subspaces of the coordinate spaces
$\R^p$, $p\ge0$, which contains a representative of every finite-dimensional space and all the
linear maps between its objects. The classes of Section~\ref{sec:quantifier} are defined for it as
for sets: an insertion is a proper inclusion $\omega\subsetneq\omega'$ of subspaces of the same
$\R^p$, $\catO_{\mathrm{red}}$ is generated by the insertions, and $\catO_{\mathrm{inj}}$ has the
injective linear maps.

\begin{definition}\label{def:ridgedatum}
A \emph{ridge datum} is a choice,
for each $\omega$, of an inner product $\langle\,,\rangle_\omega$ on $\omega$, together with a
number $\tau^2>0$ independent of $\omega$; it is \emph{compatible} if the inner products restrict
along the inclusions of $\catO_{\mathrm{red}}$, so that every insertion is an isometric embedding,
as happens for the standard form on each $\R^p$ and its restrictions. Let $I_\omega$ be the form
induced on $\omega^*$ and $\|\cdot\|_\omega$ its norm. The \emph{Gaussian ridge prior} is the state
$\Norm(0,\tau^2I_\omega)$ on $\omega^*$, and the \emph{tropical ridge prior}, for the known variance $\sigma_0^2$ of the Gaussian linear model of Example~\ref{ex:linear},
is the cost $\pi^\tau_\omega(\beta)=\lambda\|\beta\|^2_\omega$ on $\omega^*$ with
$\lambda=\sigma_0^2/\tau^2$, the energy of the Gaussian one at the temperature $2\sigma_0^2$ up to a
constant.
\end{definition}

Definition~\ref{def:ridgedatum} is~\cite[Def.~9.1]{vaccarino2026} with the variance known and the
tropical prior added, and the Gaussian side of the next proposition
is~\cite[Prop.~9.2 and~9.4]{vaccarino2026}, with the converse of~\cite[Prop.~9.4(1)]{vaccarino2026}
added in part~(3). In orthonormal coordinates for a ridge datum, a design
$d$ is an $n\times p$ matrix $X$, the Gaussian linear
model of Example~\ref{ex:linear} with known variance $\sigma_0^2$ is
$\mathbf P_d(\cdot\mid\beta)=\Norm_n(X\beta,\sigma_0^2I_n)$, and its quadratic cost is
$\mathbf C_d(\beta,y)=\|y-X\beta\|^2$.

\begin{proposition}\label{prop:ridge}
Let $\mathbf C_d$ be the quadratic cost of the Gaussian linear model $\mathbf P_d$ with known
variance $\sigma_0^2$, and let $\pi^\tau$ and $\Norm(0,\tau^2I_\omega)$ be the ridge priors of a
ridge datum. In orthonormal coordinates for the datum:
\begin{enumerate}
\item the tropical prior predictive is $m_d(y)=\lambda\,y^\top(XX^\top+\lambda I_n)^{-1}y$, which is
$-2\sigma_0^2\log$ of the density of the Gaussian prior predictive
$\Norm_n(0,\tau^2XX^\top+\sigma_0^2I_n)$ up to a constant;
\item the landscape is $\mathbf C^\dagger_d(y,\beta)=(\beta-\hat\beta_\lambda)^\top(X^\top X+\lambda I_p)(\beta-\hat\beta_\lambda)$
with $\hat\beta_\lambda=(X^\top X+\lambda I_p)^{-1}X^\top y$, whose unique zero is the ridge estimator
of Hoerl and Kennard~\cite[eq.~(2.1)]{hoerl1970}. The Bayesian inversion of $\mathbf P_d$ with
respect to the Gaussian ridge prior in $\BorelStoch$ is the Gaussian posterior
$\Norm_p(\hat\beta_\lambda,\sigma_0^2(X^\top X+\lambda I_p)^{-1})$, whose mean is the ridge
estimator, as Hoerl and Kennard note~\cite[\S6]{hoerl1970}, and whose precision is
$\sigma_0^{-2}$ times the matrix of the landscape;
\item each of the two priors is coherent at a linear map $\psi$ if and only if $\psi$ is an
isometric embedding. Hence both priors are coherent if and only if the datum is compatible; each
is coherent at a linear automorphism $A$ of $\omega$ if and only if $A$ is orthogonal, so neither is
relabelling-coherent when some $\dim\omega\ge1$; and neither is coherent at a surjection $\psi$ onto
a space of smaller dimension.
\end{enumerate}
\end{proposition}

\begin{proof}
(1), (2): $\pi^\tau(\beta)+\mathbf C_d(\beta,y)=\|y-X\beta\|^2+\lambda\|\beta\|^2$; completing
the square with $M_\lambda=X^\top X+\lambda I$ gives
$(\beta-\hat\beta_\lambda)^\top M_\lambda(\beta-\hat\beta_\lambda)+y^\top(I-XM_\lambda^{-1}X^\top)y$, and the
push-through identity $XM_\lambda^{-1}=(XX^\top+\lambda I)^{-1}X$ gives
$I-XM_\lambda^{-1}X^\top=\lambda(XX^\top+\lambda I)^{-1}$. This gives the minimum
$m_d(y)$ as stated and the landscape as the objective minus its minimum; $M_\lambda$ is positive
definite for $\lambda>0$ whatever the rank of $X$, so the zero is unique. The Gaussian side
is~\cite[Prop.~9.2]{vaccarino2026}, with $\tau^2XX^\top+\sigma_0^2I=\tau^2(XX^\top+\lambda I)$.

(3) Let $\psi\colon\omega\to\omega'$ have matrix $\Psi$ in
orthonormal coordinates, so that $\Theta(\psi)$ acts on dual coordinates as
$\Psi^\top\colon\R^{p'}\to\R^p$. The pushforward of $\Norm(0,\tau^2I_{p'})$ is
$\Norm(0,\tau^2\Psi^\top\Psi)$, and the inf-pushforward of $\lambda\|\beta'\|^2$ is
$\lambda\,\beta^\top(\Psi^\top\Psi)^{-1}\beta$ when $\Psi$ is injective, attained at
$\beta'=\Psi(\Psi^\top\Psi)^{-1}\beta$, and is $\infty$ outside the proper subspace $\im\Psi^\top$
otherwise. Each is the prior at $\omega$ if and only if $\Psi^\top\Psi=I_p$, that is if and only if
$\psi$ is an isometric embedding; $\Theta(\psi)$ is then a coordinate projection in adapted
orthonormal bases, and the infimum is attained by extension by zero. The insertions are isometric
embeddings exactly when the datum is compatible; an automorphism is one exactly when it is
orthogonal, and a rescaling of one coordinate by $a\ne\pm1$ is not; a surjection onto a space of
smaller dimension is not injective.
\end{proof}

Thus ridge regression is the overlap of the two hexagons, prior predictive included, and the
coherence statements are literally the same on the two sides, with ``the pushforward of
$\Norm(0,\tau^2I_{p'})$ along a coordinate projection is $\Norm(0,\tau^2I_p)$'' replaced by ``the
cheapest extension is the extension by zero, which has the same norm''. As on the Gaussian
side~\cite[Rem.~9.5]{vaccarino2026}, the ridge regulariser of a compatible datum is coherent over
$\catO_{\mathrm{red}}$ and not over $\catO_{\mathrm{inj}}$, which is why ridge regression is applied
to standardised covariates, as Hoerl and Kennard do~\cite[p.~56]{hoerl1970}. The model itself is
natural over $\catO$ and the zero prior is coherent over $\catO_{\mathrm{inj}}$, so that the failure
comes from the ridge prior only.

\begin{remark}\label{rem:lasso}
The lasso regulariser $\pi(\beta)=\lambda\|\beta\|_1$, with $\lambda$ the coefficient against
$\|y-X\beta\|^2$, is a tropical prior whose landscape is the lasso objective shifted by its minimum.
Its inf-pushforward along a coordinate projection is again $\lambda\|\beta\|_1$, so it is coherent over
the coordinate inclusions $\R^J\subseteq\R^{J'}$, the lasso needing a basis of each covariate space
and not only an inner product. At a linear automorphism $A$,
$\Theta(A)_*\pi=\pi$ if and only if $A^{-\top}$ is an isometry of the $\ell^1$ norm, i.e.\ a signed
permutation: the symmetry group shrinks from the orthogonal to the hyperoctahedral group. On the
probabilistic side, the Laplace prior is a state of $\BorelStoch$ and its inversion exists, but its
mean is not in general the lasso estimator; only its mode is. As the inverse temperature tends to infinity, the Gibbs
posteriors concentrate at the mode when it is unique, the mean has no counterpart at a fixed
temperature, and maximum a posteriori estimation and penalised likelihood belong to the tropical
hexagon.
\end{remark}

\begin{remark}\label{rem:weightdecay}
Weight decay for the network of Example~\ref{ex:mlp} is the tropical prior
$\pi_\omega(\theta)=\lambda\|\theta\|^2$ on $\Theta(\omega)$, the squared norm of all weights and
biases, the rows of $W_1$ being measured in the form induced on $\omega^*$ by a ridge datum; it is a
normalised cost, with the Gaussian prior $\Norm(0,(2\lambda)^{-1}I)$ as probabilistic counterpart
at temperature $1$.
Since $\Theta(\psi)$ acts on the first layer alone, by $W_1\mapsto W_1\circ\psi$,
Proposition~\ref{prop:ridge}(3) holds for it word for word, with the rows of $W_1$ in place of
$\beta$. The instruction to
standardise the inputs of a network has the same reason, and it
concerns the first layer only. For a compatible datum, the regularised landscapes of the network
are then natural over $\catO_{\mathrm{red}}$ by Proposition~\ref{prop:troppost}, for every
architecture, every loss with finite values and every data vector. Unlike the ridge landscape, this one has
no closed form and, in general, several zeros, the minimisers of a nonconvex objective, which the
proposition allows.
\end{remark}

\begin{proposition}\label{prop:moreau}
Let $\mathbf C_d(\beta,y)=\|y-X\beta\|^2$ for an $n\times p$ design matrix $X$. Among the proper
convex lower semicontinuous costs $\alpha$ on $\omega^*\cong\R^p$, the prior predictive
$m_\alpha(y)=\inf_\beta(\alpha(\beta)+\|y-X\beta\|^2)$ determines the Fenchel conjugate
$\alpha^*(s)=\sup_\beta(\langle s,\beta\rangle-\alpha(\beta))$ \cite[\S12]{rockafellar1970}
on the row space of $X$, and nothing else; in particular it determines $\alpha$ when $X$ has full
column rank. Consequently, when $u\ne\emptyset$, for regularisers in a class of such costs stable
under the inf-pushforwards $\Theta(\psi)_*$, the naturality of the prior predictives over
$\catO_{\mathrm{red}}$ is equivalent to the coherence of the regulariser.
\end{proposition}

\begin{proof}
The predictive is the infimal convolution \cite[\S5]{rockafellar1970} of the inf-pushforward
$(X_*\alpha)(w)=\inf_{X\beta=w}\alpha(\beta)$ with the squared norm of $\R^n$. The conjugate of
$X_*\alpha$ at $s$ is $\sup_\beta(\langle s,X\beta\rangle-\alpha(\beta))=\alpha^*(X^\top s)$
\cite[Thm.~16.3]{rockafellar1970}, the
conjugate of the squared norm is $\tfrac14\|\cdot\|^2$, and the conjugate of an infimal convolution
is the sum of the conjugates \cite[Thm.~16.4]{rockafellar1970}, so that
\[
m_\alpha^*(s)\;=\;\alpha^*(X^\top s)+\tfrac14\|s\|^2,\qquad s\in\R^n .
\]
Hence $m_\alpha$ determines $\alpha^*$ on the row space $\im X^\top$; and $m_\alpha$, which is convex
and finite, is its own biconjugate \cite[Cor.~10.1.1 and Thm.~12.2]{rockafellar1970}, so that it depends on $\alpha$ through the restriction of
$\alpha^*$ to the row space alone. Under full column rank, the row space is $\R^p$, and
$\alpha=\alpha^{**}$ by the Fenchel--Moreau theorem \cite[Thm.~12.2]{rockafellar1970}. For the consequence, let the predictives be
natural at an insertion $\psi\colon\omega\to\omega'$ and put
$\tilde\pi\coloneqq\Theta(\psi)_*\pi_{\omega'}$. As in the proof of
Proposition~\ref{prop:coherence}(4), the predictives of $\pi_\omega$ and of $\tilde\pi$ agree at
every design over $\omega$, so that $\pi_\omega^*=\tilde\pi^*$ on the row spaces of all the
$n\times p$ matrices, with $n=|u|$ and $p=\dim\omega$, whose union is $\R^p$ as soon as $n\ge1$. Both
costs are proper, convex and lower semicontinuous, and they are equal by the Fenchel--Moreau
theorem: this is the joint injectivity which Proposition~\ref{prop:coherence}(4) asks for. The
converse is Proposition~\ref{prop:coherence}(3).
\end{proof}

In the Gaussian linear model the characteristic function plays the part of the Fenchel conjugate.
The predictive of a prior $\pi$ on $\R^p$ is the law of $X\beta+\varepsilon$, with
$\beta$ of law $\pi$ and $\varepsilon$ an independent $\Norm_n(0,\sigma_0^2I_n)$. Its characteristic
function $t\mapsto\hat\pi(X^\top t)\,e^{-\sigma_0^2\|t\|^2/2}$, with $\hat\pi$ that of $\pi$,
determines $\hat\pi$ on the row space of $X$, and nothing else, and the row spaces of the designs
over $\omega$ cover $\R^p$ when $u\ne\emptyset$.

\subsection{Linear regression in the two hexagons}\label{sec:linreg}

This subsection compares the Gaussian linear model with known variance and its quadratic cost,
$\mathbf P_d(\cdot\mid\beta)=\Norm_n(X\beta,\sigma_0^2I)$ in $\Stoch$ and
$\mathbf C_d(\beta,y)=\|y-X\beta\|^2$ in $\TropStoch$, on the covariate category of
Section~\ref{sec:tropriors}, a design $(u,\omega,x)$ being an $n\times p$ matrix $X$ once bases are
chosen. The first is a statistical model by Proposition~\ref{prop:product}(2). The second is the
cost family of the squared loss with the predictor of the first, for the design data of
Example~\ref{ex:linear} with known variance read over $\Set$, that is with $I$ and $\Theta$
composed with the forgetful functor $\Meas\to\Set$. It is a learning model by
Proposition~\ref{prop:naturality}(3), since the squared loss is translation-invariant with infimum
$0$ and $\catV$ is discrete. The link between them is Laplace's method.

\begin{lemma}\label{lem:laplace}
Let $\beta>0$ and let $q(\gamma)=(\gamma-\gamma_0)^\top M(\gamma-\gamma_0)+c$ on $\R^p$ with $M$ positive definite. Then
\[
-\beta^{-1}\log\int_{\R^p}e^{-\beta q(\gamma)}d\gamma\;=\;\min_\gamma q+\frac p{2\beta}\log\frac\beta\pi+\frac{\log\det M}{2\beta},
\]
the minimum plus a constant which depends on neither $\gamma_0$ nor $c$.
\end{lemma}

\begin{proof}
The Gaussian integral is $e^{-\beta c}(\pi/\beta)^{p/2}(\det M)^{-1/2}$.
\end{proof}

The lemma is used with $\beta=1/2\sigma_0^2$, the energy of a density being $-2\sigma_0^2\log$
of it. That of the density of $\Norm_n(X\gamma,\sigma_0^2I)$ at $y$ is
$\|y-X\gamma\|^2+n\sigma_0^2\log(2\pi\sigma_0^2)$, a cost after the subtraction of its constant,
which is negative when $2\pi\sigma_0^2<1$. Hence the energy of every marginal, prior predictive
and posterior density computed by convergent Gaussian integrals is the corresponding tropical
quantity plus a constant, an equality where Lemma~\ref{lem:lse} has two inequalities.

Let $\hat\beta$ be a least squares estimate, $P=X(X^\top X)^-X^\top$ the orthogonal projection onto
the column space of $X$, for a generalised inverse $(X^\top X)^-$, and $\RSS=\|(I-P)y\|^2$.

\begin{lemma}\label{lem:pyth}
Equation~\eqref{eq:tropbayes} for the quadratic cost and the zero prior is the Pythagorean identity
$\|y-X\beta\|^2=\|X(\beta-\hat\beta)\|^2+\|(I-P)y\|^2$: the term $\|X(\beta-\hat\beta)\|^2$ is the
landscape, which vanishes exactly on $\hat\beta+\ker X$, and $\RSS$ is the prior predictive.
\end{lemma}

\begin{proof}
$y-X\beta=(Py-X\beta)+(I-P)y$ with the summands orthogonal, and $Py=X\hat\beta$.
\end{proof}

\begin{lemma}\label{lem:suff}
The statistic $s=\del P\colon\R^n\rsq W=\im X$, a deterministic morphism out of the sample space,
is sufficient for the model $\mathbf C_d$ in the sense of
\cite[Def.~14.3]{fritz2020}, with sufficiency witness the cost kernel $\alpha\colon W\rsq\R^n$,
$\alpha(w,y)=\|(I-P)y\|^2$ if $Py=w$ and $\infty$ otherwise. By the tropical
Fisher--Neyman theorem \cite[Thm.~14.5]{fritz2020}, which holds in $\TropStoch$ by
Corollary~\ref{cor:tropprops}(4), this is equivalent to the additive factorisation
$\mathbf C_d(\beta,y)=\|Py-X\beta\|^2+\RSS(y)$ of the cost, the identity of Lemma~\ref{lem:pyth}
read as a term depending on $\beta$ and on $y$ through $Py$ plus a term depending only on $y$.
\end{lemma}

\begin{proof}
$\alpha$ is a cost kernel because $\inf_{Py=w}\|(I-P)y\|^2=0$, attained at $y=w$. The composite
$\alpha\circ s\circ\mathbf C_d$ at $(\beta,y)$ is $\inf_{w}\bigl(\inf_{Py'=w}\|y'-X\beta\|^2+\alpha(w,y)\bigr)=\|Py-X\beta\|^2+\|(I-P)y\|^2=\mathbf C_d(\beta,y)$,
since the inner infimum is $\|w-X\beta\|^2$, attained at $y'=w$, and the outer one forces $w=Py$;
and $s\circ\alpha=\id_W$ exactly, since $\inf_y(\alpha(w,y)+\del P(y,w'))$ is $0$ if $w=w'$ and
$\infty$ otherwise. These are the two conditions of \cite[Thm.~14.5]{fritz2020}, and
$\alpha\circ s\circ\mathbf C_d=\mathbf C_d$ written out is the additive factorisation.
\end{proof}

\begin{lemma}\label{lem:pred}
Let $M=X^\top X$, with pseudo-inverse $M^+$, let $x_0$ be a new covariate vector and $y_0$ a new
response, and put $r=y_0-x_0^\top\hat\beta$ and $h=x_0^\top M^+x_0$. The predictive cost at $x_0$,
the composite of the landscape with the cost of the new observation, is
\[
\inf_\beta\Bigl(\|X(\beta-\hat\beta)\|^2+(y_0-x_0^\top\beta)^2\Bigr)=\frac{r^2}{1+h}
\]
when $x_0$ is in the row space of $X$, for every least squares estimate $\hat\beta$, and $0$ for
every $y_0$ otherwise. Under full column rank it is $-2\sigma_0^2\log$ of the density of the
Gaussian predictive $\Norm(x_0^\top\hat\beta,\sigma_0^2(1+h))$ up to a constant. With the ridge
prior, and with $M+\lambda I$ and $\hat\beta_\lambda$ in place of $M$ and $\hat\beta$, the formula
and its Gaussian reading hold for every $X$ and every $x_0$.
\end{lemma}

\begin{proof}
With $\gamma=\beta-\hat\beta$ the function is
$\gamma^\top M\gamma+(r-x_0^\top\gamma)^2=\gamma^\top(M+x_0x_0^\top)\gamma-2rx_0^\top\gamma+r^2$, with
minimum $r^2(1-x_0^\top(M+x_0x_0^\top)^{-1}x_0)$ when $M$ is invertible, and
$x_0^\top(M+x_0x_0^\top)^{-1}x_0=h/(1+h)$ by the Sherman--Morrison formula. For a general $X$, if $x_0$ is not in the row space $\im M$ then some
$\gamma\in\ker M$ has $x_0^\top\gamma=r$, and the function vanishes there; otherwise the function
depends on $\gamma$ through its component in $\im M$ alone, on which $M$ is invertible with inverse
$M^+$, and the computation applies there.
\end{proof}

Under full column rank, $\sigma_0^2(1+h)$ is a variance on the probabilistic side, the sum of the
noise variance and of the uncertainty of the fit at $x_0$; on the tropical side it is the temperature $2\sigma_0^2$ times the
inverse of the curvature of the predictive cost in $y_0$, which is flatter where the leverage $h$
is high. Likewise a covariance is the temperature times the inverse Hessian of a cost, and the two
sides agree exactly because the Hessian of a quadratic cost is constant.

The one-way layout of
Example~\ref{ex:linear}(1) is the case of dummy coding: the landscape is
$\sum_an_a(\mu_a-\bar y_a)^2$, with $n_a$ the number of units of the treatment $a$ and $\bar y_a$ the
mean of their responses, the prior predictive is the within-group sum of squares, and the
factorisation of Lemma~\ref{lem:suff} is, at the constant parameter $\mu_a\equiv\bar y$, with $\bar y$ the mean of all the responses,
the decomposition of the total sum of squares into its between- and within-parts.

\begin{table}[ht]
\centering\small
\begin{tabular}{@{}>{\raggedright\arraybackslash}p{2.9cm}>{\raggedright\arraybackslash}p{5.75cm}>{\raggedright\arraybackslash}p{5.75cm}@{}}
\toprule
 & Gaussian linear model in $\Stoch$ & least squares in $\TropStoch$\\
\midrule
model at $\beta$ & $\Norm_n(X\beta,\sigma_0^2I)$ & $\|y-X\beta\|^2$\\
dequantisation & $-2\sigma_0^2\log$ density $=\|y-X\beta\|^2+$ const. & the same cost; exact in both directions\\
learner & posterior of the flat prior $\Norm(\hat\beta,\sigma_0^2(X^\top X)^{-1})$, under full column rank, the inversion with respect to no state; its mean and mode are the maximum likelihood estimate $\hat\beta=(X^\top X)^{-1}X^\top y$ & landscape $\|X(\beta-\hat\beta)\|^2$, inversion with respect to the zero prior; defined for every rank, zero set $\hat\beta+\ker X$\\
prior predictive & improper under the flat prior & $\inf_\beta\|y-X\beta\|^2=\RSS$\\
Bayes' theorem & Gaussian conjugacy & Pythagoras, Lemma~\ref{lem:pyth}\\
ridge prior & $\Norm(0,\tau^2I)$; posterior $\Norm(\hat\beta_\lambda,\sigma_0^2(X^\top X+\lambda I)^{-1})$ & $\lambda\|\beta\|^2$, $\lambda=\sigma_0^2/\tau^2$; landscape with the matrix $X^\top X+\lambda I$, Proposition~\ref{prop:ridge}\\
coherence of the prior & $\catO_{\mathrm{red}}$ yes, for a compatible datum; at $A$ iff orthogonal; confined to $\im\psi^*$ at a non-injective $\psi$ & the same, with ``confined to'' read as ``cost $\infty$ outside''\\
sufficiency & Fisher--Neyman: $\hat\beta$, or $Py$ & additive factorisation, Lemma~\ref{lem:suff}: the same statistic\\
prediction at $x_0$ & $\Norm(x_0^\top\hat\beta,\sigma_0^2(1+h))$, under full column rank & predictive cost $(y_0-x_0^\top\hat\beta)^2/(1+h)$, Lemma~\ref{lem:pred}\\
meaningful quantities & $\beta$ with $\Lambda(\psi)=\psi^*$, as $\mu$ in the one-way layout & identical: Definition~\ref{def:quantities} and parts (3) to (5) of Theorem~\ref{thm:tjur} do not see the semiring\\
\bottomrule
\end{tabular}
\caption{Linear regression with known variance $\sigma_0^2$ in the two hexagons. Each row is one notion of
the article read in both. Where the two entries are a density and a cost, the cost is
$-2\sigma_0^2\log$ of the density up to a constant (Lemma~\ref{lem:laplace} and the paragraph after it).}\label{tab:linreg}
\end{table}

Table~\ref{tab:linreg} is the resulting dictionary, and by Lemma~\ref{lem:laplace} it contains no
approximation. Even on the Gaussian--quadratic locus, that is for linear regression with the
squared loss, where the dictionary is exact, three differences of status remain. The dispersion is a parameter in
$\Stoch$, meaningful as a functional of $(\mu,\sigma^2)$ (Section~\ref{sec:tjur}); tropically
$2\sigma_0^2$ is a temperature, a constant outside the hexagon. The posterior of the flat prior is
the inversion with respect to no state (Section~\ref{sec:prob}), while the least squares landscape
is the inversion with respect to the zero prior. The zero prior is the limit of the tropical ridge
priors as $\tau\to\infty$, and the least squares landscape that of the ridge landscapes, pointwise
and for every rank. And the estimator is a morphism
$\R^u\rsq\omega^*$ only under full column rank, while the landscape is one for every $X$, the
non-identifiability of a rank-deficient design appearing as the flat directions $\ker X$ of the
landscape.

Away from the locus the second difference is sharper. For the linear model
the flat prior still produces a proper posterior whenever $X$ has full
column rank, since $\int_{\R^p}e^{-\|y-X\gamma\|^2/2\sigma_0^2}d\gamma<\infty$ exactly then, and
this is the loophole through which the maximum likelihood estimator is read as a Bayesian
object. For a network with a hidden layer, the loophole is closed.

\begin{proposition}\label{prop:gibbs}
Let $h_\theta$ be the network of Example~\ref{ex:mlp} with $L\ge2$, let $\ell$ be any loss with
values in $[0,\infty)$ which is Borel in the prediction, and let $\mathbf C_d(\theta,y)=\sum_{i\in u}\ell(y_i,h_\theta(x(i)))$ be its
cost family. Then for every design $d$, every $y\in\R^u$ and every $\beta>0$,
\[
\int_{\Theta(\omega)}e^{-\beta\mathbf C_d(\theta,y)}\,d\theta\;=\;\infty ,
\]
$d\theta$ being Lebesgue measure on $\Theta(\omega)\cong\R^N$.
\end{proposition}

\begin{proof}
Fix a unit $j$ of the first hidden layer; let $w\in\R^{k_0}$ and $b\in\R$ be its incoming weights
and bias, the $j$-th row of $W_1$ and the $j$-th entry of $b_1$, let $q\in\R^{k_2}$ be its outgoing
weights, the $j$-th column of $W_2$, and write $\theta=(w,b,q,\theta')$. For $s>0$ put
$\tau_s\theta\coloneqq(sw,sb,s^{-1}q,\theta')$. Since $\max(0,sz)=s\max(0,z)$, the $j$-th activation
of the first layer is multiplied by $s$ and its contribution $q\,\sigma(wa+b)$ to the second layer
is unchanged, so $h_{\tau_s\theta}=h_\theta$ and $\mathbf C_d(\tau_s\theta,y)=\mathbf C_d(\theta,y)$:
the function $f(\theta)\coloneqq e^{-\beta\mathbf C_d(\theta,y)}$ is measurable, $\ell$ being Borel
in the prediction and $h_\theta(a)$ continuous in $\theta$, positive, the costs being finite, and
constant along the orbits of $(\tau_s)_{s>0}$. On the open set $\{q\ne0\}$, whose
complement is Lebesgue-null, write $q=s\bar q$ with $s=|q|$ and $\bar q$ on the unit sphere
$S^{k_2-1}$, and $(w,b)=s^{-1}(\bar w,\bar b)$, so that
$\theta=\tau_{1/s}(\bar w,\bar b,\bar q,\theta')$ and $f(\theta)=f(\bar w,\bar b,\bar q,\theta')$.
The map $(\bar w,\bar b,s,\bar q)\mapsto(w,b,q)$ has a block triangular Jacobian with blocks
$s^{-1}I_{k_0+1}$ and the polar-coordinate block of $q$, so Lebesgue measure on $\{q\ne0\}$ is
$s^{-(k_0+1)}\,d\bar w\,d\bar b\cdot s^{k_2-1}\,ds\,d\varrho(\bar q)$, $\varrho$ the surface measure of the sphere,
and by Tonelli's theorem
\[
\int_{\Theta(\omega)}f\,d\theta\;=\;\int f(\bar w,\bar b,\bar q,\theta')\,d\bar w\,d\bar b\,d\varrho(\bar q)\,d\theta'
\cdot\int_0^\infty s^{k_2-k_0-2}\,ds\;=\;\infty ,
\]
the first factor being positive and the second infinite for every exponent.
\end{proof}

Thus the Gibbs measure $e^{-\beta\mathbf C_d(\theta,y)}d\theta$ of the unregularised network has
infinite mass at every temperature. The landscape with respect to the zero prior is the loss
surface of the network at the data $y$, shifted so that its infimum, which is finite because the
costs are, is $0$. By Definition~\ref{def:tropprior} and the two paragraphs after it with $\pi=0$, it is
a cost kernel for every architecture, whether the loss surface is convex or not, and the Bayesian
inversion~\eqref{eq:tropbayes} when the loss is tropically normalised. Its zero set, the set of
the global minimisers, is a union of orbits of the positive rescalings of the hidden units, along
which the landscape is constant, $\mathbf C_d$ being invariant under the rescalings $\tau_s$ of
the proof and under the same rescaling of a unit of any other hidden layer. With a bounded loss
(Example~\ref{ex:mlp}) and no regulariser, the comparison is no longer between two readings of one
object: the tropical hexagon carries a natural model, a landscape and a prior which is a state, and
the probabilistic one carries neither a model, by Proposition~\ref{prop:noshadow}(1), nor a
posterior, by Proposition~\ref{prop:gibbs}.

\section{The Boolean instance: \texorpdfstring{$S=\B$}{S = B}}\label{sec:bool}

Recall from Example~\ref{ex:threesemirings} that the Boolean semiring is $\B=(\{0,1\},\vee,\wedge)$,
and that it is entire, cancellative and zero-sum-free; it is complete with $\sum=\sup$
(Section~\ref{sec:complete}) and admits conditionals (Proposition~\ref{prop:conditionals}(3)), also
in the complete sense (Proposition~\ref{prop:completeresults}). By
Proposition~\ref{prop:complete}(2), $\Dc_\B X$ is the set of nonempty subsets of $X$ and
$\Kl(\Dc_\B)$ is the category of sets and total relations, which on finite sets is $\FinSetMulti$.
A~state on $X$ is a nonempty set of \emph{possible} points and a kernel $k\colon X\rsq Y$ assigns to
each input a nonempty set of possible outputs; composition is the composition of relations, the tensor
product is the product of relations, and the Dirac kernel of a map is its graph.

The analogue of Corollary~\ref{cor:tropprops} holds, by Proposition~\ref{prop:completeresults}. The
deterministic morphisms are the functions; the distribution object is the set of nonempty subsets
and the sampling map is the membership relation; two kernels are $\alpha$-a.s.\ equal if and only if
they agree on the points of $\alpha$; and a conditional of a joint state $\nu\subseteq X\times Y$
given $X$ sends $x$ to the fibre $\{y:(x,y)\in\nu\}$ when it is nonempty. For a prior
$\pi\subseteq\Theta$ and a model $k\subseteq\Theta\times Y$, the prior predictive is the set
$m=k(\pi)$ of the observations which some possible parameter makes possible, and the Bayesian
inversion is
\begin{equation}\label{eq:versionspace}
k^\dagger_\pi(y)=\{\theta\in\pi:(\theta,y)\in k\},\qquad y\in m ,
\end{equation}
the set of the hypotheses in the prior which are consistent with the observation, called the
\emph{version space} in concept learning~\cite[\S4.3]{mitchell1982}. Bayes' theorem~\eqref{eq:bayesS}
reads $[\theta\in\pi]\wedge[(\theta,y)\in k]=[\theta\in k^\dagger_\pi(y)]\wedge[y\in m]$.

A \emph{possibilistic model} is a $\Dc_\B$-model, over design data of power type a family of
nonempty sets
$\mathbf P_{v,d}(\theta)\subseteq v^u$ of possible outcomes, such that, by~\eqref{eq:NUS}, the
projection onto the retained units of the set at the larger design is the set at the smaller
design at the pulled-back parameter, and which satisfies \eqref{cond:NV}. A channel datum over
$\Dc_\B$ consists of a total relation $\kappa\subseteq\hat v\times v$ and of predictors natural in the
sense of~\eqref{eq:prednat}, and
by Proposition~\ref{prop:product}(2) its product model
$\mathbf P_d(\theta)=\prod_{i\in u}\kappa(h_\theta(x(i)))$ is a possibilistic model when $\catV$ is
discrete.

When $\kappa$ is the graph of a map $c\colon\hat v\to v$ the model is deterministic,
$\mathbf P_d(\theta)=\{(c(h_\theta(x(i))))_i\}$, and with the conventions of
Section~\ref{sec:priorconv} a prior is a family of \emph{hypothesis classes}
$\pi_\omega\subseteq\Theta(\omega)$. The prior predictive
$m_d=\{(c(h_\theta(x(i))))_i:\theta\in\pi_\omega\}$ is the set of labellings of the design which the
class can realise, and the inversion~\eqref{eq:versionspace} is the version space of the labelled
sample. The maximum of the cardinality of $m_d$ over the designs $(u,\omega,x)$ over $\omega$ is the
value at $|u|$ of the growth function of the class in statistical learning theory, which for two
labels is that of Vapnik and Chervonenkis~\cite[p.~265]{vapnik1971}. Coherence of the prior reads
$\pi_\omega=\Theta(\psi)(\pi_{\omega'})$, the image of the class at $\omega'$ under the pullback of
parameters. The flat prior is the whole parameter set $\Theta(\omega)$, a state when it is nonempty,
and it is coherent at $\psi$ exactly when $\Theta(\psi)$ is surjective.
Proposition~\ref{prop:postnat} says that a prior is coherent at $\psi$ if and only if its
predictives at $\omega$ and $\omega'$ agree and its version spaces are natural, the image under
$\Theta(\psi)$ of the version space at $\omega'$ being the version space at $\omega$; for the
converse, each class is the union of its version spaces over the realisable labellings. Without the
predictives the converse can fail for these models. Nonvanishing at a data vector says over $\B$
that the observation is possible under every parameter, and with
$\Theta(\omega)=\Theta(\omega')=\{\theta_1,\theta_2\}$, $\Theta(\psi)=\id$, the sample space
$\{y_1,y_2\}$ and $\mathbf P_\omega(\theta_i)=\{y_i\}$ no observation is: the classes
$\pi_\omega=\{\theta_1\}$ and $\pi_{\omega'}=\{\theta_1,\theta_2\}$ have version spaces which agree
on the predictive $\{y_1\}$ of the first, and their predictives differ. Taken at every labelling,
the sets~\eqref{eq:versionspace}, which are empty at the unrealisable ones, are natural exactly when
the prior is coherent.

The statistical models over $\R_{\ge0}$ and the learning models both have possibilistic models
as images. By Proposition~\ref{prop:functorial}(3), the support map of Example~\ref{ex:homs} carries
every statistical model over $\R_{\ge0}$ to the possibilistic model of its supports, its priors to
their supports and its posteriors to the version spaces, the sets of the parameters with positive
posterior probability; the finiteness map carries every learning model to the possibilistic model
of its outcomes of finite cost, its regularisers to the sets on which they are finite and its
landscapes to the version spaces, the sets on which the joint objective is finite; and the
images of a statistical model over $\R_{\ge0}$ and of its dequantisation agree, by
Proposition~\ref{prop:lax}(3). Conversely, the embedding $\iota\colon\B\to\T$
realises every possibilistic model as a learning model with the exact cost, so that the realisable
case of learning theory is at the same time a Boolean and a tropical model.

\section{Comparison of the instances}\label{sec:compare}

\begin{table}[t]
\centering\footnotesize\setlength{\tabcolsep}{3.5pt}
\begin{tabular}{@{}>{\raggedright\arraybackslash}p{2.3cm}cccccc>{\raggedright\arraybackslash}p{2.7cm}>{\raggedright\arraybackslash}p{2.8cm}@{}}
\toprule
$S$ & idemp. & entire & canc. & z.s.f. & cond. & compl. & $\Dmon_SX$, $\Dc_SX$ & model, inversion\\
\midrule
$(\R_{\ge0},+,\cdot)$ & no & yes & yes & yes & yes & no & finitely supported probabilities; Giry on $\Meas$ & statistical model; posterior\\
$([0,\infty],+,\cdot)$ & no & yes & yes & yes & yes & yes & countably supported probabilities & statistical model; posterior\\
$\T=([0,\infty],\min,+)$ & yes & yes & yes & yes & yes & yes & normalised costs & learning model; landscape of the joint objective\\
$\B=(\{0,1\},\vee,\wedge)$ & yes & yes & yes & yes & yes & yes & nonempty subsets & possibilistic model; version space\\
$S_\beta\cong\R_{\ge0}$ & no & yes & yes & yes & yes & no & energies at temperature $\beta^{-1}$ & statistical model; posterior, in Gibbs form\\
field $k$ & no & yes & yes & no & yes & no & affine combinations & signed model; no inversion\\
$\{0<\varepsilon<1\}$, $\max,\min$ & yes & yes & no & yes & yes & yes & three-valued possibilities & representable, not a.s.-compatible\\
\bottomrule
\end{tabular}
\caption{Semirings and their models. ``idemp.'' is idempotency and ``z.s.f.'' zero-sum-freeness
(Section~\ref{sec:conventions}); ``canc.'' is cancellation at the admissible elements
(Proposition~\ref{prop:ascompat}); ``cond.'' is the property of Definition~\ref{def:admitscond}
(for a field, conditionals fail because zero-sum-freeness does); ``compl.'' is completeness
(Definition~\ref{def:complete}).}\label{tab:semirings}
\end{table}

\begin{table}[t]
\centering\footnotesize\setlength{\tabcolsep}{4pt}
\begin{tabular}{@{}>{\raggedright\arraybackslash}p{3.3cm}>{\centering\arraybackslash}p{1.65cm}>{\centering\arraybackslash}p{2.0cm}>{\centering\arraybackslash}p{1.65cm}>{\centering\arraybackslash}p{1.6cm}>{\centering\arraybackslash}p{1.5cm}>{\centering\arraybackslash}p{1.6cm}@{}}
\toprule
property & $\Kl(\Dmon_{\R_{\ge0}})$ & $\Stoch$ / $\BorelStoch$ & $\TropStoch$ & $\Kl(\Dc_\B)$ & $\Kl(\Dmon_{\R})$ & $\Kl(\Dmon^+_S)$\\
\midrule
bridge (Thm.~\ref{thm:bridge}) & yes & yes & yes & yes & yes & yes\\
Markov (Thm.~\ref{thm:fritz}) & yes & yes & yes & yes & yes & no: copy-discard\\
Dirac determinism (Prop.~\ref{prop:entire}) & yes & no / yes & yes & yes & yes & --\\
representable (Thm.~\ref{thm:fgpr}) & yes & -- / yes & yes & yes & yes & --\\
a.s.-compatible (Prop.~\ref{prop:ascompat}) & yes & -- / yes & yes & yes & yes & --\\
conditionals (Prop.~\ref{prop:conditionals}) & yes & no / yes & yes & yes & no & --\\
positive (Prop.~\ref{prop:conditionals}(4)) & yes & yes / yes & yes & yes & no & --\\
Tjur's criterion (Thm.~\ref{thm:tjur}) & yes & yes & yes & yes & yes & yes\\
infinite supports on $\Set$ (Prop.~\ref{prop:complete}) & countable, via $[0,\infty]$ & -- & yes & yes & no & if $S$ is complete\\
flat prior is a state, on a nonempty $\Theta$ (Sections~\ref{sec:prob}, \ref{sec:tropriors}, \ref{sec:bool}) & finite $\Theta$ & finite reference measure & yes & yes & finite $\Theta$ & --\\
coherent $\Leftrightarrow$ predictives and posteriors natural (Prop.~\ref{prop:postnat}) & yes & yes & yes & yes & yes & --\\
posteriors alone $\Rightarrow$ coherent (Prop.~\ref{prop:postconverse}) & nonvanishing models & positive densities & finite costs & nonvanishing models & -- & --\\
\bottomrule
\end{tabular}
\caption{Properties of the Kleisli categories. The entries for $\Stoch$ and $\BorelStoch$ are
\cite[Ex.~10.4, 10.5, 11.3, 11.7, 11.25]{fritz2020} and \cite[Ex.~3.2, 3.22]{fritz2023}; those
for $\Kl(\Dmon_\R)$, the signed stochastic matrices, are Proposition~\ref{prop:entire},
Proposition~\ref{prop:ascompat} and \cite[Ex.~11.27]{fritz2020}; the entry ``--'' means that the
property is not defined or not addressed here. The last column is the copy-discard category of
unnormalised kernels, whose Markov part is $\Kl(\Dmon_S)$. For $\Stoch$, part (4) of
Theorem~\ref{thm:tjur} asks that the $\sigma$-algebras of the targets separate points, which is the
hypothesis of the theorem. In the last two rows the inversions are assumed to exist, which they
need not in $\Stoch$ and in $\Kl(\Dmon_\R)$; in the last one the models are nonvanishing at a data
vector (Remark~\ref{rem:densities} for densities), which over $\B$ says that the observation is
possible under every parameter (Section~\ref{sec:bool}).}\label{tab:properties}
\end{table}

Table~\ref{tab:semirings} lists the semirings of this article with the algebraic properties which
Part~I asks of them and the meaning of the corresponding models; Table~\ref{tab:properties} lists
the properties of the resulting Kleisli categories, with the propositions or references which
establish each entry.

The semiring maps of Sections~\ref{sec:functorial} and~\ref{sec:maslov} fit into the diagram
\[
\begin{tikzcd}[column sep=3em,row sep=2.2em]
\R_{\ge0}\arrow[r,"\Lambda_\beta","\cong"']\arrow[drr,"\supp"'] & S_\beta\arrow[r,"\iota_\beta","\text{lax}"'] & \T\arrow[d,"\fin"]\\
& & \B\arrow[u,bend right=50,"\iota"']
\end{tikzcd}
\]
in which the triangle commutes on $[0,1]$ (Proposition~\ref{prop:lax}(3)), $\iota$ is a section of
$\fin$, $\Lambda_\beta$ is an isomorphism and $\iota_\beta$, drawn on the admissible part
$[0,\infty]$ of $S_\beta$, is a lax homomorphism with error at most $\beta^{-1}\log n$ on $n$-fold
sums (Lemma~\ref{lem:lse}).

Accordingly, a statistical model $\mathbf P$ over $\R_{\ge0}$ has three images. Its energy
$\Lambda_\beta\mathbf P$ is the same model over $S_\beta$, written additively. Its
dequantisation $\mathrm{Dq}_\beta\mathbf P$ is a family of $\T$-kernels which satisfies
the naturality equation~\eqref{eq:NUS} up to the error of Proposition~\ref{prop:lax}(4). Its
support $\supp\mathbf P$ is a possibilistic model, the image of the dequantisation under $\fin$.
For a product model with channel $\kappa$ and a discrete $\catV$, the tropical renormalisation of
the rows of the dequantisation gives a learning model, the cost family of the loss $\ell-\Zt$ with
$\ell=\mathrm{Dq}_\beta\kappa$, with the same minimisers when the tropical normaliser is constant
(Propositions~\ref{prop:naturality}(3) and~\ref{prop:twonorm}(2)).

The table of Example~\ref{ex:table} can be read in these terms. For ``both'' the learning model
is the dequantisation of the statistical model up to a constant for each unit; on the
Gaussian--quadratic locus this holds for the whole Bayesian part with Gaussian priors
(Lemma~\ref{lem:laplace} and the paragraph after it). For ``$\Zp$ only'' the residue of the
dequantisation at a discarded unit, the min-entropy for a discrete family, depends on the
prediction. The cost families of ``$\Zt$ only'' are learning models and those of ``neither'' are
not; none of these losses is natural in the probabilistic hexagon for the reference measure of the
table, and the relative squared error and the hinge loss have no statistical shadow
(Proposition~\ref{prop:noshadow}(1) and the text after its proof).

The three instances share everything which is stated in the Markov language with the hypotheses
of Part~I: the bridge, marginalisation as discarding, the product models and the role of totality,
meaningfulness and Tjur's criterion, coherence of priors and the naturality of the posteriors. They
differ in what the semiring adds: the probabilistic instance has averages, variances and a
dispersion parameter, and needs measure theory for continuous data; the tropical instance has
conditionals by subtraction on every set, a flat prior which is a state, learners defined at
every data vector,
and no averages, since a tropical mixture is a choice between alternatives; the Boolean instance has
only possibility and impossibility, and its inversions are version spaces. The maximum likelihood
estimator and the empirical risk minimiser coincide whenever the loss is probabilistically
normalisable, and what differs from one such loss to another is whether the common objective is
a natural model in the tropical hexagon as well.

\section*{Declarations}

\noindent\textbf{Funding.} The author received no funding for this work.

\noindent\textbf{Competing interests.} The author declares no competing interests, financial or
non-financial.

\noindent\textbf{Data availability.} Data sharing is not applicable to this article, since it
generates and analyses no datasets.

\noindent\textbf{Use of AI tools.} In preparing this article the author used the large language
model Claude Fable (Anthropic) to draft and revise parts of the text, to check the proofs and the
citations against their sources, and to test the finitary statements by computer. The author
verified every statement, proof and reference, and is solely responsible for the content.

\end{document}